\documentclass[11pt,leqno]{article}

\usepackage{mathrsfs,amssymb,amsmath,amsthm,amsfonts, color}
\usepackage[dvips]{graphicx}

\makeatletter
	
	\@addtoreset{equation}{section}
\makeatother

\begin{document}

\renewcommand{\theenumi}{\rm (\roman{enumi})}
\renewcommand{\labelenumi}{\rm \theenumi}

\newtheorem{thm}{Theorem}[section]
\newtheorem{defi}[thm]{Definition}
\newtheorem{lem}[thm]{Lemma}
\newtheorem{prop}[thm]{Proposition}
\newtheorem{cor}[thm]{Corollary}
\newtheorem{exam}[thm]{Example}
\newtheorem{conj}[thm]{Conjecture}
\newtheorem{rem}[thm]{Remark}
\allowdisplaybreaks

\title{Osterwalder-Schrader axioms of the $P(\Phi )_2$-measure constructed by rotation-invariant approximations and SPDE method}

\author{Sergio Albeverio$^\dagger$ and Seiichiro Kusuoka$^\ddagger$
\vspace{5mm}\\
\small $^\dagger$Institute for Applied Mathematics and HCM, University of Bonn\\
\small Endenicher Allee 60, 53115 Bonn, Germany \\
\small e-mail address: albeverio@iam.uni-bonn.de\vspace{5mm}\\
\small $^\ddagger$ Department of Mathematics, Graduate School of Science, Kyoto University,\\
\small Kitashirakawa-Oiwakecho, Sakyo-ku, Kyoto 606-8502, Japan\\
\small e-mail address: {\tt{kusuoka@math.kyoto-u.ac.jp}}}
\maketitle

\begin{abstract}
A rotation invariant approximation of the $P(\Phi )_2$-Euclidean model is studied.
By using SPDE-methods (stochastic quantization) regularity bounds (stretched exponential regularity) are proven that are strong enough to provide limits of well-defined Schwinger functions as moments of a limit probability measure.
This measure is proven to satisfy reflection positivity and all other Osterwalder-Schrader Euclidean axioms, except possibly for translation invariance and cluster property.
The method used also yields sub-Gaussianity and non-triviality of the limit measure.
\end{abstract}

\section{Introduction}

\subsection{Background}

At the beginning of last century quantum phenomena were discovered, in connection with the study of electromagnetic fields and microscopic particles (see e.g. \cite{Ehb22}, \cite{Jost95}).
The necessity of developing a physical and mathematical description of quantum phenomena lead first to a systematization of non-relativistic quantum mechanics as a quantization of classical mechanics of particle systems.
Attempts to extend this quantization theory to cover the case of electromagnetic fields evolving following the laws of Einstein's special relativity theory encountered difficulties due to ``'divergence problems'', i.e. the arising of infinite values for physical quantities that were supposed to have finite values.
These divergences were handled by the physical procedures of ``perturbative renormalization'', but attempts of a systematic full mathematical justification met with great difficulties (see e.g. \cite{Schweber94}, \cite{Hepp}, \cite{Salmhofer}).
In the fifties of last century the first ``axiomatic approaches to quantum fields'' were formulated, as a collection of basic requirements, called ``axioms'', to be satisfied for any theory connected with the concept of ``quantized relativistic fields'' (see \cite{Wi56}, \cite{ScBa56} and \cite{WiGa65}).
These approaches were successful in the rigorous derivation of deep relations between the axioms and their physical and mathematical consequences, but themselves met the problem of providing ``non-trivial models'' implementing the idea of quantized fields including interactions.
In fact, even today the only examples satisfying all axioms in the physical space-time dimension $d=4$ is the ``trivial'' one of ``free quantum fields'' that exclude interactions (for these see the early works \cite{Fock32}, \cite{Cook53}). 

In the 60's the idea of looking for models at least for the idealized lower space-time dimensions $d=1,2,3$ arose and lead to the area later called ``constructive quantum field theory (CQFT)'' (see e.g. \cite{GlJa}, \cite{Si} and \cite{Se82}).
In these space-time dimensions indeed several models including interactions, were constructed, especially in the 60's and 70's.
Moreover, other axiomatic approaches were presented, including more algebraic ones, suitable also in the case of curved space-times, but also here the models that have been constructed copying with interactions are limited to the space-time dimensions $d=1,2,3$ (see e.g. \cite{Araki}, \cite{Haag}).

In the present paper we concentrate our attention to the case of the models of quantum fields known under the name of $P(\varphi)_2$-models.
These belong to the class of models of scalar quantum fields associated with an interaction term given by a real-valued function $P$ of polynomial type.
In the physical literature following Feynman's heuristic approach (see e.g. Feynman papers in \cite{Schwinger} and in \cite[Chapter~8]{Folland}) the models are described by path integrals given by complex-valued functionals of the heuristic form
\[
\Phi (\varphi ) = ``\frac{1}{Z_{M^d}} \exp \left( \sqrt{-1} \int _{M^d} L(\varphi (x)) dx \right) \prod _{x\in {M^d}} d\varphi (x) " ,
\]
where $M^d$ is the $d$-dimensional Minkowski space-time and $L = L_0 -V$ is the total Lagrangian functional, with $L_0 (\varphi )$ the kinetic energy density term $L_0(\varphi ) = \varphi \Box \varphi$, $\Box$ the D'Alembert operator and $V$ of the form $V(\varphi )= \int v(\varphi (x)) dx$, where $v$ a real-valued function, $Z_{M^d}$ is the ``heuristic normalization term'' to normalize the path integral to take the value $1$ when evaluated along the identity.
Whereas for $d=1$ such heuristic expressions can be given a sense (see e.g. \cite{AHM08}, \cite{Mazzucchi}, \cite{HKPS}), the problem of giving a direct mathematical meaning to such heuristic expressions in the case $d>1$ is still open.
On the other hand, the Euclidean approach to quantum field theory developed by Schwinger and Nakano (see e.g. \cite{Mi}) lead at least for $d\leq 3$ in the 70's through fundamental work by K.~Symanzik \cite{Sy} and E.~Nelson \cite{Ne74}--\cite{NeProc}
to a rigorous approach to the construction of some probabilistic measures associated with a heuristic expression of the form
\[
\mu (d\varphi ) = ``\frac{1}{Z} \exp \left( - \int _{{\mathbb R}^d} \varphi (-\triangle ) \varphi dx + \int _{{\mathbb R}^d} v(\varphi (x)) dx \right) \prod _{x\in {\mathbb R}^d} d\varphi (x)",
\]
where $\varphi \in {\cal S}'({\mathbb R}^d)$, $Z$ a normalization constant and $\triangle$ the Laplacian on ${\mathbb R}^d$.
This heuristic expression is the analogue of above Feynman's one when $M^d$ is replaced by ${\mathbb R}^d$.
For $d=2$ and $v$ a polynomial of the special form $v(y) = m_0^2 y^2 + \lambda w(y)$, with $\lambda \geq 0$ (``coupling constant'') and $m_0 \geq 0$ the ``constant mass term'', $v$ of $4$th order, we have the $\varphi ^4_2$-model, for $v$ a general polynomial of even order the $P(\varphi)_2$-model.
The method of construction goes through regularization of the interaction term ``in the small'' (in the physical terminology to avoid ``ultraviolet divergences'') and ``in the large'' (to avoid ``infrared divergences'').

Let us illustrate this here for simplicity by concentrating on the $\varphi ^4_2$-model (but below we also treat the $P(\varphi)_2$-case).
The rigorous construction of the above measure $\mu$ uses the fact that heuristic $\mu$ is of the form of a Gaussian $\mu _0$ given by
\[
\mu _0 (d\varphi ) = \frac{1}{Z_0} \exp \left( -\int _{{\mathbb R}^d} \varphi (x) (-\triangle \varphi )(x) dx -m_0^2 \int \varphi (x) ^2 dx \right) \prod _{x\in {\mathbb R}^d}\varphi (x)
\]
($Z_0$ being a normalizing constant) multiplied by the interaction term
\[
\frac{Z_0}{Z} \exp \left( -\lambda \int _{{\mathbb R}^d} \varphi (x)^4 dx \right) .
\]
The Gaussian measure $\mu _0$ itself was recognized by K.~Symanzik and E.~Nelson to represent a kind of analogue of the Wiener measure for Brownian motion and, in fact having in particular a natural multidimensional Markov property.
The term containing $\varphi (x)^4$ was corresponding recognized as an analogue of a multidimensional Feynman-Kac functional
(for $d=1$ it reduces in fact to a Feynman-Kac functional with respect to an Ornstein-Uhlenbeck velocity process).
The problem of giving mathematical meaning to the $\mu_0$-measure has been beautifully solved by E.~Nelson in \cite{NelsonWienerIII}--\cite{NeProc}.
He realized that as suggested by its heuristic form $\mu _0$ has in addition to a Markov property does also have an invariance property under the action of the full Euclidean group on ${\mathbb R}^d$.
On this basis Nelson formulated \cite{Ne73c}--\cite{Ne73b} some general axioms for a Euclidean quantum field theory and proved that from these axioms one could deduce then by ``analytic continuation in the time variable that the corresponding relativistic axioms would hold, thus describing relativistic fields that would satisfy all Wightman axioms.
The verification of Nelson's axioms for the above $\varphi ^4_2$-model turned out to be difficult, essentially due to the fact that limits of Markov fields are not necessarily again Markov fields.
However, Nelson's work initiated a lot of activity in the study of approximations of doubly regularized Feynman-Kac type functionals and their limits, especially in order first to remove the ultraviolet-cut-off and then the infrared one (infinite volume limit).
See e.g. the books \cite{GlJa}, \cite[Chapters~V~and~VI]{Si} and e.g. the surveys \cite{Guerra72}, \cite{Sum2}, \cite{Snowball} for references.
The lacking axiom about the Markov property in the limit was bypassed since the work of Osterwalder and Schrader, who showed in particular that for the sake of verification of Wightmann axioms the Markov property axiom can be replaced by a weaker reflection-positivity axiom, much easier to verify because of its stability under limits.
In fact Osterwalder-Schrader axioms for Euclidean Schwinger functions (an analogue of Wightman functions for Euclidean instead of Minkowski space) yield by analytic continuation functions satisfying the Wightman axioms (see \cite{OS1}, \cite{OS2} and also \cite{Zinoviev}).

Let us provide some more details about the results obtained in the removal of the cut-offs.
To us take first the simple case of the $\varphi ^4_2$-model, where the renormalization is particularly simple, consisting in replacing the interaction density term $\varphi _\varepsilon (x)^4$ by $:\varphi _\varepsilon ^4: (x)$, where $:\cdot :$ stands for the Wick power (see, e.g. \cite{DPTu2}), namely $\varphi _\varepsilon (x)^4 - 6 E[\varphi _\varepsilon (x)^2] \varphi _\varepsilon (x)^2 + 3 E[\varphi _\varepsilon (x)^2]$, being the expectation with respect to Nelson's Gaussian measure $\mu _0$ of the free Euclidean quantum field, $\varphi _\varepsilon$ being the coordinate process with ultraviolet-cut-off of parameter $\varepsilon >0$.
When $\varepsilon \downarrow 0$ we get that $E[\varphi _\varepsilon (x)^2]$ diverges to $+\infty$ but also $\varphi _\varepsilon (x)^4$ does, and the limit $\varepsilon \downarrow 0$ in the above Feynman-Kac type functional exists, keeping fixed the space cut-off, as a consequence of a fundamental estimate by Nelson \cite{Ne}.
The first phase of the removal of the infrared limit (infinite space volume limit) in the approximation of the $\varphi ^4_2$-measure started from A.~Jaffe's thesis under the direction of A.~S.~Wightman, and used operator theoretical (Hamiltonian) functional analysis methods.
The successive study of the infinite volume limit, in particular obtaining its invariance properties, used first operator algebraic methods (von~Neumann algebras), and was more related to the verification of the Haag-Kastler's weaker axioms \cite{HaagKastler64} than Wightman's one.
For this first phase of the construction of a $\varphi ^4_2$-model and more general $P(\varphi )_2$-models, see references in \cite{GlJa1}, \cite{GlJa2} and the surveys \cite{Jaffe}, \cite{Sum2}. 
The second phase involved the Euclidean probabilistic methods we alluded above, and was initiated by the work of K.~Symanzik \cite{Sy} and E.~Nelson \cite{Ne, Ne73c} and lead after further pioneering work by F.~Guerra \cite{Guerra72} (see also \cite{Guerra2006}) followed by F.~Guerra, L.~Rosen and B.~Simon \cite{GRS75}, \cite{GRS76} to the proof of existence of limit points, satisfying most of the Wightman axioms.
The final proof of all Wightman axioms was achieved in papers by J.~Glimm, A.~Jaffe and Th.~Spencer \cite{GlJaSp74} via a lattice approximation and a cluster expansion method strongly inspired by classical statistical mechanics.

After these papers many further results were obtained by various authors, let us quote some of particular physical importance, like spectral properties on the Hamiltonian given by the Osterwalder-Schrader reflection positivity method, existence and properties of a scattering matrix for the $P(\Phi )_2$-model, and asymptotic expansions of various types (see. e.g. the expositions in \cite{Fr}, \cite{FrSi77}, \cite{Si}, \cite{GlJa}, \cite{GlJa72}, \cite{Di}, \cite{DiEc}, \cite{Sum2}, \cite{HKPS}, \cite{Snowball}, \cite{Mal}).
However, from a point of view more oriented to stochastic analytic methods problems like about the Markovianity and uniqueness of the generators of the semigroups involved, as well as global Markovianity, structure and uniqueness of Gibbs states became relevant (see e.g. \cite{DoMi}, \cite{AMR}, \cite{AHZ} and \cite{AlBoRo}).
To handle such problems methods of a newly developed theory of Dirichlet forms over finite- and infinite- dimensional spaces in work by M.~Fukushima \cite{Fukushima}, L.Gross \cite{Gross}, and S.~Albeverio and H{\o}egh-Krohn \cite{AlHK1} became relevant.
L.~Gross approach lead to the establishment of log-Sobolev inequalities (see e.g. \cite{Gross1978Survey} and \cite{BD24}) on one hand, on the other hand to a link to stochastic quantization and stochastic PDE's methods, going back to pioneering work by G.~Parisi and Y.~S.~Wu \cite{PaWu}, and further work by G.~Jona-Lasinio and P.~K.~Mitter \cite{JoMi}, V.~S.~Borkar, R.~T.~Chari and S.~Mitter \cite{BChM}, and S.~Albeverio and M.~R{\"o}ckner \cite{AR}.
As a properly constructive method based on stochastic quantization, an important new development took place after the work by G.~Da~Prato and A.~Debussche \cite{DPDe} on strong solutions for the $\varphi ^4_2$-model on a two-dimensional torus.
Further influential work is due to M.~Hairer \cite{Ha} on the construction of $\varphi ^4_3$-model on a three-dimensional torus, giving hope for an alternative complete constructive approach to quantum field models by pure methods of stochastic analysis and singular stochastic PDEs (abbreviated as SPDEs).
This was further developed by M.~Gubinelli, P.~Imkeller and N.~Perkowski \cite{GIP}, using the theory of controlled rough paths in Besov spaces, followed by work by ourselves \cite{AK20} and \cite{AK25}, M.~Gubinelli and M.~Hofmanov{\'a} \cite{GuHo2}, for $\varphi ^4_3$ in the whole ${\mathbb R}^3$ space (see also e.g. \cite{AlDVGu1} for elliptic quantization and \cite{DVGu}, \cite{GKO24} for hyperbolic methods.)
Even for the case of the less singular $P(\varphi )_2$-models it became then relevant to see how far the direct stochastic analytic and SPDEs methods could serve for a self-contained alternative construction of the probability measures underlying such models.
This is one of the purposes of our present article dedicated to $2$-dimensional methods of the $P(\varphi )_2$-type.\footnote{A follow up article in the same spirit on the $\varphi ^4_3$-model is in preparation \cite{AK(Phi43preprint)}, and there many more references to other authors work, particularly relating to \cite{GuHo2} will be provided.}
Before we pass to pass to a more detailed description of the present paper let us mention that one particular aspect of our approach (as in \cite{AK25} and \cite{AK(Phi43preprint)}) is to use a rotation invariant approximation so that rotation invariance of the limit is assured (that is not the case when the more common lattice on tori methods are used, that in turn however secure translation invariance in the limit).
Under this aspect let us mention that a recent paper \cite{DDJ24} uses a stochastic quantization method different from ours for the construction of a $\varphi ^4_2$-model  by a rotation invariant approximation, namely starting from a construction of a model on a $2$-dimensional sphere in ${\mathbb R}^3$ followed by a stereographic projection (for related stochastic hyperbolic construction on compact manifolds, see \cite{ORT23}).
In Section~1.2 we explain our setting and present our main results and the structure of our paper.

\subsection{Setting and main results}\label{sec:mainthm}

Denote the spaces of Schwartz-class functions and of tempered distributions by ${\mathcal S}({\mathbb R}^2)$ and ${\mathcal S}'({\mathbb R}^2)$, respectively, and denote this pairing by $\langle \cdot , \cdot \rangle$.
We remark that the pairing $\langle \cdot , \cdot \rangle$ of ${\mathcal S}({\mathbb R}^2)$ and ${\mathcal S}'({\mathbb R}^2)$ is given by the extension of the inner product on $L^2(dx):= L^2({\mathbb R}^2, dx)$.
Let ${\mathcal F}$ and ${\mathcal F}^{-1}$ be the Fourier transform and the inverse Fourier transform operators on ${\mathbb R}^2$.

To introduce approximations of $P(\Phi ) _2$-measures, we prepare some functions and operators.
Let $\psi$ be a non-negative $C^\infty $-function on ${\mathbb R}^2$ such that $\psi (\xi ) =1$ for $|\xi| \leq 1$, $\psi (\xi )=0$ for $|\xi | \geq 2$ and $\psi (\xi ) = \psi (-\xi )$ for $\xi \in {\mathbb R}^2$, and let $\rho$ be a non-negative $C^\infty $-function on ${\mathbb R}^2$ such that $\rho (x) =1$ for $|x| \leq 1$ and $\rho (x)=0$ for $|x| \geq 2$.
For $M, N\in {\mathbb N}$ define $P_N$, $P_{M,N}$ and $P_{M,N}^*$ as the mappings from ${\mathcal S}'({\mathbb R}^2)$ to ${\mathcal S}'({\mathbb R}^2)$ given by
\begin{align*}
P_N f (x) &:= {\mathcal F}^{-1} \left[ \psi _N ({\mathcal F} f) \right] (x),\\
P_{M,N} f (x) &:= \rho _M (x) P_N f (x) ,\\
P_{M,N}^* f(x) &:= P_N (\rho _M f) (x), 
\end{align*}
for $f\in {\mathcal S}'({\mathbb R}^2)$, where
\begin{align*}
\psi _N (\xi ) &:= \psi (2^{-N} \xi) , \quad \xi \in {\mathbb R}^2 \\
\rho _M (x)&:= \rho (M^{-1} x), \quad x\in {\mathbb R}^2 .
\end{align*}
Note that $P_{M,N}^*$ is the dual operator of $P_{M,N}$ with respect to $L^2(dx)$.

Let $m_0\in (0,\infty )$ be a fixed constant interpreted as the mass of the underlying Euclidean free field.
Define the renormalization constant $C^{(N)}$ by
\[
C^{(N)} := \left\langle [2(m_0^2-\triangle )]^{-1} P_N^2 \delta _0, \delta _0 \right\rangle ,
\]
where $\delta _x$ is the Dirac delta function with support at $x$, and $\triangle$ is the Laplacian on ${\mathbb R}^2$.
Then, by the Parseval-Plancherel identity we have
\begin{equation}\label{eq:renormalizationconst}
C^{(N)} = \left\langle [2(m_0^2 + |\cdot |^2 )]^{-1} \psi_N^2 {\mathcal F}\delta _0, {\mathcal F}\delta _0 \right\rangle = \int _{{\mathbb R}^2} \frac{\psi (2^{-N} \xi )^2}{2(m_0^2 +|\xi |^2)}d\xi .
\end{equation}
Hence, we have
\begin{align*}
C^{(N)} &= \int _{|\xi|\leq 2^N} \frac{d\xi}{2(m_0^2 +|\xi |^2)} + \int _{|\xi|> 2^N} \frac{\psi (2^{-N} \xi )^2}{2(m_0^2 +|\xi |^2)} d\xi \\
&= \frac{\pi}{2} \left( \log (m_0^2 + 2^{2N}) - \log m_0 ^2 \right) + \int _{|\xi|>1} \frac{\psi ( \xi )^2}{2( 2^{-2N} m_0^2 + |\xi |^2)} d\xi \\
&= \pi N \log 2 - \pi \log m_0 + \frac{1}{2} \int _{|\xi|>1} |\xi |^{-2} \psi ( \xi )^2 d\xi + O(2^{-2N})
\end{align*}
as $N \rightarrow \infty$.
This implies
\begin{equation}\label{eq:CN}
\lim _{N\rightarrow \infty} \frac{C^{(N)}}{\log 2^N} = \lim _{N\rightarrow \infty} \frac{C^{(N)}}{N\log 2} = \pi.
\end{equation}

Let $\mu _0$ be the free field measure with a positive mass $m_0$, i.e. the centered Gaussian measure on ${\cal S}'({\mathbb R}^2)$ with the covariance operator $[2(-\triangle + m_0^2)]^{-1}$.
To introduce the Wick product, let $H_k(x,c)$ be the $k$th Hermite polynomial with scale $c$ ($c\in (0,\infty )$), which is defined by the condition that $H_k(x,c)$ is the $k$th order polynomial in $x$ satisfying 
\begin{equation}\label{eq:Hermite}
e^{tx -\frac{1}{2}c t^2} = \sum _{k=0}^\infty \frac{t^k}{k!} H_k(x;c), \quad t,x\in {\mathbb R}.
\end{equation}
For brevity of notation, we denote $H_k (P_N \phi ; C^{(N)})$ and $H_k (P_{M,N} \phi ; C^{(N)})$ by $(P_N \phi) ^{\diamond k}$ and $(P_{M,N} \phi) ^{\diamond k}$, respectively, for $\phi \in {\cal S}'({\mathbb R}^2)$.
Since an explicit calculation implies
\[
\int _{{\cal S}'({\mathbb R}^2)} (P_N \phi )(x)^2 \mu _0(d\phi ) = \int _{{\mathbb R}^2} \left( [2(-\triangle + m_0^2)]^{-1} P_N \delta _x\right) (y) (P_N \delta _x) (y) dy = C^{(N)},
\]
$(P_N \phi) ^{\diamond k}$ is associated to the $k$-order Wick product with respect to $\mu _0$.
Similarly we see that $(P_{M,N} \phi) ^{\diamond k}$ is associated to the $k$-order Wick product with respect to $\mu _0$.

Now we define approximate $P(\Phi ) _2$-measures with respect to the polynomial $\sum _{k=1}^{2m} \frac{a_k}{k} x^k $ with $m\in {\mathbb N}$ and $\{ a_k\} _{k=1}^{2m} \subset {\mathbb R}$ satisfying $a_{2m} >0$.
Let $\lambda _0\in (0,\infty )$ and let $\lambda \in (0,\lambda _0]$ be the coupling constant.
As the interaction of the field, we define a function $U_{M,N}$ on ${\cal S}'({\mathbb R}^2)$ by
\begin{equation}\label{eq:UMN}
U_{M,N}(\phi )  := \int _{{\mathbb R}^2} \sum _{k=1}^{2m} \frac{a_k}{k} (P_{M,N} \phi ) (x)^{\diamond k} dx
\end{equation}
for $\phi \in {\mathcal S}'({\mathbb R}^2)$, and consider the probability measure $\mu _{M,N}$ on ${\cal S}'({\mathbb R}^2)$ given by
\begin{equation}\label{eq:muMN}
\mu _{M,N} (d\phi ) = \frac{1}{\widetilde{Z}_{M,N}} \exp \left( -\lambda U_{M,N}(\phi ) \right) \mu _0 (d\phi) ,
\end{equation}
where $\widetilde{Z}_{M,N}$ is the normalizing constant (so that the total mass of $\mu _{M,N}$ is $1$).
We remark that $\{ \mu _{M,N}\}$ is an approximation sequence for the $P(\Phi )_2$-measure with respect to the polynomial $\sum _{k=1}^{2m} \frac{a_k}{k} x^k $, and the coupling constant $\lambda$ is not included in $U_{M,N}$.

\begin{rem}
The definition of $U_{M,N}$ is a little different from the one in \cite{AK25} for the $\Phi ^4_3$-case.
In the case of three dimensions we need namely a second renormalization constant, whose term has the order $\lambda ^2$.
However, in the case of two dimensions, we need only one renormalization constant $C^{(N)}$, and the term has the order $\lambda$.
So, for the convenience of the notation, we do not include the coupling constant $\lambda$ in $U_{M,N}$.
\end{rem}

Let $\dot{W}_t (x)$ be a (centered) Gaussian white noise given by the time derivative of the $L^2(dx)$-cylindrical Brownian motion $W_t(x)$ (in the variable $t$ and in the space variable $x\in {\mathbb R}^2$).
Consider the stochastic partial differential equation (SPDE) coming from the stochastic quantization equation corresponding to the measure $\mu _{M,N}$ with initial condition $\xi _{M,N}$:
\begin{equation}\label{eq:SDEN3}\left\{ \begin{array}{rl}
\displaystyle \partial _t X_t^{M,N}(x)
&\displaystyle \!\!\! = \dot{W}_t(x) - (-\triangle +m_0^2) X_t^{M,N}(x) \\[3mm]
&\displaystyle \quad \!\!\! - \lambda P_{M,N}^* \left( \sum _{k=0}^{2m-1} a_{k+1} (P_{M,N} X_t^{M,N})^{\diamond k} (x) \right) ,\\
\displaystyle X_0^{M,N}(x)
&\displaystyle \!\!\! = \xi _{M,N} (x), \quad t\in [0,\infty ),\ x\in {\mathbb R}^2 .
\end{array}\right. \end{equation}
The stochastic quantization equation \eqref{eq:SDEN3} is obtained by the log-derivative of $\mu _{M,N}$, and for the calculation we applied the fact
\[
\frac{d}{dx} H_k(x;c) = k H_{k-1}(x,c).
\]
Supplementary we introduce the Ornstein-Uhlembeck process
\[
Z_t = \zeta + \int _0^t e^{(t-s)(\triangle -m_0^2)} dW_s
\] 
We choose the initial conditions $\xi _{M,N}$ and $\zeta$ so that $\xi _{M,N}$ and $\zeta$ are ${\cal S}'({\mathbb R}^2)$-valued random variables with laws $\mu _{M,N}$ and $\mu _0$, respectively, independent of $\dot{W}_t (x)$, and that the pair $(X_t^{M,N}, Z_t)$ would be a stationary process.
For the possibility of the choice of $(\xi _{M,N} ,\zeta )$, see the discussion after \cite[Theorem~4.1]{AK25}.

The equation \eqref{eq:SDEN3} is better than the equation treated in \cite{AK25}, because the dimension of the variable $x$ is two (the dimension is three in \cite{AK25}).
To clarify this point, we use the notation of the weighted Besov spaces in Section~\ref{sec:weightedBesov}.
Let $\nu (x) := (1+ a |x|^2)^{-\sigma /2}$ for $x\in {\mathbb R}^2$ and some $\sigma \in (2,\infty )$ where $a \in (0,\infty )$ is chosen to hold that
\begin{equation}\label{eq:choicea}
0< a \leq \frac{4 m_0^2 }{\sigma ^2},
\end{equation}
and denote the $L^p$-spaces, Sobolev spaces and Besov spaces with weight function  $\nu$ by $L^p(\nu )$, $W^{s,p}(\nu )$ and $B_{p,r}^s(\nu )$, respectively (see Section \ref{sec:weightedBesov} for the details of the definition and their properties).
For the brevity of the notation, we set $B_{p}^s(\nu ) := B_{p,\infty }^s(\nu )$.
Note that $\nu \in L^1(dx)$.
In the two-dimensional case $Z_t$ is realized by a continuous stochastic process on the state space $B_\infty ^{-\varepsilon}(\nu )$ for any $\varepsilon \in (0,\infty)$, while in the three-dimensional case we have the state space $B_\infty ^{-\frac{1}{2}-\varepsilon}(\nu )$ with $\sigma \in (3,\infty )$.
The low singularity of $Z_t$ in the two dimensional case enables us to control the solution $X_t^{M,N}$ to \eqref{eq:SDEN3} more easily than in the three-dimensional case.
Indeed, by a similar and much simpler argument than in \cite{AK25} we are able to construct the limit process $X$ of $X_t^{M,N}$ and the associated stationary measure $\mu$ as $M,N\rightarrow \infty$, as in the following theorem corresponding to \cite[Theorem~1.1]{AK25}.

\begin{thm}
\label{thm:Main1AK25}
Let $\{ M_N: N\in {\mathbb N}\}$ be a given ${\mathbb N}$-valued sequence such that $\lim _{N\rightarrow \infty} M_N =\infty$ and
\[
\lim _{N\rightarrow \infty} M_N 2^{-\delta N} =0
\]
for all $\delta \in (0,1]$.
Then, for $\varepsilon \in (0,1]$ sufficiently small, there exists a sequence $\{ X^{M_{N(k)},N(k)}; k\in {\mathbb N}\}$ such that $\lim _{k\rightarrow \infty} N(k) =\infty$ and $\{ X^{M_{N(k)},N(k)}: k\in {\mathbb N}\}$ converges in law on $C\left( [0,\infty ); B_{\frac{2m}{2m-1}}^{-\varepsilon }(\nu ^m) \right) $.
Moreover, if $X$ is the limit in law of $\{ X^{M_{N(k)},N(k)}: k\in {\mathbb N}\}$ on $C([0,\infty ); B_{\frac{2m}{2m-1}}^{-\varepsilon }(\nu ^m)$, then $X$ is a continuous stationary process on $B_{\frac{2m}{2m-1}}^{-\varepsilon }(\nu ^m)$ and the limit probability measure $\mu$ in the weak convergence sense of the associated subsequence $\{ \mu _{M_{N(k)}, N(k)}\}$ is a stationary measure for $X$.
\end{thm}

%

The proof of Theorem~\ref{thm:Main1AK25} is given in Section~\ref{sec:proofsmain}.
As mentioned above, we prove it by following the arguments in \cite{AK25}.

\begin{thm}
\label{thm:Main2AK25}
Let $\mu$ be the measure obtained in Theorem \ref{thm:Main1AK25}.
Then, $\mu$ has the following properties:
\begin{enumerate}

\item \label{thm:measure4}
For any $\beta \in (0,\infty )$ and sufficiently small $\theta >0$, it holds that
\[
\int _{{\cal S}'({\mathbb R}^2)} \exp \left( \beta \left\| \phi \right\| _{B_{2}^{-\varepsilon} (\nu)} ^\theta \right) \mu (d\phi) < \infty .
\]
In particular, for all $p\in [1,\infty )$
\[
\int _{{\cal S}'({\mathbb R}^2)} \left\| \phi \right\| _{B_{2}^{-\varepsilon} (\nu)} ^p \mu (d\phi) < \infty .
\]

\item \label{thm:measure4b}
For each $p\in [2, \infty)$
\[
\int _{{\cal S}'({\mathbb R}^2)} \left\| \phi \right\| _{B_{p}^{-\varepsilon} (\nu ^{\frac{p}{2}})} ^2 \mu (d\phi) < \infty .
\]
In particular, the support of $\mu$ is included in $B_{p}^{-\varepsilon} (\nu ^{\frac{p}{2}})$.

\item \label{thm:measure2}
If the functions $\psi$ and $\rho$, which are used to define the approximation of the $P(\Phi )_2$-measure, are chosen to be radially symmetric, then $\mu$ is rotation and reflection invariant, i.e. 
\[
\int _{{\cal S}'({\mathbb R}^2)} f(\phi ) \mu (d\phi ) = \int _{{\cal S}'({\mathbb R}^2)} f( \theta \phi ) \mu (d\phi ) , \quad f\in C_b ({\mathcal S}'({\mathbb R}^2)), \ \theta \in {\rm O}(2)
\]
where ${\rm O}(2)$ is the orthogonal group on ${\mathbb R}^2$ and $(\theta \phi )(x) := \phi (\theta x)$ for $x\in {\mathbb R}^2$.



\item \label{thm:reflectionpositive}
Assume that $\psi$ and $\rho$ are radially symmetric as in \ref{thm:measure2}.
For $f\in {\mathcal S}({\mathbb R}^2)$, define $f^\dagger \in {\mathcal S}({\mathbb R}^2)$ by $f^\dagger (x_1,x_2):= f(-x_1,x_2)$ for $(x_1,x_2) \in {\mathbb R}^2$.
If $\psi^\dagger = \psi $ and $\rho ^\dagger  =\rho$, then $\mu$ has the reflection positivity property i.e. 
\[
\int \overline{F^\dagger (\phi )} F (\phi ) \mu (d\phi ) \geq 0
\]
( $\overline{\, \cdot \,}$ means complex conjugation) for any $F\in C_b({\mathcal S}'({\mathbb R}^2); {\mathbb C})$ given by
\[
F(\phi ) = \sum _{j=1}^n b_j e^{\sqrt{-1}\langle f_j , \phi \rangle}
\]
for some $b_1,b_2, \dots , b_n \in {\mathbb C}$, $f_1, f_2 ,\dots , f_n\in {\mathcal S}({\mathbb R}^2_+)$ and $n\in {\mathbb N}$, where ${\mathcal S}({\mathbb R}^2_+)$ is the set of functions $f \in {\mathcal S}({\mathbb R}^3)$ with support in $\{ (x_1,x_2,x_3); x_1> 0\}$, and $F^\dagger$ is defined by
\[
F^\dagger (\phi ) = \sum _{j=1}^n a_j e^{\sqrt{-1}\langle f_j^\dagger , \phi \rangle} .
\]

\item \label{thm:subGaussian}
For any $f\in C_0^\infty ({\mathbb R}^2)$ such that $\sup _{x\in {\mathbb R}^2} |f(x)| \leq 1$, and any $\delta \in (0, \frac{\lambda a_{2k}}{k} )$, it holds that
\[
\int _{{\cal S}'({\mathbb R}^2)} \exp (\delta \langle f, \phi \rangle ^{2m} ) \mu (d\phi ) < \infty .
\]

\item \label{thm:nontrivial}
$\mu$ is not a Gaussian measure on ${\cal S}'({\mathbb R}^2)$.
Here, the definition that a measure $\mu$ on ${\cal S}'({\mathbb R}^d)$ is a Gaussian measure is that for any $n\in {\mathbb N}$ and $f_1,f_2,\dots ,f_n \in {\cal S}({\mathbb R}^d)$, $(\langle f_1,\phi \rangle , \langle f_2,\phi \rangle , \dots , \langle f_n,\phi \rangle )$ has an $n$-dimensional Gaussian distribution under $\mu (d\phi )$.
\end{enumerate}
\end{thm}

\begin{rem}
{Theorem~{\ref{thm:Main2AK25}\ref{thm:measure4b}}}, {\ref{thm:measure2}} and {\ref{thm:nontrivial}} are associated with Theorem~\ref{thm:Main2AK25}{\rm{(iii)}}, {\rm{(i)}} and {\rm{(iv)}} respectively, and Theorem~{\ref{thm:Main2AK25}\ref{thm:measure4}} is associated with \cite[Corollary~2.4]{AK(Phi43preprint)}.
\end{rem}

Similarly to \cite{AK25}, we let $C$ be a positive constant depending on $m$, $\max_{k=1,2,\dots ,2m}|a_k|$, $\lambda _0$, $\varepsilon$, $\eta$, $\gamma$ and $T$, and let $K_{M,N}$ be any term of the form $C(1+M^\kappa 2^{-\delta N})$ with some $\kappa \in {\mathbb N}$ and $\delta \in (0,1]$.
Also let $Q$ be a positive polynomial built with 
\[
2^{-\beta N} \sup _{t\in [0,T]} \left\| (P_{M,N} Z_t)^{\diamond k} \right\| _{B_p^{-\varepsilon}(\nu )}
\]
for $\beta \in [0,\infty )$, $p\in [1,\infty )$ and $\varepsilon \in (0,1]$ with coefficients depending on on $m$, $\max_{k=1,2,\dots ,2m}|a_k|$, $\lambda _0$, $\varepsilon$, $\eta$, $\gamma$ and $T$.
As we will see in Proposition~\ref{prop:Z}, $Q$ is integrable with respect to the underlying probability measure and has uniform bound $E[Q] \leq C$ in $M,N\in {\mathbb N}$.
This is the reason why we do not mind the dependence of $Q$ on $M$ and $N$.

The organization of the rest of the present paper is as follows.
In Section~\ref{sec:estsolution}, we apply the method of the singular stochastic partial differential equations to our model and obtain a priori estimates which are needed for the tightness of the approximation process $X^{M,N}$.
In Section~\ref{sec:expint}, we give a priori estimate for the stretched exponential integrability by following the argument in \cite{AK(Phi43preprint)}.
The obtained estimate in Section~\ref{sec:expint} improves the a priori estimates obtained in Section~\ref{sec:estsolution}.
We give the proofs of Theorems~\ref{thm:Main1AK25} and \ref{thm:Main2AK25}{\ref{thm:measure4}}, {\ref{thm:measure4b}} and {\ref{thm:measure2}} in Section~\ref{sec:proofsmain}, by applying the results in Sections~\ref{sec:estsolution}~and~\ref{sec:expint}.
Section~\ref{sec:RP} presents the proof of the reflection positivity (Theorem~\ref{thm:Main2AK25}\ref{thm:reflectionpositive}) of the $P(\Phi )_2$-measure obtained in Theorem~\ref{thm:Main1AK25}.
The strategy of the proof is same as that of \cite{AK25}, and this part fills the gap appeared in the argument of the proof of the reflection positivity in \cite{AK25} in the case of two dimension.
In Section~\ref{sec:subGaussian} we prove the sub-Gaussianity (Theorem~\ref{thm:Main2AK25}\ref{thm:subGaussian}) of the $P(\Phi )_2$-measure obtained in Theorem~\ref{thm:Main1AK25}.
Section~\ref{sec:subGaussian} also presents the nontriviality (Theorem~\ref{thm:Main2AK25}\ref{thm:nontrivial}) by applying the sub-Gaussianity.
Sections~\ref{sec:weightedBesov}~and~\ref{sec:Nelson} are appendix.
In Section~\ref{sec:weightedBesov} we give the definitions and properties of weighted Besov spaces and paraproducts, which are applied through the present paper.
In Section~\ref{sec:Nelson} we give the Nelson estimate with explicit dependence on the constants in the assumption.
The result in Section~\ref{sec:Nelson} is applied in the proof of the reflection positivity.

\subsection*{Acknowledgment}

The second named author gratefully acknowledges support by the JSPS grants KAKENHI grant numbers 22H00099 and 23K20801, and the hospitality for the stays of the Hausdorff Center of Mathematics of the University of Bonn.

\subsection*{Declaration of AI use}
During writing this manuscript, we used AI to get BibTeX citation entries of some references.
The authors take full responsibility for the contents of this manuscript.

\section{Estimates of the shifted solution}\label{sec:estsolution}

In the case of the present paper (the two-dimensional case), we make uniform estimates for
\begin{equation}\label{eq:expansionX1}
Y_{t}^{M,N} := X_{t}^{M,N} - Z_t ,
\end{equation}
which satisfy the equation
\begin{equation}\label{eq:PDEX1}\begin{array}{l}
\displaystyle \partial _t Y^{M,N}_t + (- \triangle +m_0^2) Y^{M,N}_t\\
\displaystyle = -\lambda P_{M,N}^* \sum _{k=0}^{2m-1} a_{k+1} \sum _{l =0}^k \left( \begin{array}{c} k\\ l\end{array}\right) (P_{M,N} Z_t)^{\diamond (k-l)} \left( P_{M,N} Y_t^{M,N}\right) ^l .
\end{array}\end{equation}

\begin{prop}\label{prop:Z}
For any $k\in {\mathbb N}$, $p\in [1,\infty )$, $\alpha \in [0,\infty )$, $\varepsilon \in (0,1]$, and $M\in {\mathbb N}$, both $\{ 2^{-\alpha N} (P_N Z)^{\diamond k}\} _{N=1}^\infty$ and $\{ 2^{-\alpha N} (P_{M,N} Z)^{\diamond k}\} _{N=1}^\infty$ converge almost surely in $C([0,\infty ); B_{p,p}^{\alpha -\varepsilon}(\nu))$ and satisfy
\begin{align*}
\sup _{N\in {\mathbb N}} 2^{-p\alpha N} E\left[ \sup _{t\in [0,T]} \left\|  ( P_{N} Z_t)^{\diamond k} \right\| _{B_{p,p}^{\alpha -\varepsilon}(\nu )} ^p \right] < \infty , \\
\sup _{M,N\in {\mathbb N}} 2^{-p\alpha N} E\left[ \sup _{t\in [0,T]} \left\|  ( P_{M,N} Z_t)^{\diamond k} \right\| _{B_{p,p}^{\alpha -\varepsilon}(\nu )} ^p \right] < \infty .
\end{align*}
Furthermore, for $k\in {\mathbb N}$, $p\in [1,\infty)$ and $\varepsilon \in (0,1]$, there exists $\delta \in (0,1]$ such that
\[
\sup _{M,N\in {\mathbb N}} E\left[ \exp \left( \delta \left\| ( P_{M,N} Z_t)^{\diamond k} \right\| _{B_p^{-\varepsilon}(\nu )}^\frac{2}{k} \right) \right] <\infty .
\]
\end{prop}

\begin{proof}
The first and second assertions follow in the same way as the proof of \cite[Proposition~3.3]{AK25} and \cite[Proposition~B.1]{AK(Phi43preprint)}, respectively.
\end{proof}

\begin{prop}\label{prop:energy}
For $\varepsilon \in (0,1]$ and $t\in [0,T]$ it holds that
\begin{align*}
& \partial _t \left\| Y_t^{M,N}\right\| _{L^2(\nu)}^2 + m_0^2 \left\| Y_t^{M,N}\right\| _{L^2(\nu )}^2 + \left\| \nabla Y_t^{M,N}\right\| _{L^2(\nu )}^2 + \lambda \left\| P_{M,N} Y_t^{M,N} \right\| _{L^{2m}(\nu)}^{2m} \\
&\leq C M^{2m \sigma} 2^{-2m N} \left\| Y_t^{M,N} \right\| _{L^{2m}(\nu)}^{2m} + K_{M,N} Q .
\end{align*}
\end{prop}

\begin{proof}
Since
\begin{align*}
&\int _{{\mathbb R}^2} Y_t^{M,N} P_{M,N}^* \sum _{k=0}^{2m-1} a_{k+1} \sum _{l =0}^k \left( \begin{array}{c} k\\ l\end{array}\right) ( P_{M,N} Z_t)^{\diamond (k-l)} \left( P_{M,N} Y_t^{M,N}\right) ^l \nu dx\\
&= \sum _{k=0}^{2m-1} a_{k+1} \sum _{l =0}^k \left( \begin{array}{c} k\\ l\end{array}\right) \int _{{\mathbb R}^2} ( P_{M,N} Z_t)^{\diamond (k-l)} \left( P_{M,N} Y_t^{M,N}\right) ^{l+1} \nu dx\\
&\quad - \sum _{k=0}^{2m-1} a_{k+1} \sum _{l =0}^k \left( \begin{array}{c} k\\ l\end{array}\right) \int _{{\mathbb R}^2} \left( P_{M,N} Y_t^{M,N} - \frac{1}{\nu} P_{M,N} (\nu  Y_t^{M,N}) \right) \\
&\quad \hspace{5cm} \times ( P_{M,N} Z_t)^{\diamond (k-l)} \left( P_{M,N} Y_t^{M,N}\right) ^l \nu dx,
\end{align*}
in view of Proposition~\ref{prop:Besov} it holds that
\begin{align*}
&-\lambda \int _{{\mathbb R}^2} Y_t^{M,N} P_{M,N}^* \sum _{k=0}^{2m-1} a_{k+1} \sum _{l =0}^k \left( \begin{array}{c} k\\ l\end{array}\right) ( P_{M,N} Z_t)^{\diamond (k-l)} \left( P_{M,N} Y_t^{M,N}\right) ^l \nu dx\\
&\leq - \lambda a_{2m} \left\| P_{M,N} Y_t^{M,N}\right\| _{L^{2m}(\nu )}^{2m} \\
&\quad + \lambda a_{2m} \left\| P_{M,N} Y_t^{M,N} - \frac{1}{\nu} P_{M,N} (\nu  Y_t^{M,N}) \right\| _{L^{2m}(\nu )} \left\| P_{M,N} Y_t^{M,N}\right\| _{L^{2m}(\nu )}^{2m-1} \\
&\quad + C \sum _{\substack{k=0,1,\dots 2m-1\\ l=0,1,\dots ,k \\ (k,l)\neq (2m-1,2m-1)}} |a_{k+1}| \left( \begin{array}{c} k\\ l\end{array}\right) \left\| ( P_{M,N} Z_t)^{\diamond (k-l)}\right\| _{L^{\frac{2m}{2m-l-1}}(\nu )}\left\| P_{M,N} Y_t^{M,N}\right\| _{L^{2m}(\nu )}^{l+1}\\
&\quad + C \sum _{\substack{k=0,1,\dots 2m-1\\ l=0,1,\dots ,k \\ (k,l)\neq (2m-1,2m-1)}} |a_{k+1}| \left( \begin{array}{c} k\\ l\end{array}\right) \left\| P_{M,N} Y_t^{M,N} - \frac{1}{\nu} P_{M,N} (\nu  Y_t^{M,N}) \right\| _{L^{2m}(\nu )}  \\
&\quad \hspace{5cm}\times \left\| ( P_{M,N} Z_t)^{\diamond (k-l)}\right\| _{L^{\frac{2m}{2m-l-1}}(\nu )} \left\| P_{M,N} Y_t^{M,N}\right\| _{L^{2m}(\nu )}^{l} .
\end{align*}
Hence, by Lemma~\ref{lem:comP2} and Young's inequality for products, we have
\begin{equation}\label{eq:prop:energy01}\begin{array}{l}
\displaystyle -\lambda \int _{{\mathbb R}^2} Y_t^{M,N} P_{M,N}^* \sum _{k=0}^{2m-1} a_{k+1} \sum _{l =0}^k \left( \begin{array}{c} k\\ l\end{array}\right) ( P_{M,N} Z_t)^{\diamond (k-l)} \left( P_{M,N} Y_t^{M,N}\right) ^l \nu dx\\
\displaystyle \leq - \frac{\lambda a_{2m}}{2} \left\| P_{M,N} Y_t^{M,N}\right\| _{L^{2m}(\nu )}^{2m} + C M^{2m\sigma} 2^{-2m N} \left\| Y_t^{M,N} \right\| _{L^{2m}(\nu )}^{2m} + Q .
\end{array}\end{equation}
From \eqref{eq:PDEX1} and this inequality with a sufficiently small $\delta$, it follows that
\begin{align*}
&\partial _t \left\| Y_t^{M,N} \right\| _{L^2(\nu )}^2 \\
&= \int _{{\mathbb R}^2} Y_t^{M,N} \partial _t Y_{t}^{M,N} \nu dx \\
&= \int _{{\mathbb R}^2} Y_t^{M,N} (\triangle -m_0^2) Y_{t}^{M,N} \nu dx \\
&\quad -\lambda \int _{{\mathbb R}^2} Y_t^{M,N} P_{M,N}^* \sum _{k=0}^{2m-1} a_{k+1} \sum _{l =0}^k \left( \begin{array}{c} k\\ l\end{array}\right) ( P_{M,N} Z_t)^{\diamond (k-l)} \left( P_{M,N} Y_t^{M,N}\right) ^l \nu dx\\
&\leq - m_0^2 \int _{{\mathbb R}^2} (Y_{t}^{M,N})^2 \nu dx - \int _{{\mathbb R}^2} \left| \nabla Y_t^{M,N}\right| ^2 \nu dx - \int _{{\mathbb R}^2} Y_t^{M,N} (\nabla Y_{t}^{M,N}) \cdot (\nabla \log \nu ) \nu dx \\
&\quad - \frac{\lambda a_{2m}}{2} \left\| P_{M,N} Y_t^{M,N}\right\| _{L^{2m}(\nu )}^{2m} + CM^{2m\sigma} 2^{-2m N} \left\| Y_t^{M,N} \right\| _{L^{2m}(\nu )}^{2m} + Q.
\end{align*}
Therefore, by the fact following from \eqref{eq:choicea} that 
\[
|\nabla \log \nu (x)| = \frac{\sigma a |x|}{1+a|x|^2} \leq \frac{\sigma \sqrt{a}}{2} \leq \sqrt{m_0^2} ,
\]
we obtain the assertion.
\end{proof}

\begin{prop}\label{prop:propHolderest}
For $q\in \left[ 1, \frac{2m}{2m-1}\right)$, $\eta \in (0,1]$, sufficiently small $\varepsilon \in \left( 0, \frac{1}{m^2}\right)$ depending on $m$, and $\alpha , \gamma \in \left( 0,\frac{1}{m} \right]$ such that
\[
2\gamma + \alpha + \varepsilon < \frac{1}{m},
\]
it holds that
\begin{align*}
&\sup _{s,t\in [0,T]: s<t} \frac{s^\eta \left\| Y_t^{M,N} - Y_s^{M,N}\right\| _{B_{q}^{\alpha} (\nu ^m)}}{(t-s)^{\gamma}}\\
&\leq \sup _{s\in [0,T]} s^\eta \left\| Y_s^{M,N}\right\| _{B_{q}^{\alpha +2\gamma} (\nu ^m)}  + K_{M,N} Q \\
&\quad + C \int _0^T \left( \left\| Y_u^{M,N}\right\| _{L^2(\nu )}^2 + \left\| \nabla Y_u^{M,N}\right\| _{L^2(\nu )}^2 + \lambda \left\| P_{M,N} Y_u^{M,N} \right\| _{L^{2m}(\nu)}^{2m} \right) du .
\end{align*}
\end{prop}

\begin{proof}
Since the mild form of the solution $Y^{M,N}$ of \eqref{eq:PDEX1} yields
\begin{align*}
&Y_t^{M,N} - Y_s^{M,N} \\
&= \left( e^{(t-s)(\triangle -m_0^2)} - I \right) Y_s^{M,N} \\
&\quad -\lambda P_{M,N}^* \sum _{k=0}^{2m-1} a_{k+1} \sum _{l =0}^k \left( \begin{array}{c} k\\ l\end{array}\right) \int _s^t e^{(t-u)(\triangle -m_0^2)} ( P_{M,N} Z_u)^{\diamond (k-l)} \left( P_{M,N} Y_u^{M,N}\right) ^l du ,
\end{align*}
by Proposition~\ref{prop:Besov} and Lemma~\ref{lem:comP1} we have
\begin{align*}
&\left\| Y_t^{M,N} - Y_s^{M,N}\right\| _{B_{q}^{\alpha} (\nu ^m)} \\
&\leq (t-s)^\gamma \left\| Y_s^{M,N}\right\| _{B_{q}^{\alpha +2\gamma} (\nu ^m)} \\
&\quad + \lambda K_{M,N} \sum _{k=0}^{2m-1} \sum _{l =0}^k \int _s^t (t-u)^{-\frac{\alpha + \varepsilon}{2}} \left\| ( P_{M,N} Z_u)^{\diamond (k-l)} \left( P_{M,N} Y_u^{M,N}\right) ^l \right\| _{B_{q}^{-\frac{\varepsilon}{2}} (\nu ^m)} du \\
&\leq (t-s)^\gamma \left\| Y_s^{M,N}\right\| _{B_{q}^{\alpha +2\gamma} (\nu ^m)} + \lambda K_{M,N} \int _s^t (u-s)^{-\frac{\alpha + \varepsilon}{2}} \left\| \left( P_{M,N} Y_u^{M,N}\right) ^{2m-1} \right\| _{B_{q}^{-\frac{\varepsilon}{2}} (\nu ^m)} du \\
&\quad + \lambda K_{M,N} Q \sum _{k=0}^{2(m-1)} \int _s^t (t-u)^{-\frac{\alpha + \varepsilon}{2}} \left\| \left( P_{M,N} Y_u^{M,N}\right) ^k \right\| _{B_{\frac{2m}{2m-1}}^{\varepsilon} (\nu ^m)} du \\
&\leq (t-s)^\gamma \left\| Y_s^{M,N}\right\| _{B_{q}^{\alpha +2\gamma} (\nu ^m)} + \lambda K_{M,N} \int _s^t (u-s)^{-\frac{\alpha + \varepsilon}{2}} \left\| P_{M,N} Y_u^{M,N} \right\| _{L^{2m} (\nu ^m)}^{2m-1} du \\
&\quad + \lambda K_{M,N} Q \left( 1+ \int _s^t (t-u)^{-\frac{\alpha + \varepsilon}{2}} \left\| P_{M,N} Y_u^{M,N}\right\| _{B_{2m}^{\varepsilon} (\nu ^m)}^{2(m-1)} du \right) .
\end{align*}
Hence, by noting that $\gamma + \frac{\alpha + \varepsilon}{2} < \frac{1}{2m}$, we have
\begin{equation}\label{eq:propHolderest01}\begin{array}{l}
\displaystyle \sup _{s,t\in [0,T]: s<t} \frac{s^\eta \left\| Y_t^{M,N} - Y_s^{M,N}\right\| _{B_{q}^{\alpha} (\nu)}}{(t-s)^{\gamma}} \\
\displaystyle \leq \sup _{s\in [0,T]} s^\eta \left\| Y_s^{M,N}\right\| _{B_{q}^{\alpha +2\gamma} (\nu ^m)}  + K_{M,N} Q + \lambda C \int _0^T \left\| P_{M,N} Y_u^{M,N} \right\| _{L^{2m} (\nu ^m)}^{2m} du \\
\displaystyle \quad + \lambda K_{M,N} Q \sup _{s,t\in [0,T]: s<t} s^\eta \int _s^t (t-u)^{-\gamma -\frac{\alpha + \varepsilon}{2}} \left\| P_{M,N} Y_u^{M,N}\right\| _{B_{2m}^{\varepsilon} (\nu ^m)}^{2(m-1)} du .
\end{array}\end{equation}
On the other hand, with $\theta _{\varepsilon}:= \frac{1- \sqrt{\varepsilon}}{1+\sqrt{\varepsilon}}$ and $\varepsilon \in \left( 0, \frac{1}{m^2}\right)$ it follows from Proposition~\ref{prop:Besov} that for any $\delta \in (0,1]$
\begin{align*}
&\left\| P_{M,N} Y_u^{M,N}\right\| _{B_{2m}^{\varepsilon} (\nu ^m)}^{2(m-1)} \\
&\leq C \left\| P_{M,N} Y_u^{M,N}\right\| _{B_{2m}^{-\varepsilon} (\nu ^m)}^{2(m-1)\theta _{\varepsilon}} \left\| P_{M,N} Y_u^{M,N}\right\| _{B_{2m}^{\sqrt{\varepsilon}} (\nu ^m)}^{2(m-1)(1-\theta _{\varepsilon})} \\
&\leq C \left\| P_{M,N} Y_u^{M,N}\right\| _{L^{2m}(\nu ^m)}^{2(m-1)\theta _{\varepsilon}} \left\| P_{M,N} Y_u^{M,N}\right\| _{B_{2}^{1-\varepsilon} (\nu )}^{2(m-1)(1-\theta _{\varepsilon})}\\
&\leq \delta \left\| P_{M,N} Y_u^{M,N}\right\| _{L^{2m}(\nu ^m)}^{2m} + C \delta ^{-\frac{(m-1)\theta _\varepsilon}{\theta _\varepsilon + m(1- \theta _\varepsilon )}} \left\| P_{M,N} Y_u^{M,N}\right\| _{B_{2}^{1-\varepsilon} (\nu )}^{\frac{2m(m-1)(1-\theta _{\varepsilon})}{\theta _\varepsilon + m(1-\theta _\varepsilon )}} .
\end{align*}
Hence, by taking $\varepsilon \in \left( 0, \frac{1}{m^2}\right)$ sufficiently small, we obtain
\begin{align*}
&\left\| P_{M,N} Y_u^{M,N}\right\| _{B_{2m}^{\varepsilon} (\nu ^m)}^{2(m-1)} \\
&\leq \delta \left( \left\| P_{M,N} Y_u^{M,N}\right\| _{B_{2}^{1-\varepsilon} (\nu )} ^2 + \left\| P_{M,N} Y_u^{M,N}\right\| _{L^{2m}(\nu ^m)}^{2m} \right) + C \delta ^{-\frac{(m-1)\theta _{\varepsilon}}{\theta _\varepsilon - m(m-2) (1-\theta _{\varepsilon})}} \\
&\leq \delta \left( C \left\| Y_u^{M,N}\right\| _{W^{1,2} (\nu )} ^2 + \left\| P_{M,N} Y_u^{M,N}\right\| _{L^{2m}(\nu)}^{2m} \right) + C \left( 1+ \delta ^{-m} \right) .
\end{align*}
Hence, by choosing $\delta$ which cancels $K_{M,N} Q s^\eta (t-u)^{-\gamma -\frac{\alpha + \varepsilon}{2}}$ in \eqref{eq:propHolderest01}, we have
\begin{align*}
&\sup _{s,t\in [0,T]: s<t} \frac{s^\eta \left\| Y_t^{M,N} - Y_s^{M,N}\right\| _{B_{q}^{\alpha} (\nu ^m)}}{(t-s)^{\gamma}} \\
&\leq \sup _{s\in [0,T]} s^\eta \left\| Y_s^{M,N}\right\| _{B_{q}^{\alpha +2\gamma} (\nu ^m)}  + K_{M,N} Q \\
&\quad + C \int _0^T \left( \left\| Y_u^{M,N}\right\| _{L^2(\nu )}^2 + \left\| \nabla Y_u^{M,N}\right\| _{L^2(\nu )}^2 + \lambda \left\| P_{M,N} Y_u^{M,N} \right\| _{L^{2m}(\nu)}^{2m} \right) du \\
&\quad + K_{M,N} Q \sup _{s\in [0,T]} s^\eta \int _s^T (u-s)^{-m\left( \gamma +\frac{\alpha + \varepsilon}{2} \right)} du
\end{align*}
From this, we obtain the assertion of the present proposition.
\end{proof}

\begin{prop}\label{prop:regularityest}
For $q\in \left[ 1, \frac{2m}{2m-1}\right)$, $\eta \in (0,1]$, sufficiently small $\varepsilon \in \left( 0, \frac{1}{m^2}\right)$ depending on $m$, and $\alpha \in \left( 0,\frac{1}{m} \right]$ such that
\[
\alpha + \varepsilon < \frac{1}{m},
\]
it holds that
\begin{align*}
&\sup _{r\in [0,t]} \left( r^\eta \left\| Y_r^{M,N}\right\| _{B_{q}^{\alpha} (\nu ^m)} \right) \\
&\leq C\left\| Y_0^{M,N}\right\| _{B_q^{\alpha -2\eta} (\nu)} + K_{M,N} Q \\
&\quad + C \int _0^T \left( \left\| Y_u^{M,N}\right\| _{L^2(\nu )}^2 + \left\| \nabla Y_u^{M,N}\right\| _{L^2(\nu )}^2 + \lambda \left\| P_{M,N} Y_u^{M,N} \right\| _{L^{2m}(\nu)}^{2m} \right) du .
\end{align*}
\end{prop}

\begin{proof}
The mild form of the solution $Y^{M,N}$ of \eqref{eq:PDEX1} implies that
\begin{align*}
Y_t^{M,N} &= e^{t(\triangle -m_0^2)} Y_0^{M,N} -\lambda \sum _{k=0}^{2m-1} a_{k+1} \sum _{l =0}^k \left( \begin{array}{c} k\\ l\end{array}\right) \\
&\quad \hspace{3cm} \times \int _0^t e^{(t-s)(\triangle -m_0^2)} P_{M,N}^* \left( ( P_{M,N} Z_s)^{\diamond (k-l)} \left( P_{M,N} Y_s^{M,N}\right) ^l \right) ds .
\end{align*}
Hence, by applying Proposition~\ref{prop:Besov} and Lemma~\ref{lem:comP1} we have
\begin{align*}
&\sup _{r\in [0,t]} \left( r^\eta \left\| Y_r^{M,N}\right\| _{B_{q}^{\alpha} (\nu ^m)} \right) \\
&\leq \sup _{r\in [0,t]} \left( r^\eta \left\| e^{r(\triangle -m_0^2)} Y_0^{M,N}\right\| _{B_q^{\alpha} (\nu ^m)} \right) \\
&\quad + C \sum _{k=0}^{2m-1} \sum _{l =0}^k \sup _{r\in [0,t]} \int _0^r (r-s)^{-\frac{\alpha +\varepsilon}{2}}  \left\| P_{M,N}^* ( P_{M,N} Z_s)^{\diamond (k-l)} \left( P_{M,N} Y_s^{M,N}\right) ^l \right\| _{B_q^{-\frac{\varepsilon}{2}} (\nu ^m)} ds\\
&\leq C\left\| Y_0^{M,N}\right\| _{B_q^{\alpha -2\eta} (\nu ^m)} + K_{M,N} \sup _{r\in [0,t]} \int _0^r (r-s)^{-\frac{\alpha +\varepsilon}{2}}  \left\| \left( P_{M,N} Y_s^{M,N}\right) ^{2m-1} \right\| _{B_q^{-\frac{\varepsilon}{2}} (\nu ^m)} ds \\
&\quad + K_{M,N} \sum _{k=0}^{2(m-1)} \sum _{l =0}^k \sup _{r\in [0,t]} \int _0^r (r-s)^{-\frac{\alpha +\varepsilon}{2}} \left\| ( P_{M,N} Z_s)^{\diamond (k-l)} \right\| _{B_{\frac{2mq}{2m-(2m-1)q}}^{-\frac{\varepsilon}{2}} (\nu ^m)} \\
&\quad \hspace{6cm}\times \left\| \left( P_{M,N} Y_s^{M,N}\right) ^l \right\| _{B_{\frac{2m}{2m-1}}^{\varepsilon} (\nu ^m)} ds \\
&\leq C\left\| Y_0^{M,N}\right\| _{B_q^{\alpha -2\eta} (\nu ^m)} + K_{M,N} \sup _{r\in [0,t]} \int _0^r (r-s)^{-\frac{\alpha +\varepsilon}{2}}  \left\| P_{M,N} Y_s^{M,N} \right\| _{L^{2m}(\nu ^m)}^{2m-1} ds \\
&\quad + K_{M,N} Q \left( 1 +\sup _{r\in [0,t]} \int _0^r (r-s)^{-\frac{\alpha +\varepsilon}{2}} \left\| P_{M,N} Y_s^{M,N}\right\| _{B_{2m}^{\varepsilon} (\nu ^m)}^{2(m-1)} ds \right) .
\end{align*}
Hence, by noting that $\frac{\alpha + \varepsilon}{2} < \frac{1}{2m}$, we have
\begin{equation}\label{eq:propregularityest01}\begin{array}{l}
\displaystyle \sup _{r\in [0,t]} \left( r^\eta \left\| Y_t^{M,N}\right\| _{B_{q}^{\alpha} (\nu ^m)} \right) \\
\displaystyle \leq C\left\| Y_0^{M,N}\right\| _{B_q^{\alpha -2\eta} (\nu ^m)} + K_{M,N} Q + K_{M,N} \int _0^T \left\| P_{M,N} Y_s^{M,N} \right\| _{L^{2m} (\nu ^m)}^{2m} ds \\
\displaystyle \quad + K_{M,N} Q \sup _{r\in [0,t]} \int _0^r (r-s)^{-\frac{\alpha +\varepsilon}{2}} \left\| P_{M,N} Y_s^{M,N}\right\| _{B_{2m}^{\varepsilon} (\nu ^m)}^{2(m-1)} ds .
\end{array}\end{equation}
Since the terms from the second one on the right-hand side of \eqref{eq:propregularityest01} are similar to those in \eqref{eq:propHolderest01}, by following the argument in the proof of Proposition~\ref{prop:propHolderest} we obtain the assertion.
\end{proof}

Let us summarize the estimates above in the following theorem.

\begin{thm}\label{thm:estimate}
For $q\in \left[ 1, \frac{2m}{2m-1}\right)$ and $\alpha , \gamma \in \left( 0,\frac{1}{m} \right]$ such that
\[
\alpha + 2\gamma < \frac{1}{m}, 
\]
it holds with $\eta := \frac{\alpha}{2} + \gamma \in (0, \frac{1}{2m})$ that
\begin{align*}
&\sup _{t\in [0,T]} \left\| Y_t^{M,N}\right\| _{L^2(\nu)}^2 + \sup _{t\in [0,T]} \left( t^\eta \left\| Y_t^{M,N}\right\| _{B_{q}^{\alpha} (\nu ^m)} \right) \\
&\quad +\int _0^T \left( \left\| Y_t^{M,N}\right\| _{L^2(\nu )}^2 + \left\| \nabla Y_t^{M,N}\right\| _{L^2(\nu )}^2 + \lambda \left\| P_{M,N} Y_t^{M,N} \right\| _{L^{2m}(\nu)}^{2m} \right) du \\
&\quad + \sup _{s,t\in [0,T]: s<t} \frac{s^{\eta} \left\| Y_t^{M,N} - Y_s^{M,N}\right\| _{B_{q}^{\alpha} (\nu ^m)}}{(t-s)^{\gamma}} \\
&\leq C \left\| Y_0^{M,N}\right\| _{L^2 (\nu)}^2 + C M^{2m \sigma} 2^{-2m N} \int _0^T \left\| Y_t^{M,N} \right\| _{L^{2m}(\nu)}^{2m} dt + K_{M,N} Q .
\end{align*}
\end{thm}

\begin{proof}
The assertion follows from Propositions~\ref{prop:energy}, \ref{prop:propHolderest} and \ref{prop:regularityest}.
\end{proof}

\section{Stretched Exponential integrability}\label{sec:expint}

\begin{lem}\label{lem:expX}
Let $\{ M_N; N\in {\mathbb N}\}$ be an ${\mathbb N}$-valued sequence such that
\[
\lim _{N\rightarrow \infty} M_N 2^{-\delta N} =0
\]
for all $\delta \in (0,1]$.
Then, there exists sufficiently small $\theta \in (0,1)$ such that for any $\alpha , \beta , \gamma \in (0,\infty )$ and $t\in [0,T]$
\[
\limsup _{N\rightarrow \infty} E\left[ \exp \left( \beta \left( M_N^{\alpha} 2^{-\gamma N} \left\| Y_t^{M_N,N} \right\| _{L^2(1)}^2 \right) ^\theta \right) \right] < \infty .
\]
\end{lem}

\begin{proof}
Let $\varepsilon \in (0,1]$ and $h_n(x) := \exp \left( -n^{-1} \sqrt{1+|x|^2} \right)$ for $x\in {\mathbb R}^2$ and $n\in {\mathbb N}$.
Similarly to \eqref{eq:prop:energy01}, we have 
\begin{align*}
& -\lambda \int _{{\mathbb R}^2} Y_t^{M,N} P_{M,N}^* \sum _{k=0}^{2m-1} a_{k+1} \sum _{l =0}^k \left( \begin{array}{c} k\\ l\end{array}\right) ( P_{M,N} Z_t)^{\diamond (k-l)} \left( P_{M,N} Y_t^{M,N}\right) ^l h_n dx\\
&\leq -\frac{\lambda a_{2m}}{2} \left\| P_{M,N} Y_t^{M,N}\right\| _{L^{2m}(1)}^{2m} + C \left( 1+ \sum _{k,l =1}^{2m-1} \left\| ( P_{M,N} Z_t)^{\diamond k}\right\| _{L^{\frac{2m}{l}}(1)} \right) \\
&\quad - \lambda \int _{{\mathbb R}^2} (1-h_n) Y_t^{M,N} \\
&\quad \hspace{2cm} \times P_{M,N}^* \left[\sum _{k=0}^{2m-1} a_{k+1} \sum _{l =0}^k \left( \begin{array}{c} k\\ l\end{array}\right)  ( P_{M,N} Z_t)^{\diamond (k-l)} \left( P_{M,N} Y_t^{M,N}\right) ^l \right] dx.
\end{align*}
Note that
\[
\left\| ( P_{M,N} Z_t)^{\diamond k}\right\| _{L^{\frac{2m}{l}}(1)} \leq C M^\sigma 2^{\varepsilon N} \left\| ( P_{M,N} Z_t)^{\diamond k}\right\| _{B_{\frac{2m}{l}}^{-\frac{\varepsilon}{2}}(\nu )} 
\]
(see Proposition~\ref{prop:PN}).
These inequalities and \eqref{eq:PDEX1} imply that
\begin{equation}\label{eq:lemexpY01}\begin{array}{l}
\displaystyle \int _{{\mathbb R}^2} Y_t^{M,N} \partial _t Y_t^{M,N} h_n dx \\
\displaystyle \leq - \left\| \nabla Y_t^{M,N} \right\| _{L^2(h_n)} ^2 - m_0^2 \left\| Y_t^{M,N} \right\| _{L^2(h_n)} ^2  - \frac{\lambda a_{2m}}{2} \left\| P_{M,N} Y_t^{M,N} \right\| _{L^{2m}(1)}^{2m} \\
\displaystyle \quad + R_t^{M,N} (n) + M^\sigma 2^{\varepsilon N} Q ,
\end{array}\end{equation}
where
\begin{align*}
R_t^{M,N} (n) &:= - \lambda \int _{{\mathbb R}^2} (1-h_n) Y_t^{M,N} \\
&\quad \hspace{1cm} \times P_{M,N}^* \left[\sum _{k=0}^{2m-1} a_{k+1} \sum _{l =0}^k \left( \begin{array}{c} k\\ l\end{array}\right)  ( P_{M,N} Z_t)^{\diamond (k-l)} \left( P_{M,N} Y_t^{M,N}\right) ^l \right] dx \\
&\quad - \int _{{\mathbb R}^2} Y_t^{M,N} (\nabla Y_t^{M,N}) \cdot (\nabla h_n) dx .
\end{align*}
Note that $\sup _{t\in [0,T]} R_t^{M,N} (n)$ vanishes as $n\rightarrow \infty$ for each $M,N\in {\mathbb N}$.
An explicit calculation implies
\begin{align*}
&\frac{1}{2\theta \beta} \left( 1+ M^{\alpha} 2^{-\gamma N} t \left\| Y_t^{M,N} \right\| _{L^2(h_n)}^2 \right) ^{1-\theta}\partial _t \exp \left( \beta \left( 1+ M^{\alpha} 2^{-\gamma N} t \left\| Y_t^{M,N} \right\| _{L^2(h_n)}^2 \right) ^\theta \right) \\
&= \frac{1}{2} \exp \left( \beta \left( 1+ M^{\alpha} 2^{-\gamma N} t \left\| Y_t^{M,N} \right\| _{L^2(h_n)}^2 \right) ^\theta \right) \partial _t \left( 1+ M^{\alpha} 2^{-\gamma N} t \left\| Y_t^{M,N} \right\| _{L^2(h_n)}^2 \right) \\
&= \frac{1}{2} M^{\alpha} 2^{-\gamma N} \left\| Y_t^{M,N} \right\| _{L^2(h_n)}^2 \exp \left( \beta \left( 1+ M^{\alpha} 2^{-\gamma N} t \left\| Y_t^{M,N} \right\| _{L^2(h_n)}^2 \right) ^\theta \right) \\
&\quad + M^{\alpha} 2^{-\gamma N} t \exp \left( \beta \left( 1+ M^{\alpha} 2^{-\gamma N} t \left\| Y_t^{M,N} \right\| _{L^2(h_n)}^2 \right) ^\theta \right) \int _{{\mathbb R}^2} Y_t^{M,N} \partial _t Y_t^{M,N} h_n dx .
\end{align*}
Hence, by applying \eqref{eq:lemexpY01} we obtain
\begin{align*}
&\partial _t \exp \left( \beta \left( 1+ M^{\alpha} 2^{-\gamma N} t \left\| Y_t^{M,N} \right\| _{L^2(h_n)}^2 \right) ^\theta \right) \\
& + 2 \theta \beta M^{\alpha} 2^{-\gamma N} \left( 1+ M^{\alpha} 2^{-\gamma N} t \left\| Y_t^{M,N} \right\| _{L^2(h_n)}^2 \right) ^{-1+\theta} \\
&\quad \times t \exp \left( \beta \left( 1+ M^{\alpha} 2^{-\gamma N} t \left\| Y_t^{M,N} \right\| _{L^2(h_n)}^2 \right) ^\theta \right) \\
&\quad  \times \left( \left\| \nabla Y_t^{M,N} \right\| _{L^2(h_n)} ^2 + m_0^2 \left\| Y_t^{M,N} \right\| _{L^2(h_n)} ^2 + \frac{\lambda a_{2m}}{2} \left\| P_{M,N} Y_t^{M,N} \right\| _{L^{2m}(1)}^{2m} \right) \\
& \leq \theta \beta \left( M^{\alpha} 2^{-\gamma N} \left\| Y_t^{M,N} \right\| _{L^2(h_n)}^2 + 2 R_t^{M,N} (n) + C t M^{\alpha +\sigma} 2^{- (\gamma -\varepsilon )N} Q \right) \\
&\quad \times \left( 1+ M^{\alpha} 2^{-\gamma N} t \left\| Y_t^{M,N} \right\| _{L^2(h_n)}^2 \right) ^{-1+\theta} \exp \left( \beta \left( 1+ M^{\alpha} 2^{-\gamma N} t \left\| Y_t^{M,N} \right\| _{L^2(h_n)}^2 \right) ^\theta \right) .
\end{align*}
To choose small constants $\theta$ and $\varepsilon$ depending on the order of the polynomial $Q$ in this estimate, we specify the order as
\begin{equation}\label{eq:est10}\begin{array}{l}
\displaystyle \partial _t \exp \left( \beta \left( 1+ M^{\alpha} 2^{-\gamma N} t \left\| Y_t^{M,N} \right\| _{L^2(h_n)}^2 \right) ^\theta \right) \\
\displaystyle + 2 \theta \beta M^{\alpha} 2^{-\gamma N} \left( 1+ M^{\alpha} 2^{-\gamma N} t \left\| Y_t^{M,N} \right\| _{L^2(h_N)}^2 \right) ^{-1+\theta} \\
\displaystyle \quad \times t \exp \left( \beta \left( 1+ M^{\alpha} 2^{-\gamma N} t \left\| Y_t^{M,N} \right\| _{L^2(h_n)}^2 \right) ^\theta \right) \\
\displaystyle \quad \times \left( \left\| \nabla Y_t^{M,N} \right\| _{L^2(h_n)} ^2 + m_0^2 \left\| Y_t^{M,N} \right\| _{L^2(h_n)} ^2 + \frac{\lambda a_{2m}}{2} \left\| P_{M,N} Y_t^{M,N} \right\| _{L^{2m}(1)}^{2m} \right) \\
\displaystyle \leq \theta \beta  \left( M^{\alpha} 2^{-\gamma N} \left\| Y_t^{M,N} \right\| _{L^2(h_n)}^2 + 2 R_t^{M,N} (n) + C t M^{\alpha +6\sigma} 2^{- (\gamma -6\varepsilon )N} \left\| {\cal Z}^{(*,M,N)} \right\| _T^J  \right) \\
\displaystyle \quad \hspace{1cm} \times \left( 1+ M^{\alpha} 2^{-\gamma N} t \left\| Y_t^{M,N} \right\| _{L^2(h_n)}^2 \right) ^{-1+\theta} \\
\displaystyle \quad \hspace{1cm} \times \exp \left( \beta \left( 1+ M^{\alpha} 2^{-\gamma N} t \left\| Y_t^{M,N} \right\| _{L^2(h_n)}^2 \right) ^\theta \right) .
\end{array}\end{equation}
where $J \in {\mathbb N}$.
Now we choose $\theta$ and $\varepsilon$ so that 
\[
0< \theta < \frac{1}{J} \quad \mbox{and} \quad 0< \varepsilon < \gamma \theta .
\]
Note that
\begin{equation}\label{eq:t}
1 - \theta \left( \log \frac{t}{s} - (1\wedge m_0^2) (t-s) \right) > \left( \frac{s}{t}\right) ^\theta \quad \mbox{for some}\ 0<s<t\leq T,
\end{equation}
because for fixed $s\in (0,T]$
\[
f(t) := 1 - \theta \left( \log \frac{t}{s} -\frac{1\wedge m_0^2}{4} (t-s) \right) - \left( \frac{s}{t}\right) ^\theta
\]
satisfies $f(s)=0$ and $\lim _{t\downarrow s} f'(t)>0$.

On the event
\[
A_{M,N}(t) := \left\{ \omega \in \Omega ; M^{\sigma} 2^{\varepsilon N} \left\| {\cal Z}^{(*,M,N)} \right\| _T \geq \left\| Y_t^{M,N} \right\| _{L^2(1)}^{2\theta} \right\}
\]
\eqref{eq:est10} implies that
\begin{align*}
&\partial _t \exp \left( \beta \left( 1+ M^{\alpha} 2^{-\gamma N} t \left\| Y_t^{M,N} \right\| _{L^2(h_n)}^2 \right) ^\theta \right) \\
&\leq C_{\beta , \theta} \exp \left( \beta M^{\alpha \theta +\sigma} 2^{-(\gamma \theta -\varepsilon )N} T^\theta \left\| {\cal Z}^{(*,M,N)} \right\| _T \right) \\
&\quad \times \left( M^{\alpha +(\sigma /\theta )} 2^{-[\gamma - (\varepsilon /\theta )]N}\left\| {\cal Z}^{(*,M,N)} \right\| _T^{1/\theta} + R_t^{M,N} (n) + T M^{\alpha + \sigma} 2^{-(\gamma - \varepsilon ) N} \left\| {\cal Z}^{(*,M,N)} \right\| _T^J \right) .
\end{align*}
Hence, in view of the assumption on $M_N$, for any $\delta >0$, by taking sufficiently large $N_0 \in {\mathbb N}$ independent of $t$ we have on the event $A_{M,N}(t)$ that for $N\geq N_0$
\begin{equation}\label{eq:est11}\begin{array}{l}
\displaystyle \partial _t \exp \left( \beta \left( 1+ M^{\alpha} 2^{-\gamma N} t \left\| Y_t^{M,N} \right\| _{L^2(h_n)}^2 \right) ^\theta \right) \\
\displaystyle \leq C_{\delta , \beta , \theta} (1+R_t^{M,N} (n)) \exp \left( \delta \left\| {\cal Z}^{(*,M_N,N)} \right\| _T \right).
\end{array}\end{equation}
On the other hand, on the event $\left( A_{M,N}(t) \right) ^c$, by applying Young's formula for products
\begin{align*}
C M^{\sigma} 2^{\varepsilon N} \left\| {\cal Z}^{(*,M,N)} \right\| _T^J &\leq C \left\| Y_t^{M,N} \right\| _{L^2(1)}^{2\theta J} \\
& \leq \frac{1}{4} (1\wedge m_0^2) \left\| Y_t^{M,N} \right\| _{L^2(1)}^{2} + (4^{\theta J} (1\wedge m_0^2)^{-\theta J} C)^{\frac{1}{1-\theta J}} .
\end{align*}
From this inequality and \eqref{eq:est10}, we have on the event $\left( A_{M,N}^{\cal Z}(t) \right) ^c$ that
\begin{equation}\label{eq:est12}\begin{array}{l}
\displaystyle \partial _t \exp \left( \beta \left( 1+ M^{\alpha} 2^{-\gamma N} t \left\| Y_t^{M,N} \right\| _{L^2(h_n)}^2 \right) ^\theta \right) \\
\displaystyle \leq \theta \beta \left( M^{\alpha} 2^{-\gamma N} \left[ \left\| Y_t^{M,N} \right\| _{L^2(h_n)}^{2} + \frac{1}{4} (1\wedge m_0^2) t \left\|Y_t^{M,N} \right\| _{L^2(1)}^{2} + C \right. \right. \\
\displaystyle \quad \hspace{4cm} \left. \left. - 2 (1\wedge m_0^2) t \left\|Y_t^{M,N} \right\| _{L^2(h_n)}^{2} \right] + 2 R_t^{M,N} (n) \right) \\
\displaystyle \quad \times \left( 1+ M^{\alpha} 2^{-\gamma N} t \left\| Y_t^{M,N} \right\| _{L^2(h_n)}^2 \right) ^{-1+\theta} \exp \left( \beta \left( 1+ M^{\alpha} 2^{-\gamma N} t \left\| Y_t^{M,N} \right\| _{L^2(h_n)}^2 \right) ^\theta \right) .
\end{array}\end{equation}
From \eqref{eq:est11} and \eqref{eq:est12}, it follows that for $t_1,t_2\in [0,T]$ satisfying $t_1<t_2$
\begin{align*}
&\exp \left( \beta \left( 1+ M_N^{\alpha} 2^{-\gamma N} t_2 \left\| Y_{t_2}^{M_N,N} \right\| _{L^2(h_n)}^2 \right) ^\theta \right) \\
&\leq \exp \left( \beta \left( 1+ M_N^{\alpha} 2^{-\gamma N} t_1 \left\| Y_{t_1}^{M_N,N} \right\| _{L^2(h_n)}^2 \right) ^\theta \right) \\
&\quad + C_{\delta , \beta , \theta} (1+R_t^{M,N} (n)) \exp \left( \delta \left\| {\cal Z}^{(*,M_N,N)} \right\| _T \right) \\
&\quad + \theta \beta \int _{t_1}^{t_2} \left( M^{\alpha} 2^{-\gamma N} \left[ \left\| Y_s^{M,N} \right\| _{L^2(h_n)}^{2} + \frac{1}{4} (1\wedge m_0^2) s \left\|Y_s^{M,N} \right\| _{L^2(1)}^{2} + C \right. \right. \\
& \quad \hspace{4cm} \left. \left. - 2 (1\wedge m_0^2) s \left\|Y_s^{M,N} \right\| _{L^2(h_n)}^{2} \right] + 2 R_s^{M,N} (n) \right) \\
&\quad \hspace{2cm} \times \left( 1+ M^{\alpha} 2^{-\gamma N} s \left\| Y_s^{M,N} \right\| _{L^2(h_n)}^2 \right) ^{-1+\theta} \\
&\quad \hspace{2cm} \times \exp \left( \beta \left( 1+ M^{\alpha} 2^{-\gamma N} s \left\| Y_s^{M,N} \right\| _{L^2(h_n)}^2 \right) ^\theta \right) ds .
\end{align*}
By taking limit as $n\rightarrow \infty$ in this inequality we obtain that for $t_1,t_2\in [0,T]$ satisfying $t_1<t_2$
\begin{align*}
&\exp \left( \beta \left( 1+ M_N^{\alpha} 2^{-\gamma N} t_2 \left\| Y_{t_2}^{M_N,N} \right\| _{L^2(1)}^2 \right) ^\theta \right) \\
&\leq \exp \left( \beta \left( 1+ M_N^{\alpha} 2^{-\gamma N} t_1 \left\| Y_{t_1}^{M_N,N} \right\| _{L^2(1)}^2 \right) ^\theta \right)  + C_{\delta ,\beta ,\theta} \exp \left( \delta \left\| {\cal Z}^{(*,M_N,N)} \right\| _T \right) \\
&\quad + \theta \beta \int _{t_1}^{t_2} \left[ \left( s^{-1} - (1\wedge m_0^2) \right) \left( M^{\alpha} 2^{-\gamma N} s \left\| Y_s^{M,N} \right\| _{L^2(1)}^2 \right) ^{\theta} + C M_N^{\alpha} 2^{-\gamma N} \right] \\
&\quad \hspace{4cm} \times \exp \left( \beta \left( 1+ M_N^{\alpha} 2^{-\gamma N} s \left\| Y_s^{M_N,N} \right\| _{L^2(1)}^2 \right) ^\theta \right) ds .
\end{align*}
This inequality and Gr\"onwall's inequality imply that for $t_1,t_2\in (0,T]$ satisfying $t_1<t_2$
\begin{align*}
&\exp \left( \beta \left( 1+ M_N^{\alpha} 2^{-\gamma N} t_2 \left\| Y_{t_2}^{M_N,N} \right\| _{L^2(1)}^2 \right) ^\theta \right) \\
&\leq \left[ \exp \left( \beta \left( 1+ M_N^{\alpha} 2^{-\gamma N} t_1 \left\| Y_{t_1}^{M_N,N} \right\| _{L^2(1)}^2 \right) ^\theta \right)  + C_{\delta , \beta , \theta} \exp \left( \delta \left\| {\cal Z}^{(*,M_N,N)} \right\| _T \right) \right] \\
&\quad \times \exp \left( \theta \beta \int _{t_1}^{t_2} \left[ \left( s^{-1} - (1\wedge m_0^2) \right) \left( M^{\alpha} 2^{-\gamma N} s \left\| Y_s^{M,N} \right\| _{L^2(1)}^2 \right) ^{\theta} + C M_N^{\alpha} 2^{-\gamma N} \right] ds \right) .
\end{align*}
By using the monotonicity of the bound in $t_2$ we have
\begin{align*}
&\exp \left( \beta \sup _{s\in [t_1,t_2]} \left( 1+ M_N^{\alpha} 2^{-\gamma N} s \left\| Y_s^{M_N,N} \right\| _{L^2(1)}^2 \right) ^\theta \right) \\
&\leq \left[ \exp \left( \beta \left( 1+ M_N^{\alpha} 2^{-\gamma N} t_1 \left\| Y_{t_1}^{M_N,N} \right\| _{L^2(1)}^2 \right) ^\theta \right)  + C_{\delta , \beta , \theta} \exp \left( \delta \left\| {\cal Z}^{(*,M_N,N)} \right\| _T \right) \right] \\
&\quad \times e^{C \theta \beta }\exp \left( \theta \beta \int _{t_1}^{t_2} \left( s^{-1} - (1\wedge m_0^2) \right) \left( M^{\alpha} 2^{-\gamma N} s \left\| Y_s^{M_N,N} \right\| _{L^2(1)}^2 \right) ^{\theta} ds \right) \\
&\leq \left[ \exp \left( \beta \left( 1+ M_N^{\alpha} 2^{-\gamma N} t_1 \left\| Y_{t_1}^{M_N,N} \right\| _{L^2(1)}^2 \right) ^\theta \right)  + C_{\delta , \beta , \theta} \exp \left( \delta \left\| {\cal Z}^{(*,M_N,N)} \right\| _T \right) \right] \\
&\quad \times e^{C \theta \beta } \exp \left( \beta \theta \left( \log \frac{t_2}{t_1} - (1\wedge m_0^2) (t_2-t_1) \right)  \sup _{s\in [t_1,t_2]} \left( M_N^{\alpha} 2^{-\gamma N} s \left\| Y_s^{M_N,N} \right\| _{L^2(1)}^2 \right) ^{\theta} \right) .
\end{align*}
This inequality yields
\begin{align*}
&\exp \left( \beta \left[ 1 - \theta \left( \log \frac{t_2}{t_1} - (1\wedge m_0^2) (t_2-t_1) \right) \right] \sup _{s\in [t_1,t_2]} \left( 1+ M_N^{\alpha} 2^{-\gamma N} s \left\| Y_s^{M_N,N} \right\| _{L^2(1)}^2 \right) ^\theta \right) \\
&\leq e^{C \theta \beta } \exp \left( \beta \left( 1+ M_N^{\alpha} 2^{-\gamma N} t_1 \left\| Y_{t_1}^{M_N,N} \right\| _{L^2(1)}^2 \right) ^\theta \right)  + C_{\delta , \beta , \theta} \exp \left( \delta \left\| {\cal Z}^{(*,M_N,N)} \right\| _T \right) \\
&\leq e^{C \theta \beta } \exp \left( \beta \left( \frac{t_1}{t_2}\right) ^\theta \left( 1+ M_N^{\alpha} 2^{-\gamma N} t_2 \left\| Y_{t_1}^{M_N,N} \right\| _{L^2(1)}^2 \right) ^\theta \right) + C_{\delta , \beta , \theta} \exp \left( \delta \left\| {\cal Z}^{(*,M_N,N)} \right\| _T \right) .
\end{align*}
Hence, we obtain that for $t_1,t_2\in (0,T]$
\begin{equation}\label{eq:est13}\begin{array}{l}
\displaystyle \exp \left( \beta \left[ 1 - \theta \left( \log \frac{t_2}{t_1} - (1\wedge m_0^2) (t_2-t_1) \right) \right] \right. \\
\displaystyle \quad \hspace{2cm} \left. \times \left( 1+ M_N^{\alpha} 2^{-\gamma N} t_2 \left\| Y_{t_2}^{M_N,N} \right\| _{L^2(1)}^2 \right) ^\theta \right) \\
\displaystyle \leq  e^{C \theta \beta } \exp \left( \beta \left( \frac{t_1}{t_2}\right) ^\theta \left( 1+ M_N^{\alpha} 2^{-\gamma N} t_2 \left\| Y_{t_1}^{M_N,N} \right\| _{L^2(1)}^2 \right) ^\theta \right) \\
\displaystyle \quad + C_{\delta , \beta , \theta} \exp \left( \delta \left\| {\cal Z}^{(*,M_N,N)} \right\| _T \right) .
\end{array}\end{equation}
By applying the stationarity of $Y_{t}^{M_N,N} = X_t^{M_N , N} - Z_t$, we have that for any $n\in {\mathbb N}$, sufficiently large $N$, $t,t_1,t_2 \in [0,T]$ such that $t_1 < t_2$,
\begin{equation}\label{eq:est14}\begin{array}{l}
\displaystyle E\left[ n \wedge \exp \left( \beta \left[ 1 - \theta \left( \log \frac{t_2}{t_1} - (1\wedge m_0^2) (t_2-t_1) \right) \right] \right. \right. \\
\displaystyle \hspace{3cm} \left. \left. \times \left( 1+ M_N^{\alpha} 2^{-\gamma N} t_2 \left\| Y_{t}^{M_N,N} \right\| _{L^2(1)}^2 \right) ^\theta \right) \right] \\
\displaystyle \leq E\left[ n\wedge \exp \left( \beta \left( \frac{t_1}{t_2}\right) ^\theta \left( 1+ M_N^{\alpha} 2^{-\gamma N} t_2 \left\| Y_{t}^{M_N,N} \right\| _{L^2(1)}^2 \right) ^\theta \right) \right] \\
\displaystyle \quad + C_{\delta ,\theta ,\beta} E\left[ \exp \left( \delta \left\| {\cal Z}^{(*,M_N,N)} \right\| _T \right) \right] .
\end{array}\end{equation}
Since $\sup _{N\in {\mathbb N}} E\left[ \exp \left( \delta \left\| {\cal Z}^{(*,M_N,N)} \right\| _T \right) \right] < \infty $ for sufficiently small $\delta$ (see Proposition~\ref{prop:Z}) and
\[
1 - \theta \left( \log \frac{t_2}{t_1} - (1\wedge m_0^2)(t_2-t_1) \right) > \left( \frac{t_1}{t_2}\right) ^\theta 
\]
holds for some $t_1, t_2 \in (0,T]$ satisfying $t_1<t_2$ (see \eqref{eq:t}), \cite[Proposition~{A.1}]{AK25} yields
\[
\limsup _{N\rightarrow \infty} E\left[ \exp \left( c_1 \beta \left( 1+ M_N^{\alpha} 2^{-\gamma N} t_2 \left\| Y_{t}^{M_N,N} \right\| _{L^2(1)}^2 \right) ^\theta \right) \right] < \infty ,
\]
where $c_1$ is a positive constant independent of $N$.
Noting that $c_1$ and $t_2$ are independent of $\beta$, we have the assertion.
\end{proof}

\begin{lem}\label{lem:expX2}
Let $\{ M_N; N\in {\mathbb N}\}$ be an ${\mathbb N}$-valued sequence such that
\[
\lim _{N\rightarrow \infty} M_N 2^{-\delta N} =0
\]
for all $\delta \in (0,1]$.
Then, there exists sufficiently small $\theta \in (0,1)$ such that for any $\beta \in (0,\infty )$, $t\in [0,T]$ and $\varepsilon \in \left( 0, \frac{1}{3m}\right)$, 
\[
\limsup _{N\rightarrow \infty} E\left[ \exp \left( \beta \left( M_N^{2m \sigma} 2^{-2m(1-\varepsilon )N} \left\| Y_t^{M_N,N} \right\| _{L^{2m}(\nu)}^{2m} \right) ^\theta \right) \right] < \infty .
\]
\end{lem}

\begin{proof}
Since the mild form of the solution $Y^{M,N}$ of \eqref{eq:PDEX1} implies that $Y_t^{M,N}- e^{t(\triangle -m_0^2)}Y_0^{M,N}$ belongs to the image of $P_N$, from Propositions~\ref{prop:Besov} and \ref{prop:PN} it follows that
\begin{align*}
&2^{-\left( 1-\varepsilon \right) N} \left\| Y_t^{M,N} \right\| _{L^{2m}(1)} \\
&\leq C2^{-\left( 1-\varepsilon \right) N} \left\| Y_t^{M,N} \right\| _{B_2^{\frac{m-1}{m}+\varepsilon}(1)} \\
&\leq C 2^{-\left( 1-\varepsilon \right) N} \left\| Y_t^{M,N}- e^{t(\triangle -m_0^2)}Y_0^{M,N} \right\| _{B_2^{\frac{m-1}{m}+\varepsilon}(1)} \\
&\quad \hspace{4cm}+ C 2^{-\left( 1-\varepsilon \right) N} \left\| e^{t(\triangle -m_0^2)}Y_0^{M,N} \right\| _{B_2^{\frac{m-1}{m}+\varepsilon}(1)} \\
&\leq C 2^{-\varepsilon N} \left\| Y_t^{M,N}- e^{t(\triangle -m_0^2)}Y_0^{M,N} \right\| _{B_2^{-\frac{1}{m}+3\varepsilon}(1)} \\
&\quad \hspace{4cm}+ C \left( 1+t^{-\frac{m-1}{2m} -\varepsilon}\right) 2^{-\left( 1-\varepsilon \right) N} \left\| Y_0^{M_N,N} \right\| _{B_2^{-\varepsilon}(1)}\\
&\leq C 2^{-\varepsilon N} \left\| Y_t^{M,N}- e^{t(\triangle -m_0^2)}Y_0^{M,N} \right\| _{L^2(1)} \\
&\quad \hspace{4cm} + C \left( 1+t^{-\frac{m-1}{2m} -\varepsilon}\right) 2^{-\left( 1-\varepsilon \right) N} \left\| Y_0^{M_N,N} \right\| _{L^2(1)} \\
&\leq C 2^{-\varepsilon N} \left\| Y_t^{M,N} \right\| _{L^2(1)} + C \left( 1+t^{-\frac{m-1}{2m} -\varepsilon}\right) 2^{-\varepsilon N} \left\| Y_0^{M_N,N} \right\| _{L^2(1)}.
\end{align*}
Hence, it follows from Lemma~\ref{lem:expX} and the stationarity of $Y_{t}^{M_N,N} = X_t^{M_N , N} - Z_t$ that
\[
\limsup _{N\rightarrow \infty} E\left[ \exp \left( \beta \left( M_N^{2m \sigma} 2^{-2m(1-\varepsilon )N} \left\| Y_t^{M_N,N} \right\| _{L^{2m}(1)}^{2m} \right) ^\theta \right) \right] < \infty .
\]
for sufficiently small $\theta \in (0,1)$, all $\beta \in (0,\infty )$, $t\in [0,T]$ and $\varepsilon \in (0,1/3)$.
Hence, the assertion follows from the fact that $\left\| Y_t^{M_N,N} \right\| _{L^{2m}(\nu)} \leq \left\| Y_t^{M_N,N} \right\| _{L^{2m}(1)}$.
\end{proof}

\begin{lem}\label{lem:expest}
Let $\{ M_N; N\in {\mathbb N}\}$ be an ${\mathbb N}$-valued sequence such that
\[
\lim _{N\rightarrow \infty} M_N 2^{-\delta N} =0
\]
for all $\delta \in (0,1]$.
Then, for any $\beta >0$ and sufficiently small $\theta >0$, it holds that
\[
\sup _{N\in {\mathbb N}} E\left[ \exp \left( \beta \left\| Y_t^{M_N,N} \right\| _{L^2(\nu)} ^\theta \right) \right] <\infty .
\]
\end{lem}

\begin{proof}
We prove the assertion in a similarly way to the proof of Lemma~\ref{lem:expX}.
Recall that $T\in \left( 4 \left( 1\vee \frac{1}{m_0^2} \right) , \infty \right)$ and note that
\begin{equation}\label{eq:t2}
1- \theta \left( \log \frac{t}{s} - (1\wedge m_0^2) (t-s) \right)  > \left( \frac{s}{t} \right) ^\theta  \quad \mbox{for some}\ 0<s<t\leq T .
\end{equation}
From \eqref{eq:PDEX1} and Proposition~\ref{prop:energy} we have that for $\theta \in (0,1)$ and $\beta >0$
\begin{align*}
&\frac{1}{2\theta \beta} \left( 1+t \left\| Y_t^{M,N} \right\| _{L^2(\nu )}^2 \right) ^{1-\theta} \partial _t \exp \left( \beta \left( 1+t \left\| Y_t^{M,N} \right\| _{L^2(\nu )}^2 \right) ^{\theta}\right) \\
&= \frac{1}{2}\exp \left( \beta \left( 1+t \left\| Y_t^{M,N} \right\| _{L^2(\nu )}^2 \right) ^{\theta}\right) \left( \left\| Y_t^{M,N} \right\| _{L^2(\nu )}^2 + t \partial _t \left\| Y_t^{M,N} \right\| _{L^2(\nu )}^2\right) \\
&\leq \frac{1}{2} \left\| Y_t^{M,N} \right\| _{L^2(\nu )}^2 \exp \left( \beta \left( 1+t \left\| Y_t^{M,N} \right\| _{L^2(\nu )}^2 \right) ^{\theta}\right) \\
&\quad + t \exp \left( \beta \left( 1+t \left\| Y_t^{M,N} \right\| _{L^2(\nu )}^2 \right) ^{\theta}\right) \\
&\quad \hspace{1cm} \times \left( - \left\| \nabla Y_t^{M,N} \right\| _{L^2(\nu )}^2 - m_0^2 \left\| Y_t^{M,N} \right\| _{L^2(\nu)}^2 - \lambda \left\| P_{M,N} Y_t^{M,N}\right\| _{L^{2m}(\nu )}^{2m} \right. \\
&\quad \hspace{5cm} \left. + C M^{2m\sigma} 2^{-2m N} \left\| Y_t^{M,N} \right\| _{L^{2m}(\nu )}^{2m} + K_{M,N} Q \right).
\end{align*}
Hence, it holds that
\begin{equation}\label{eq:est20}\begin{array}{l}
\displaystyle\partial _t \exp \left( \beta \left( 1+t \left\| Y_t^{M,N} \right\| _{L^2(\nu )}^2 \right) ^{\theta}\right) \\
\displaystyle + 2 \theta \beta \left( 1+t\left\| Y_t^{M,N} \right\| _{L^2(\nu )}^2 \right) ^{-1+\theta} t \exp \left( \beta \left( 1+t \left\| Y_t^{M,N} \right\| _{L^2(\nu )}^2 \right) ^{\theta}\right) \\
\displaystyle \quad \times \left( \left\| \nabla Y_t^{M,N} \right\| _{L^2(\nu )}^2 + m_0^2 \left\| Y_t^{M,N} \right\| _{L^2(\nu)}^2 + \lambda \left\| P_{M,N} Y_t^{M,N}\right\| _{L^{2m}(\nu )}^{2m} \right) \\
\displaystyle \leq \theta \beta \left( 1+t \left\| Y_t^{M,N} \right\| _{L^2(\nu )}^2 \right) ^{-1+\theta} \exp \left( \beta \left( 1+t \left\| Y_t^{M,N} \right\| _{L^2(\nu )}^2 \right) ^{\theta}\right) \\
\displaystyle \quad \times \left( \left\| Y_t^{M,N} \right\| _{L^2(\nu)}^2 + C M^{2m\sigma} 2^{-2m N} \left\| Y_t^{M,N} \right\| _{L^{2m}(\nu )}^{2m} + K_{M,N} \left\| {\cal Z}^{(*,M,N)} \right\| _T^J \right)
\end{array}\end{equation}
where $J\in {\mathbb N}$.

As in the proof of Lemma~\ref{lem:expX}, choose $\theta$ so that $0< \theta < \frac{1}{J+!}$.
Define events $A_{M,N}^{Z}(t)$, $A_{M,N}^{Y}(t)$ and $A_{M,N}^{2m}(t)$ by
\begin{align*}
A_{M,N}^Z(t) &:= \left\{ \omega \in \Omega ;\ \left\| {\cal Z}^{(*,M,N)} \right\| _T^{J+1}  \geq \left\| Y_t^{M,N} \right\| _{L^2(\nu )}^{2} \vee \left( M^{2m\sigma} 2^{-2m N} \left\| Y_t^{M,N} \right\| _{L^{2m}(\nu )}^{2m} \right) \right\} , \\
A_{M,N}^Y(t) &:= \left\{ \omega \in \Omega ;\ \left\| Y_t^{M,N} \right\| _{L^2(\nu )}^{2} \geq \left\| {\cal Z}^{(*,M,N)} \right\| _T^{J+1} \vee \left( M^{2m\sigma} 2^{-2m N} \left\| Y_t^{M,N} \right\| _{L^{2m}(\nu )}^{2m} \right) \right\} , \\
A_{M,N}^{2m}(t) &:= \left\{ \omega \in \Omega ;\ M^{2m\sigma} 2^{-2m N} \left\| Y_t^{M,N} \right\| _{L^{2m}(\nu )}^{2m} \geq \left\| Y_t^{M,N} \right\| _{L^2(\nu )}^{2} \vee \left\| {\cal Z}^{(*,M,N)} \right\| _T^{J+1} \right\} .
\end{align*}
Since \eqref{eq:est20} implies that on the event $A_{M,N}^{\cal Z}(t)$
\begin{align*}
&\partial _t \exp \left( \beta \left( 1+t \left\| Y_t^{M,N} \right\| _{L^2(\nu )}^2 \right) ^{\theta}\right)  \\
&\leq K_{M,N} e^\beta \theta \beta \left\| {\cal Z}^{(*,M,N)} \right\| _T^{J+1} \exp \left( \beta T^\theta \left\| {\cal Z}^{(*,M,N)} \right\| _T ^{(J+11) \theta} \right) ,
\end{align*}
we have that for $\delta \in (0,1]$
\begin{equation}\label{eq:est21}\begin{array}{l}
\displaystyle \left[ \partial _t \exp \left( \beta \left( 1+t \left\| Y_t^{M,N} \right\| _{L^2(\nu )}^2 \right) ^{\theta}\right) \right] {\bf 1}_{A_{M,N}^{\cal Z}(t)}\\
\displaystyle \leq C_{\delta ,\theta ,\beta } \exp \left( \delta \left\| {\cal Z}^{(*,M_N,N)} \right\| _T \right) .
\end{array}\end{equation}
On the other hand, on the event $A_{M,N}^Y(t)$, by applying Young's formula for products, we get
\[
K_{M,N} \left\| {\cal Z}^{(*,M,N)} \right\| _T^J \leq K_{M,N} \left\| Y_t^{M,N} \right\| _{L^2(\nu )}^{\frac{2J}{J+1}} \leq \frac{1}{8}(1\wedge m_0^2) \left\| Y_t^{M,N} \right\| _{L^2(\nu )}^{2} + K_{M,N} .
\]
This inequality implies that the term including $\left\| {\cal Z}^{(*,M,N)} \right\| _T$ on the right-hand side of \eqref{eq:est20} is absorbed by the second term of the left-hand side.
Furthermore, the term of $\left\| Y_t^{M,N} \right\| _{L^{2m}(\nu )}^{2m}$ is also absorbed by letting $M=M_N$ and taking $N$ sufficiently large.
In particular, we have on the event $A_{M_N,N}^{Y}(t)$ that
\begin{align*}
&\partial _t \exp \left( \beta \left( 1+t \left\| Y_t^{M_N,N} \right\| _{L^2(\nu )}^2 \right) ^{\theta}\right) \\
&\leq \theta \beta \left[ \left( 1- (1\wedge m_0^2) t \right) \left\| Y_t^{M_N,N} \right\| _{L^2(\nu )}^{2} + C_{\delta , \theta}\right]\\
&\quad \times \left( 1+t \left\| Y_t^{M_N,N} \right\| _{L^2(\nu )}^2 \right) ^{-1+\theta} \exp \left( \beta \left( 1+t \left\| Y_t^{M_N,N} \right\| _{L^2(\nu )}^2 \right) ^{\theta}\right) .
\end{align*}
Hence, for $t\in (0,T]$ it holds that
\begin{equation}\label{eq:est22}\begin{array}{l}
\displaystyle \left[ \partial _t \exp \left( \beta \left( 1+t \left\| Y_t^{M_N,N} \right\| _{L^2(\nu )}^2 \right) ^{\theta}\right) \right] {\bf 1}_{A_{M_N,N}^{Y}(t)} \\
\displaystyle \leq \theta \beta \left[ \left( t^{-1} - (1\wedge m_0^2) \right) \left( t \left\| Y_t^{M_N,N} \right\| _{L^2(\nu )}^{2} \right) ^{\theta} + C_{\delta , \theta} \right] \\
\displaystyle \quad \hspace{4cm} \times \exp \left( \beta \left( 1+t \left\| Y_t^{M_N,N} \right\| _{L^2(\nu )}^2 \right) ^{\theta}\right) .
\end{array}\end{equation}
On the event $A_{M,N}^{2m}(t)$
\begin{align*}
&\partial _t \exp \left( \beta \left( 1+t \left\| Y_t^{M,N} \right\| _{L^2(\nu )}^2 \right) ^{\theta}\right) \\
&\leq C_\delta \theta \beta M^{2m\sigma} 2^{-2m N} \left\| Y_t^{M,N} \right\| _{L^{2m}(\nu )}^{2m} \exp \left( \beta \left( 1+t M^{2m\sigma} 2^{-2m N} \left\| Y_t^{M,N} \right\| _{L^{2m}(\nu )}^{2m} \right) ^{\theta} \right)  \\
&\leq C _{\delta , \beta , \theta} \exp \left( \beta C \left( M^{2m\sigma} 2^{-2m N} \left\| Y_t^{M,N} \right\| _{L^{2m}(\nu )}^{2m} \right) ^\theta \right) .
\end{align*}
Hence, we have
\begin{equation}\label{eq:est22-4}\begin{array}{l}
\displaystyle \left[ \partial _t \exp \left( \beta \left( 1+t \left\| Y_t^{M,N} \right\| _{L^2(\nu )}^2 \right) ^{\theta}\right) \right] {\bf 1}_{A_{M,N}^{2m}(t)} \\
\displaystyle \leq C _{\delta , \beta , \theta} \exp \left( \beta C \left( M^{2m\sigma} 2^{-2m N} \left\| Y_t^{M,N} \right\| _{L^{2m}(\nu )}^{2m} \right) ^\theta \right) .
\end{array}\end{equation}

By the choice of $\theta$, \eqref{eq:est21}, \eqref{eq:est22} and \eqref{eq:est22-4}, we obtain that for $t_1,t_2\in [0,T]$ satisfying $t_1<t_2$
\begin{align*}
&\exp \left( \beta \left( 1+t_2 \left\| Y_{t_2}^{M_N,N} \right\| _{L^2(\nu )}^2 \right) ^{\theta}\right) \\
&\leq \exp \left( \beta \left( 1+t_1 \left\| Y_{t_1}^{M_N,N} \right\| _{L^2(\nu )}^2 \right) ^{\theta}\right) + C_{\delta ,\theta ,\beta } \exp \left( \delta \left\| {\cal Z}^{(*,M_N,N)} \right\| _T \right) \\
&\quad + \theta \beta \int _{t_1}^{t_2} \left( s^{-1} - (1\wedge m_0^2) \right) \left( s \left\| Y_s^{M_N,N} \right\| _{L^2(\nu )}^{2} \right) ^{\theta}\\
&\quad \hspace{6cm} \times \exp \left( \beta \left( 1+s \left\| Y_s^{M_N,N} \right\| _{L^2(\nu )}^2 \right) ^{\theta}\right) ds \\
&\quad + C _{\delta , \beta , \theta} \int _{t_1}^{t_2} \exp \left( \beta C \left( M_N^{2m\sigma} 2^{-2m N} \left\| Y_s^{M_N,N} \right\| _{L^{2m}(\nu )}^{2m} \right) ^\theta \right) ds.
\end{align*}
This inequality and Gr\"onwall's inequality imply that for $t_1,t_2\in (0,T]$ satisfying $t_1<t_2$
\begin{align*}
&\exp \left( \beta \left( 1+t_2 \left\| Y_{t_2}^{M_N,N} \right\| _{L^2(\nu )}^2 \right) ^{\theta}\right) \\
&\leq \left[ \exp \left( \beta \left( 1+t_1 \left\| Y_{t_1}^{M_N,N} \right\| _{L^2(\nu )}^2 \right) ^{\theta}\right) + C_{\delta, \beta , \theta} \exp \left( \delta \left\| {\cal Z}^{(*,M_N,N)} \right\| _T \right) \right. \\
&\quad \hspace{1cm} \left. + C _{\delta , \beta , \theta} \int _{t_1}^{t_2} \exp \left( \beta C \left( M_N^{2m\sigma} 2^{-2m N} \left\| Y_s^{M_N,N} \right\| _{L^{2m}(\nu )}^{2m} \right) ^\theta \right) ds \right] \\ 
&\quad \times \exp \left( \theta \beta \int _{t_1}^{t_2} \left( s^{-1} - (1\wedge m_0^2) \right) \left( s \left\| Y_s^{M_N,N} \right\| _{L^2(\nu )}^{2} \right) ^{\theta} ds\right) .
\end{align*}
By using the monotonicity of the bound in $t_2$ we have that for $t_1,t_2\in (0,T]$ satisfying $t_1<t_2$
\begin{align*}
&\exp \left( \beta \sup _{s\in [t_1, t_2]} \left( 1+ s \left\| Y_{s}^{M_N,N} \right\| _{L^2(\nu )}^2 \right) ^{\theta}\right) \\
&\leq \left[ \exp \left( \beta \left( 1+t_1 \left\| Y_{t_1}^{M_N,N} \right\| _{L^2(\nu )}^2 \right) ^{\theta}\right) + C_{\delta, \beta , \theta} \exp \left( \delta \left\| {\cal Z}^{(*,M_N,N)} \right\| _T \right) \right. \\
&\quad \hspace{1cm} \left. + C _{\delta , \beta , \theta} \int _{t_1}^{t_2} \exp \left( \beta C \left( M_N^{2m\sigma} 2^{-2m N} \left\| Y_s^{M_N,N} \right\| _{L^{2m}(\nu )}^{2m} \right) ^\theta \right) ds \right] \\ 
&\quad \times \exp \left( \theta \beta \left( \log \frac{t_2}{t_1} - (1\wedge m_0^2) (t_2 -t_1 )\right) \sup _{s\in [t_1, t_2]} \left( 1+ s \left\| Y_{s}^{M_N,N} \right\| _{L^2(\nu )}^2 \right) ^{\theta}\right) .
\end{align*}
Hence, we obtain that for $t_1,t_2\in (0,T]$
\begin{equation}\label{eq:est23}\begin{array}{l}
\displaystyle \exp \left( \beta \left[ 1- \theta \left( \log \frac{t_2}{t_1} - (1\wedge m_0^2) (t_2-t_1) \right) \right] \right. \\
\displaystyle \hspace{4cm} \left. \times \sup _{s\in [t_1,t_2]} \left( 1+ s \left\| Y_s^{M_N,N} \right\| _{L^2(\nu )}^2 \right) ^{\theta} \right) \\
\displaystyle \leq \exp \left( \beta \left( 1+ t_1 \left\| Y_{t_1}^{M_N,N} \right\| _{L^2(\nu )}^2 \right) ^{\theta} \right) + C_{\delta, \beta , \theta} \exp \left( \delta \left\| {\cal Z}^{(*,M_N,N)} \right\| _T \right) \\
\displaystyle \quad + C _{\delta , \beta , \theta} \int _{t_1}^{t_2} \exp \left( \beta C \left( M_N^{2m\sigma} 2^{-2m N} \left\| Y_s^{M_N,N} \right\| _{L^{2m}(\nu )}^{2m} \right) ^\theta \right) ds . 
\end{array}\end{equation}
By applying the stationarity of $Y_{t}^{M_N,N} = X_t^{M_N , N} - Z_t$, we have that for any $n\in {\mathbb N}$, sufficiently small $\delta \in (0,1]$, sufficiently large $N$, $t\in [0,T]$, $t_1,t_2 \in (0,T]$ such that $t_1 < t_2$,
\begin{equation}\label{eq:est24}\begin{array}{l}
\displaystyle E\left[ n \wedge \exp \left( \beta \left[ 1- \theta \left( \log \frac{t_2}{t_1} - (1\wedge m_0^2) (t_2-t_1) \right) \right] \right. \right. \\
\displaystyle \hspace{6cm} \left. \left. \times \left( 1+ t_2 \left\| Y_{t}^{M_N,N} \right\| _{L^2(\nu )}^2 \right) ^{\theta} \right)  \right] \\
\displaystyle \leq e^{C\theta \beta } E\left[ n\wedge \exp \left( \beta \left( \frac{t_1}{t_2} \right) ^\theta \left( 1+ t_2 \left\| Y_{t}^{M_N,N} \right\| _{L^2(\nu )}^2 \right) ^{\theta} \right)  \right] \\
\displaystyle \quad + C_{\delta ,\theta ,\beta} E\left[ \exp \left( \delta \left\| {\cal Z}^{(*,M_N,N)} \right\| _T \right) \right] \\
\displaystyle \quad + C _{\delta , \beta , \theta} \int _0^T E\left[ \exp \left( \beta C \left( M_N^{2m\sigma} 2^{-2m N} \left\| Y_{t}^{M_N,N} \right\| _{L^{2m}(\nu )}^{2m} \right) ^\theta \right) \right] ds.
\end{array}\end{equation}
Since $\sup _{N\in {\mathbb N}} E\left[ \exp \left( \delta \left\| {\cal Z}^{(*,M_N,N)} \right\| _T \right) \right] < \infty $ for sufficiently small $\delta$ (see Proposition~\ref{prop:Z}) and
\[
1- \theta \left( \log \frac{t_2}{t_1} - (1\wedge m_0^2) (t_2-t_1) \right)  > \left( \frac{t_1}{t_2} \right) ^\theta 
\]
holds for some $t_1,t_2 \in (0,T]$ such that $t_1 < t_2$ (see \eqref{eq:t2}), \cite[Proposition~{A.1}]{AK25} and Lemma~\ref{lem:expX2} yield
\[
\limsup _{N\rightarrow \infty} E\left[ \exp \left( c_1 \beta \left( 1+ t_2 \left\| Y_{t}^{M_N,N} \right\| _{L^2(\nu )}^2 \right) ^\theta \right) \right] < \infty
\]
where $c_1$ is a positive constant independent of $N$ and $t_2 \in (0,T]$.
Noting that $c_1$ and $t_2$ are independent of $\beta$, we have
\[
\limsup _{N\rightarrow \infty} E\left[ \exp \left( \beta \left\| Y_{t}^{M_N,N} \right\| _{L^2(\nu )}^{2\theta} \right) \right] < \infty
\]
for $t\in [0,T]$ and $\beta \in (0,\infty )$.
Thus, the assertion follows.
\end{proof}

\begin{thm}\label{thm:expint}
Let $\{ M_N; N\in {\mathbb N}\}$ be an ${\mathbb N}$-valued sequence such that
\[
\lim _{N\rightarrow \infty} M_N 2^{-\delta N}
\]
for all $\delta \in (0,1]$.
Then, for $q\in \left[ 1, \frac{2m}{2m-1}\right)$, sufficiently small $\theta \in (0,\frac{1}{m})$, $\beta \in (0,\infty )$ and $\alpha , \gamma \in \left( 0,\frac{1}{m} \right]$ such that
\[
\alpha + 2\gamma < \frac{1}{m}, 
\]
it holds with $\eta := \frac{\alpha}{2} + \gamma \in (0, \frac{1}{2m})$ that
\begin{align*}
&\sup _{N\in {\mathbb N}} E\left[ \exp \left( \beta \sup _{t\in [0,T]} \left\| Y_t^{M_N,N}\right\| _{L^2(\nu)}^{2\theta} \right) \right] \\
&\quad + \sup _{N\in {\mathbb N}} E\left[ \exp \left( \beta \sup _{t\in [0,T]} \left( t^\eta \left\| Y_t^{M_N,N}\right\| _{B_{q}^{\alpha} (\nu ^m)} \right) ^\theta \right) \right] \\
&\quad + \sup _{N\in {\mathbb N}} E\left[ \exp \left( \beta \left( \int _0^T \left( \left\| Y_t^{M_N,N}\right\| _{L^2(\nu )}^2 + \left\| \nabla Y_t^{M_N,N}\right\| _{L^2(\nu )}^2 \right. \right. \right. \right. \\
&\quad \hspace{6cm} \left. \left. \left. \left. + \lambda \left\| P_{M_N,N} Y_t^{M_N,N} \right\| _{L^{2m}(\nu)}^{2m}\right) du \right) ^\theta \right) \right] \\
&\quad + \sup _{N\in {\mathbb N}} E\left[ \exp \left( \beta \sup _{s,t\in [0,T]: s<t} \left( \frac{s^\eta \left\| Y_t^{M_N,N} - Y_s^{M_N,N}\right\| _{B_{q}^{\alpha} (\nu ^m)}}{(t-s)^{\gamma}} \right) ^\theta \right) \right] \\
&<\infty .
\end{align*}
In particular, for any $p\in [1,\infty )$
\begin{align*}
&\sup _{N\in {\mathbb N}} E\left[ \sup _{t\in [0,T]} \left\| Y_t^{M_N,N}\right\| _{L^2(\nu)}^{2p} \right] \\
&\quad + \sup _{N\in {\mathbb N}} E\left[ \sup _{t\in [0,T]} \left( t^\eta \left\| Y_t^{M_N,N}\right\| _{B_{q}^{\alpha} (\nu ^m)} \right) ^p \right] \\
&\quad + \sup _{N\in {\mathbb N}} E\left[ \left( \int _0^T \left( \left\| Y_t^{M_N,N}\right\| _{L^2(\nu )}^2 + \left\| \nabla Y_t^{M_N,N}\right\| _{L^2(\nu )}^2 \right. \right. \right. \\
&\quad \hspace{6cm} \left. \left. \left. + \lambda \left\| P_{M_N,N} Y_t^{M_N,N} \right\| _{L^{2m}(\nu)}^{2m}\right) du \right) ^p \right] \\
&\quad + \sup _{N\in {\mathbb N}} E\left[ \sup _{s,t\in [0,T]: s<t} \left( \frac{s^{\eta} \left\| Y_t^{M_N,N} - Y_s^{M_N,N}\right\| _{B_{q}^{\alpha} (\nu ^m)}}{(t-s)^{\gamma}} \right) ^p \right] \\
&<\infty .
\end{align*}
\end{thm}

\begin{proof}
The assertion follows from the stationarity of $Y_t^{M,N}$, Theorem~\ref{thm:estimate} and Lemmas~\ref{lem:expX2} and \ref{lem:expest}.
\end{proof}

\section{Proofs of Theorems~\ref{thm:Main1AK25} and \ref{thm:Main2AK25}{\ref{thm:measure4}}, {\ref{thm:measure4b}} and {\ref{thm:measure2}}} \label{sec:proofsmain}

In this section we give the proofs of Theorems~\ref{thm:Main1AK25} and \ref{thm:Main2AK25}{\ref{thm:measure4}}, {\ref{thm:measure4b}} and {\ref{thm:measure2}} by applying Theorem~\ref{thm:expint}.

\begin{proof}[Proof of Theorem~\ref{thm:Main1AK25}]
We follow the proof of \cite[Theorem~1.1]{AK25}.
Let $q\in \left[ 1, \frac{2m}{2m-1}\right)$ and $\alpha \in \left( 0,\frac{1}{m} \right)$.
Theorem~\ref{thm:expint} and Chebyshev's inequality imply that for any $\varepsilon' \in (0,1]$ and $t_0 \in (0, T]$,
\begin{align*}
&\lim _{h\downarrow 0} \sup _{N\in {\mathbb N}} P\left( \sup _{s,t\in \left[ t_0 , T\right]; |t-s|<h} \left\| Y_t^{M_N,N} - Y_s^{M_N,N}\right\| _{B_{q}^{\alpha} (\nu ^m)} > \varepsilon ' \right) =0,\\
&\lim _{R\uparrow \infty} \sup _{N\in {\mathbb N}} P\left( \left\| Y_{t_0}^{M_N,N}\right\| _{B_{q}^{\alpha} (\nu ^m)} > R \right) =0.
\end{align*}
Hence, in view of Proposition~\ref{prop:cptembedding} and the stationarity of $Y^{M_N,N} = X^{M_N,N} - Z$, by applying \cite[Theorem~4.2 of Chapter I]{IW} we have the tightness of the laws of $\{ Y^{M_N,N}\} _{N\in {\mathbb N}}$ on $C\left( [0,\infty ); B_{q}^{\alpha -\varepsilon}(\nu ^m) \right)$ for all $\varepsilon \in (0,\infty )$.
The tightness of the laws of $\{ Y^{M_N,N}\} _{N\in {\mathbb N}}$ on $C\left( [0,\infty ); B_{\frac{2m}{2m-1}}^{-\varepsilon}(\nu ^{m+\varepsilon}) \right)$ follows from the choice of $q$ sufficiently close to $\frac{2m}{2m-1}$ and  Proposition~\ref{prop:Besov}\ref{prop:Besov3}.
This fact and Proposition~\ref{prop:Z} yield the tightness of the laws of $X^{M_N,N}$ on $C\left( [0,\infty ); B_{\frac{2m}{2m-1}}^{-\varepsilon}(\nu ^{m+\varepsilon}) \right)$.
Since this result follows for all
\[
\nu (x)^{m+\varepsilon} = \left( 1+a|x|^2 \right) ^{-\frac{\sigma (m+\varepsilon )}{2}}, \quad \sigma \in (2,\infty ),
\]
by applying the argument above to suitable $\sigma ' \in (2,\sigma )$ instead of $\sigma$, we obtain the existence of the convergent sequence $\{ X^{M_{N(k)},N(k)}; k\in {\mathbb N}\}$ in the statement of Theorem~\ref{thm:Main1AK25}.

The proofs of the other statements are obtained in the same way as in the proof of \cite[Theorem~4.19]{AK20} (They are also omitted in \cite[Theorem~1.1]{AK25}).
So, we omit them.
\end{proof}

\begin{proof}[Proof of Theorem~\ref{thm:Main2AK25}\ref{thm:measure4}, \ref{thm:measure4b} and \ref{thm:measure2}]
Let $\beta \in (0,\infty )$ and take sufficiently small $\theta \in (0,1]$ which appears in Theorem~\ref{thm:expint}.
Note that for $n\in {\mathbb N}$ and $j\in {\mathbb N}$ the map $\phi \mapsto \left\| {\bf 1}_{|x|\leq n} \Delta _j \phi \right\| _{L^2(\nu )}$ from $B_{\frac{2m}{2m-1}}^{-\varepsilon} (\nu ^m)$ to ${\mathbb R}$ is continuous.
By Theorem~\ref{thm:Main1AK25}, for each $n\in {\mathbb N}$ and $J\in {\mathbb N}$ we have
\begin{align*}
& \int _{{\cal S'}({\mathbb R}^2)} \exp \left( \beta \sum _{j=-1}^J 2^{-\varepsilon j} \left\| {\bf 1}_{|x|\leq n} \Delta _j \phi \right\| _{L^2(\nu )}^{\theta} \right) \mu (d\phi )\\
&\leq \liminf _{k\rightarrow \infty} \int _{{\cal S'}({\mathbb R}^2)} \exp \left( \beta \sum _{j=-1}^J 2^{-\varepsilon j} \left\| {\bf 1}_{|x|\leq n} \Delta _j \phi \right\| _{L^2(\nu )}^{\theta} \right) \mu _{M_{N(k)},N(k)}(d\phi )\\
&\leq \sup _{N\in {\mathbb N}} E\left[ \exp \left( \beta \left\| X_t^{M_N, N} \right\| _{B_2^{-\varepsilon }(\nu )}^{\theta} \right) \right] \\
&\leq \sup _{N\in {\mathbb N}} E\left[ \exp \left( \beta \left\| Y_t^{M_N, N} \right\| _{B_2^{-\varepsilon }(\nu )}^{\theta} + \beta \left\| Z_t \right\| _{B_2^{-\varepsilon }(\nu )}^{\theta} \right) \right] .
\end{align*}
Hence, in view of Theorem~\ref{thm:expint} and Proposition~\ref{prop:Z}, it holds that
\[
\sup _{n,J \in {\mathbb N}} \int \exp \left( \beta \sum _{j=-1}^J 2^{-\varepsilon j} \left\| {\bf 1}_{|x|\leq n} \Delta _j \phi \right\| _{L^2 (\nu )}^{\theta} \right) \mu (d\phi ) < \infty .
\]
By taking the limit as $n\rightarrow \infty$ and $J\rightarrow \infty$ and applying the monotone convergence theorem, \ref{thm:measure4} is obtained.

From the stationarity of $X^{M,N}$ and Propositions~\ref{prop:Z} and \ref{prop:Besov}\ref{prop:Besov4}, for $J\in {\mathbb N}$ it follows that
\begin{align*}
&\int _{{\cal S'}({\mathbb R}^2)} \sup _{j=1,2,\dots ,J} 2^{- \varepsilon j} \left\| \Delta _j \phi \right\| _{L^p(\nu ^{\frac{p}{2}})}^2 \mu (d\phi )\\
&\leq \liminf _{k\rightarrow \infty} E\left[ \sup _{j=1,2,\dots ,J} 2^{- \varepsilon j} \left\| \Delta _j X_t ^{M_{N(k)},N(k)} \right\| _{L^p(\nu ^{\frac{p}{2}} )}^2 \right] \\
&\leq 2\sup _{N\in {\mathbb N}} E\left[ \sup _{j=1,2,\dots ,J} 2^{- \varepsilon j} \left\| \Delta _j Y_t ^{M_{N},N} \right\| _{L^p(\nu ^{\frac{p}{2}} )}^2 \right] + 2 E\left[ \sup _{j=1,2,\dots ,J} 2^{- \varepsilon j} \left\| \Delta _j Z_t \right\| _{L^p (\nu ^{\frac{p}{2}})}^2 \right]\\
&\leq \frac{2}{T}\sup _{N\in {\mathbb N}} \int _0^T E\left[ \left\| Y_t ^{M_{N},N} \right\| _{B_p^{-\varepsilon }(\nu ^{\frac{p}{2}})}^2 \right] dt + 2 E\left[ \left\| Z_t \right\| _{B_p^{-\varepsilon }(\nu ^{\frac{p}{2}})}^2 \right] \\
&\leq C \sup _{N\in {\mathbb N}} \int _0^T E\left[ \left\| Y_t ^{M_{N},N} \right\| _{B_2^{1-\varepsilon }(\nu )}^2 \right] dt + C .
\end{align*}
Hence, by applying Theorem~\ref{thm:expint} and taking limit as $J\rightarrow \infty$, we obtain \ref{thm:measure4b}.

The proof of \ref{thm:measure2} is the same as that of \cite[Theorem~1.2(i)]{AK25}.
Assume $\psi $ and $\rho$ are radial functions.
For $\theta \in O(2)$, we have the equalities that $U_{M,N}(\phi ) = U_{M,N}(\theta \phi)$ and that $\mu _0(d\phi ) = \mu _0 \circ \theta ^{-1} (d\phi )$.
This implies that $\mu _{M,N}$ is invariant with respect to the map $\theta$, hence so is the limit $\mu$.
Thus, we obtain \ref{thm:measure2}.
\end{proof}

\section{Reflection positivity via Nelson's method}\label{sec:RP}

Let $g_0 \in C^\infty ({\mathbb R})$ such that ${\bf 1}_{[-1,1]} \leq g_0 \leq {\bf 1}_{[-2,2]}$, and that $g_0$ is non-increasing on $[0,\infty )$ and non-decreasing on $(-\infty, 0]$, and let
\[
g_{M,N}(x) := \rho _{2M}(x) g_0 (2^N x_1), \quad x=(x_1, x_2) \in {\mathbb R}^2 .
\]
Denote
\[
V_{M,N}(\phi ; g) := \int _{{\mathbb R}^2} g(x) \left[ \sum _{k=1}^{2m} \frac{a_k}{k} (P_{M,N} \phi ) (x)^{\diamond k} \right] dx
\]
for $\phi \in {\cal S'}({\mathbb R}^2)$ and $g$ in ${\cal S}({\mathbb R}^2)$.

\begin{lem}\label{lem:RP01}
Let $\{ M_N; N\in {\mathbb N}\}$ be an ${\mathbb N}$-valued sequence such that
\[
\lim _{N\rightarrow \infty} M_N 2^{-\delta N} =0
\]
for all $\delta \in (0,1]$.
Then, it holds that
\[
V_{M_N,N}(X_t^{M_N,N} ; g_{M_N,N}) - E\left[ V_{M_N,N}(X_t^{M_N,N} ; g_{M_N,N})\right]
\]
converges to $0$ in probability as $N\rightarrow \infty$.
\end{lem}

\begin{proof}
By the definition of $Y_t^{M,N}$, we have
\begin{align*}
V_{M,N}(X_t^{M,N} ; g_{M,N})
&= \sum _{k=1}^{2m} \frac{a_k}{k} \int _{{\mathbb R}^2} g_{M,N} \left[  (P_{M,N} (Y_t^{M,N} + Z_t))^{\diamond k}\right] dx \\
&= \sum _{k=1}^{2m} \frac{a_k}{k} \sum _{l =0}^k \left( \begin{array}{c} k\\ l\end{array}\right) \int _{{\mathbb R}^2} g_{M,N} ( P_{M,N} Z_t)^{\diamond (k-l)} \left( P_{M,N} Y_t^{M,N}\right) ^l dx .
\end{align*}
Hence, for the proof, it is sufficient to show that the term
\[
I_{k,l}^{(N)} := \int _{{\mathbb R}^2} g_{M,N} ( P_{M,N} Z_t)^{\diamond (k-l)} \left( P_{M,N} Y_t^{M,N}\right) ^l dx
\]
converges to $0$ in probability and also in expectation as $N\rightarrow \infty$ for $k=1,2, \dots 2m$ and $l=0,1,\dots ,k$.

Since explicit calculations imply
\[
\left\| g_{M,N} \right\| _{L^p(1)} \leq C_p (M 2^{-N})^{1/p} , \quad \left\| g_{M,N} \right\| _{W^{1,p}(1)} \leq C_p 2^N (M 2^{-N})^{1/p},
\]
the interpolation inequality yields
\begin{equation}\label{eq:estf}
\left\| g_{M,N} \right\| _{W^{s,p}(1)} \leq C_p M^{1/p} 2^{[s-(1/p)])N} .
\end{equation}
This inequality and Proposition~\ref{prop:Besov} imply that for $s\in (0,\infty )$, $\varepsilon \in (0,1]$ and $p,q,r \in [1,\infty )$ such that $\frac{1}{p} + \frac{1}{q} = \frac{1}{r}$, we have
\begin{align*}
\left\| g_{M,N} ( P_{M,N} Z_t)^{\diamond (k-l)} \right\| _{B_r^{-s}(1)} &\leq \left\| \nu ^{-1} g_{M,N} \right\| _{B_p^{s+\varepsilon}(\nu )} \left\| ( P_{M,N} Z_t)^{\diamond (k-l)} \right\| _{B_q^{-s}(\nu )}\\
&\leq C_p M^{\frac{1+\sigma}{p}} 2^{\left( s+\varepsilon - \frac{1}{p} \right) N} \left\| ( P_{M,N} Z_t)^{\diamond (k-l)} \right\| _{B_q^{-s}(\nu )}.
\end{align*}
Hence, for $0< s < \frac{1}{r}$ and $\delta < \frac{1}{r} -s$, there exists a constant $C_{s,r,\delta}$ such that
\begin{equation}\label{eq:estfZ}
\left\| g_{M_N,N} ( P_{M_N,N} Z_t)^{\diamond (k-l)} \right\| _{B_r^{-s}(1)} \leq C_{s,r,\delta} Q 2^{-\delta N} .
\end{equation}
The almost-sure convergence and the convergence in expectation of $I_{k,0}^{(N)}$ follow from this inequality.

For $k=1,2, \dots 2m$ and $l=1,2, \dots ,k$ such that $l \neq 2m$, by Propositions~\ref{prop:BS}~and~\ref{prop:Besov} and \eqref{eq:estfZ}  we have that for sufficiently small $\varepsilon \in \left( 0, \frac{k}{4} \right)$
\begin{align}\label{eq:estIl<2m}
|I_{k,l}^{(N)}| &\leq C\left\| g_{M_N,N} ( P_{M_N,N} Z_t)^{\diamond (k-l)} \right\| _{B^{-\varepsilon}_{\frac{2m}{2m-l}}(1)} \left\| \left( P_{M_N,N} Y_t^{M_N,N}\right) ^l \right\| _{B^{\varepsilon}_{\frac{2m}{l}}(1)} \\
&\leq C_{s,r,\delta ,\varepsilon} Q 2^{\left( -\frac{2m-l}{2m}+2\varepsilon \right) N} \left\| P_{M_N,N} Y_t^{M_N,N} \right\| _{B^{\varepsilon}_{2m}(1)}^l . \notag
\end{align}
Since the definition of the paraproduct $\mbox{\textcircled{\scriptsize$<$}}$ implies that the Fourier transformation of $\rho _M \mbox{\textcircled{\scriptsize$<$}} (P_N Y_t^{M_N,N})$ is included in the ball centered at the origin with radius $2^{N+1}$, similarly to Proposition~\ref{prop:PN} we have
\[
\left\| \rho _M \mbox{\textcircled{\scriptsize$<$}} \left( P_N Y_t^{M_N,N}\right) \right\| _{B^{\varepsilon}_{2m}(1)} \leq C_\varepsilon 2^{2\varepsilon N} \left\| \rho _M \mbox{\textcircled{\scriptsize$<$}} \left( P_N Y_t^{M_N,N} \right) \right\| _{B^{-\varepsilon}_{2m}(1)} .
\]
This inequality and Propositions~\ref{prop:paraproduct}~and~\ref{prop:PN} yield
\begin{align*}
&\left\| P_{M,N} Y_t^{M_N,N} \right\| _{B^{\varepsilon}_{2m}(1)} \\
&\leq  C_\varepsilon 2^{2\varepsilon N} \left\| \rho _M \mbox{\textcircled{\scriptsize$<$}} \left( P_N Y_t^{M_N,N} \right) \right\| _{B^{-\varepsilon}_{2m}(1)} + \left\| \rho _M \mbox{\textcircled{\scriptsize$\geqslant$}} \left( P_N Y_t^{M_N,N}\right) \right\| _{B^{\varepsilon}_{2m}(1)} \\
&\leq  C_\varepsilon 2^{2\varepsilon N} \left( \left\| \rho _M  P_N Y_t^{M_N,N} \right\| _{B^{-\varepsilon}_{2m}(1)} + \left\| \rho _M \mbox{\textcircled{\scriptsize$\geqslant$}} \left( P_N Y_t^{M_N,N} \right) \right\| _{B^{-\varepsilon}_{2m}(1)}  \right) \\
&\quad + \left\| \rho _M \mbox{\textcircled{\scriptsize$\geqslant$}} \left( P_N Y_t^{M_N,N}\right) \right\| _{B^{\varepsilon}_{2m}(1)} \\
&\leq C_\varepsilon 2^{2\varepsilon N} \left( \left\| P_{M,N} Y_t^{M_N,N} \right\| _{B^{-\varepsilon}_{2m}(1)} + \left\| \rho _M \right\| _{B^{1+\varepsilon}_{\infty}(1)} \left\| P_N Y_t^{M_N,N}\right\| _{B^{-1}_{2m}(1)} \right) \\
\end{align*}
Hence, from the fact that $\sup _{M} \left\| \rho _M \right\| _{W^{2,\infty}(1)} <\infty$, \eqref{eq:estIl<2m} and Propositions~\ref{prop:Besov}\ref{prop:Besov4}~and~\ref{prop:comP0} we obtain
\begin{align*}
|I_{k,l}^{(N)}| &\leq C_{s,r,\delta ,\varepsilon} Q 2^{\left( -\frac{2m-l}{2m} + 2\varepsilon (l+1) \right) N} \left( \left\| P_{M_N,N} Y_t^{M_N,N} \right\| _{L^{2m}(1)}^l + \left\| Y_t^{M_N,N}\right\| _{L^2(1)}^l  \right)\\
&\leq C_{s,r,\delta ,\varepsilon} Q M_N^{\sigma l} 2^{\left( -\frac{2m-l}{2m} + 2\varepsilon (l+1) \right) N} \left( \left\| P_{M_N,N} Y_t^{M_N,N} \right\| _{L^{2m}(\nu )}^l + \left\| Y_t^{M_N,N}\right\| _{L^2(\nu )}^l \right).
\end{align*}
In view of Theorem~\ref{thm:expint}, this inequality yields that the convergence in probability and in expectation of $I_{k,l}^{(N)}$ to $0$ follows for $k=1,2, \dots 2m$ and $l=1,2, \dots ,k$ such that $l \neq 2m$.

Now we consider the case that $k= l =2m$.
Define $\theta _N \in (0,\frac{\pi}{2})$ by $\sin \theta _N = 2^{-N+1}$, and an operator $\Theta _N$ on ${\cal S}({\mathbb R}^2)$ by $(\Theta _N f)(x) := f(|x|\cos \theta _N , |x|\sin \theta _N)$.
Note that $\Theta _N$ rotates the argument of the function by angle $\theta _N$ around the origin.
Then, by the definition of $g_{M,N}$ we have
\begin{equation}\label{eq:gMNrotation}
\sum _{j=0}^{n_N} \left( \Theta _N^j g_{M,N}\right) (x) {\mathbf 1}_{[1,\infty)}(|x|) \leq 1
\end{equation}
where $n_N := \max \{ n\in {\mathbb N}\cup \{ 0\}: \theta _N (n +1 )< \pi \}$.
Let $\{ N(k)\} _{k\in {\mathbb N}}$ be an arbitrary subsequence of ${\mathbb N}$.
From Theorem~\ref{thm:expint} and the stationarity of $Y_{t}^{M_N,N} = X_{t}^{M_N,N} - Z_t$ we have
\[
\sup _{N\in {\mathbb N}} \left\| x\mapsto \nu (x) E\left[ \left| P_{M_N,N} Y_t^{M_N,N} (x) \right| ^{2m} \right] \right\| _{L^1(1)} < \infty .
\]
Hence, by the Banach-Alaoglu theorem we have a subsequence $\{ N'(k)\} _{k\in {\mathbb N}}$ of $\{ N(k)\} _{k\in {\mathbb N}}$ such that 
\[
\nu E\left[ \left| P_{M_{N'(k)},N'(k)} Y_t^{M_{N'(k)},N'(k)} \right| ^{2m} \right]
\]
converges weakly in $L^1(1)$.
Denote the limit by ${\cal E}_Y$.
Then, by noting that the law of $P_{M_{N'(k)},N'(k)} Y_t^{M_{N'(k)},N'(k)}$ is rotation invariant (see the proof of Theorem~\ref{thm:Main2AK25}\ref{thm:measure2}), we have
\begin{align*}
&E\left[ \int _{{\mathbb R}^2} g_{M_{N'(k)},{N'(k)}} \left( P_{M_{N'(k)},N'(k)} Y_t^{M_{N'(k)},N'(k)} \right) ^{2m} dx \right] \\
&= \int _{|x|< 1} g_{M_{N'(k)},{N'(k)}} E\left[ \left( P_{M_{N'(k)},N'(k)} Y_t^{M_{N'(k)},N'(k)} \right) ^{2m} \right] dx \\
& \quad + \frac{1}{n_{N'(k)}} \sum _{j=0}^{n_{N'(k)}}\int _{|x|\geq 1} \left( \Theta _N^j g_{M_{N'(k)},{N'(k)}} \right)  E\left[ \left( P_{M_{N'(k)},N'(k)} Y_t^{M_{N'(k)},N'(k)} \right) ^{2m} \right] dx .
\end{align*}
In view of \eqref{eq:gMNrotation}, the support of $P_{M_{N'(k)},N'(k)} Y_t^{M_{N'(k)},N'(k)}$ and the fact that $g_{M_N ,N}(x)$ is decreasing for $|x|<1$, it follows that for each $\tilde{N}\in {\mathbb N}$ and $N'(k) \geq \tilde{N}$, 
\begin{align*}
&E\left[ \int _{{\mathbb R}^2} g_{M_{N'(k)},{N'(k)}} \left( P_{M_{N'(k)},N'(k)} Y_t^{M_{N'(k)},N'(k)} \right) ^{2m} dx \right] \\
&\leq \int _{|x|< 1} g_{M_{\tilde{N}},{\tilde{N}}} E\left[ \left( P_{M_{N'(k)},N'(k)} Y_t^{M_{N'(k)},N'(k)} \right) ^{2m} \right] dx \\
& \quad + \frac{1}{n_{N'(k)}} \int _{|x|\geq 1} E\left[ \left( P_{M_{N'(k)},N'(k)} Y_t^{M_{N'(k)},N'(k)} \right) ^{2m} \right] dx \\
&\leq \left( \sup _{x:|x|<1} \nu (x)^{-1}\right) \int _{|x|< 1} g_{M_{\tilde{N}},{\tilde{N}}} \nu E\left[ \left( P_{M_{N'(k)},N'(k)} Y_t^{M_{N'(k)},N'(k)} \right) ^{2m} \right] dx \\
& \quad + \frac{C M_{N'(k)}^\sigma }{n_{N'(k)}} \int _{|x|\geq 1} \nu E\left[ \left( P_{M_{N'(k)},N'(k)} Y_t^{M_{N'(k)},N'(k)} \right) ^{2m} \right] dx .
\end{align*}
Taking $\limsup _{k\rightarrow \infty}$ in both sides yields
\begin{align*}
&\limsup _{k\rightarrow \infty} E\left[ \int _{{\mathbb R}^2} g_{M_{N'(k)},{N'(k)}} \left( P_{M_{N'(k)},N'(k)} Y_t^{M_{N'(k)},N'(k)} \right) ^{2m} dx \right] \\
&\leq \left( \sup _{x:|x|<1} \nu (x)^{-1}\right) E\left[ \int _{|x|< 1} g_{M_{\tilde{N}},{\tilde{N}}} {\cal E}_Y dx \right]
\end{align*}
By noting that the right-hand side of this inequality converges to $0$ as $\tilde{N} \rightarrow \infty$ we obtain
\[
\lim _{k\rightarrow \infty} E\left[ \int _{{\mathbb R}^2} g_{M_{N'(k)},{N'(k)}} \left( P_{M_{N'(k)},N'(k)} Y_t^{M_{N'(k)},N'(k)} \right) ^{2m} dx \right] =0 .
\]
Since $\{ N(k)\} _{k\in {\mathbb N}}$ is an arbitrary subsequence of ${\mathbb N}$, it follows that
\[
\lim _{N\rightarrow \infty} E\left[ \int _{{\mathbb R}^2} g_{M_N,N} \left( P_{M_N,N} Y_t^{M_N,N} \right) ^{2m} dx \right] =0 .
\]
This convergence and the nonnegativity of the integrand yield the convergence also in probability of $I_{2m,2m}^{(N)}$ to $0$.
\end{proof}

\begin{lem}\label{lem:RP02}
Assume that $\{ M_N; N\in {\mathbb N}\}$ 
\[
\lim _{N\rightarrow \infty} M_N N^{-\delta} =0
\]
for some $\delta \in \left( 0,\frac{1}{2} \right)$, which is a stronger condition than that in Lemma~\ref{lem:RP01}.
Then, it holds that
\[
\sup _{N\in {\mathbb N}} E\left[ \left| V_{M_N,N}(X_t^{M_N,N} ; g_{M_N,N}) \right| \exp \left( \lambda V_{M_N,N}(X_t^{M_N,N} ; g_{M_N,N}) \right) \right] <\infty .
\]
In particular, $\left\{ \exp \left( \lambda V_{M_N,N}(X_t^{M_N,N} ; g_{M_N,N}) \right) \right\} _{N\in {\mathbb N}}$ are uniformly integrable.
\end{lem}

\begin{proof}
Since the law of $X_t^{M,N}$ is $\mu _{M,N}$, it holds that
\begin{align*}
&E\left[ |V_{M_N,N}(X_t^{M_N,N} ; g_{M_N,N}) | \exp \left( \lambda V_{M_N,N}(X_t^{M_N,N} ; g_{M_N,N}) \right) \right]\\
&=\frac{1}{\widetilde{Z}_{M_N,N}} E\left[ \left| \sum _{k=1}^{2m} \frac{a_k}{k} \int _{{\mathbb R}^2} g_{M,N} (P_{M,N} Z_t ) ^{\diamond k} dx \right| \right. \\
&\quad \hspace{3cm} \times \left. \exp \left( - \lambda \sum _{k=1}^{2m} \frac{a_k}{k} \int _{{\mathbb R}^2} (1-g_{M_N,N})  (P_{M,N} Z_t ) ^{\diamond k} dx \right) \right] ,
\end{align*}
where we recall that
\[
\widetilde{Z}_{M,N} = E\left[ \exp \left( - \lambda \sum _{k=1}^{2m} \frac{a_k}{k} \int _{{\mathbb R}^2}  (P_{M,N} Z_t ) ^{\diamond k} dx \right) \right] .
\]
Hence, in view of Schwarz's iequality and the assumption of the lemma, it is sufficient to show that for sufficiently small $\delta \in (0,1]$ and $k=1,2, \dots , 2m$,
\begin{align}
&E\left[ \left| \int _{{\mathbb R}^2} g_{M,N} (P_{M,N} Z_t ) ^{\diamond k} dx \right| ^2 \right] \leq C_\delta 2^{-\delta N}, \label{eq:lemRP02-011}\\
&\sup _{N\in {\mathbb N}} E\left[ \exp \left( - 2\lambda \sum _{k=1}^{2m} \frac{a_k}{k} \int _{{\mathbb R}^2} (1-g_{M_N,N})  (P_{M,N} Z_t ) ^{\diamond k} dx \right) \right] \leq C_\delta \exp \left( C_\delta M^{2+\delta} \right) , \label{eq:lemRP02-012}\\
&\inf_{M, N\in {\mathbb N}} \widetilde{Z}_{M,N} >0 . \label{eq:lemRP02-013}
\end{align}
Jensen's inequality and the fact that $E\left[  (P_{M,N} Z_t ) ^{\diamond k} (x) \right] =0$ for $x\in {\mathbb R}^2$ imply  
\[
\widetilde{Z}_{M,N} \geq \exp \left( - \lambda \sum _{k=1}^{2m} \frac{a_k}{k} E\left[ \int _{{\mathbb R}^2}  (P_{M,N} Z_t ) ^{\diamond k} dx \right] \right)  = 1.
\]
This yields \eqref{eq:lemRP02-013}.

For the proof of \eqref{eq:lemRP02-011}, note that for $\varepsilon \in \left( 0, \frac{1}{4} \right]$
\begin{align*}
\left\| \nu ^{-1} g_{M,N} \right\| _{B_2^{\varepsilon} (\nu)} &\leq C \left\| \rho _{4M} \nu ^{-1} \right\| _{B_4^{\varepsilon} (\nu)} \left\| g_{M,N} \right\| _{B_4^{\varepsilon} (\nu)}\\
&\leq C M^\frac{\sigma}{4} \left\| g_{M,N} \right\| _{B_4^{\varepsilon} (\nu)}.
\end{align*}
Hence, by \eqref{eq:estf} we have
\begin{equation}\label{eq:lemRP02-016}
\left\| \nu ^{-1} g_{M,N} \right\| _{B_2^{\varepsilon} (\nu)} \leq C M^\frac{\sigma + 1}{4} 2^{\left( \varepsilon - \frac{1}{4} \right) N} .
\end{equation}
Since Proposition~\ref{prop:Besov} implies that for $\varepsilon \in \left( 0, \frac{1}{8} \right]$
\begin{align*}
E\left[ \left| \int _{{\mathbb R}^2} (P_{M,N} Z_t ) ^{\diamond k} dx \right| ^2 \right] &= E\left[ \left| \int _{{\mathbb R}^2} (\nu ^{-1} g_{M,N}) (P_{M,N} Z_t ) ^{\diamond k} \nu dx \right| ^2 \right]\\
&\leq \left\| \nu ^{-1} g_{M,N} \right\| _{B_2^{\varepsilon} (\nu)} ^2 E\left[ \left\|  (P_{M,N} Z_t ) ^{\diamond k} \right\| _{B_2^{-\varepsilon} (\nu)}^2 \right] ,
\end{align*}
we obtain \eqref{eq:lemRP02-011} by \eqref{eq:lemRP02-016} and Proposition~\ref{prop:Z}.

Now we prove \eqref{eq:lemRP02-012}.
Since for $x\in {\mathbb R}$ and $c\in (0,\infty )$
\[
\left| \sum _{k=1}^{2m} \frac{a_k}{k} H_k (x;c) \right| \leq C (1\vee c)^{m}
\]
where $H_k (x;c)$ is defined in \eqref{eq:Hermite}, we have that
\begin{align*}
\lambda \sum _{k=1}^{2m} \frac{a_k}{k} \int _{{\mathbb R}^2} (1-g_{M,N}) (P_{M,N} Z_t ) ^{\diamond k} dx &\geq - C ( C^{(N)})^{m} \int _{{\mathbb R}^2} {\bf 1}_{|x|\leq 2M} dx \\
&\geq - C M^2 ( C^{(N)})^{m} .
\end{align*}
This and \eqref{eq:CN} yield that
\begin{equation}\label{eq:lemRP02-020}
\lambda \sum _{k=1}^{2m} \frac{a_k}{k} \int _{{\mathbb R}^2} (1-g_{M,N}) (P_{M,N} Z_t ) ^{\diamond k} dx \geq - C M^2 (\log 2^N)^{m}
\end{equation}
for sufficiently large $N$.
On the other hand, a similar argument to the proof to obtain \cite[(3.6)]{AK25} implies that
\[
E\left[ \left\| (P_{M,N_2} Z_t ) ^{\diamond k} - (P_{M,N_1} Z_t ) ^{\diamond k} \right\| _{B_{2,2}^{-\varepsilon}(1)} ^2 \right] \leq C \left( \int _{{\mathbb R}^2} \rho _M^2 dx \right) \sum _{j= N_1}^{N_2} 2^{-\varepsilon j}
\]
for $N_1,N_2 \in {\mathbb N}$ such that $N_1 < N_2$.
Hence, by the hypercontractivity of Gaussian polynomials (see e.g. \cite[Theorem~5.10, Remarks~5.11 and 5.13]{Ja}), Proposition~\ref{prop:Z} and \eqref{eq:estf} we have 
\begin{equation}\label{eq:lemRP02-021}\begin{array}{l}
\displaystyle E\left[ \left| \lambda \sum _{k=1}^{2m} \frac{a_k}{k} \int _{{\mathbb R}^2} (1-g_{M,N_2})  (P_{M,N_2} Z_t ) ^{\diamond k} dx \right. \right. \\
\displaystyle \qquad \qquad \left. \left. - \lambda \sum _{k=1}^{2m} \frac{a_k}{k} \int _{{\mathbb R}^2} (1-g_{M,N_1}) (P_{M,N_1} Z_t ) ^{\diamond k} dx \right| ^p \right] ^{\frac{1}{p}}\\
\displaystyle \leq C_\delta (p-1)^m M^2 2^{-\delta N_1}
\end{array}\end{equation}
for sufficiently small $\delta \in (0,1]$, $p\in [2,\infty )$, and $N_1,N_2 \in {\mathbb N}$ such that $N_1 < N_2$.
In view of \eqref{eq:lemRP02-020} and \eqref{eq:lemRP02-021}, Proposition~\ref{prop:Nelson} is applicable and it follows that
\begin{equation}\label{eq:lemRP02-017}
E\left[ \exp \left( - 2\lambda \sum _{k=1}^{2m} \frac{a_k}{k} \int _{{\mathbb R}^2} (1-g_{M,N})  (P_{M,N} Z_t ) ^{\diamond k} dx \right) \right] \leq C_\delta \exp \left( C_\delta M^{2+\delta} \right)
\end{equation}
for $\delta \in (0,1]$. 
Hence, we obtain \eqref{eq:lemRP02-012} by \eqref{eq:estf} and \eqref{eq:lemRP02-017}.
\end{proof}


\begin{proof}[Proof of Theorem~\ref{thm:Main2AK25}{\ref{thm:reflectionpositive}}]
Let $F$ as in Theorem~\ref{thm:Main2AK25}{\ref{thm:reflectionpositive}}.
For any positive constant $\zeta _{M,N}$, it holds that
\begin{align*}
&\int \overline{F^\dagger (\phi )} F(\phi ) \mu _{M,N}(d\phi ) \\
&= Z_{M,N}^{-1} \int \overline{F^\dagger (\phi )} F(\phi ) \exp \left( - \lambda V_{M,N}(\phi ; 1)\right) \mu _0(d\phi )\\
&= \zeta _{M,N}^{-1} \int \overline{F^\dagger (\phi )} F(\phi ) \exp \left( - \lambda V_{M,N}(\phi ; 1-g_{M,N}) \right) \mu _0(d\phi )\\
&\quad + Z_{M,N}^{-1} \int \overline{F^\dagger (\phi )} F(\phi ) \exp \left( - \lambda V_{M,N}(\phi ; 1) \right) \\
&\quad \hspace{4cm} \times \left( 1-\frac{Z_{M,N}}{\zeta _{M,N}}\exp \left( \lambda V_{M,N}(\phi ; g_{M,N}) \right) \right) \mu _0(d\phi )\\
&\geq \zeta _{M,N}^{-1} \int \overline{F^\dagger (\phi )} F(\phi ) \exp \left( - \lambda V_{M,N}(\phi ; 1-g_{M,N}) \right) \mu _0(d\phi )\\
&\quad - \| F\| _\infty ^2 E\left[ \left| 1-\frac{Z_{M,N}}{\zeta _{M,N}}\exp \left( \lambda V_{M,N}(X_t^{M,N} ; g_{M,N}) \right) \right| \right] .
\end{align*}
Hence, by letting 
\[
\zeta _{M,N}= Z_{M,N} \exp \left( E\left[ \lambda V_{M,N}(X_t^{M,N} ; g_{M,N}) \right] \right),
\]
we have
\begin{equation}\label{eq:thmRP01}\begin{array}{l}
\displaystyle \int \overline{F^\dagger (\phi )} F(\phi ) \mu _{M,N}(d\phi ) \\
\displaystyle \geq \zeta _{M,N}^{-1} \int \overline{F^\dagger (\phi )} F(\phi ) \exp \left( - \lambda V_{M,N}(\phi ; 1-g_{M,N}) \right) \mu _0(d\phi )\\
\displaystyle \quad - \| F\| _\infty ^2 E\left[ \left| 1-\exp \left( \lambda \left( V_{M,N}(X_t^{M,N} ; g_{M,N}) - E\left[ V_{M,N}(X_t^{M_N,N} ; g_{M,N}) \right] \right) \right) \right| \right] .
\end{array}\end{equation}
We prove the first term in the right-hand side of \eqref{eq:thmRP01} is non-negative.
Since $V_{M,N} (\phi ; (1-g_{M,N}){\bf 1}_{x_1>0})$ and  $V_{M,N} (\phi ; (1-g_{M,N}){\bf 1}_{x_1<0})$ are measurable with respect to the $\sigma$-fields generated by $\left\{ \langle h, \phi\rangle : h\in C_0^\infty,\ {\rm supp}h \subset \{ (x_1,x_2): x_1 >0 \}\right\}$ and  $\left\{ \langle h, \phi\rangle : h\in C_0^\infty,\ {\rm supp}h \subset \{ (x_1,x_2): x_1 <0 \}\right\}$, respectively, by the Markov property of the free field (see \cite[Theorem~5]{Ne73a}) we have the independence of  
$V_{M,N} (\phi ; (1-g_{M,N}){\bf 1}_{x_1>0})$ and  $V_{M,N} (\phi ; (1-g_{M,N}){\bf 1}_{x_1<0})$ under $\mu _0(d\phi | \phi |_{x_1=0} )$.
This fact and the equality of the laws of $\phi ^\dagger$ and $\phi$ under $\mu _0(d\phi |\ \phi |_{x_1=0} )$ imply
\begin{align*}
&\int \overline{F^\dagger (\phi )} F(\phi ) \exp \left( - \lambda V_{M,N}(\phi ; 1-g_{M,N}) \right) \mu _0(d\phi ) \\
&= \int \left( \int F(\phi ) \exp \left( - \lambda V_{M,N} (\phi ; (1-g_{M,N}){\bf 1}_{x_1>0}) \right) \mu _0(d\phi |\  \phi |_{x_1=0} ) \right) \\
&\quad \quad \times \left( \int \overline{F^\dagger (\phi )} \exp \left( - \lambda V_{M,N}(\phi ;(1-g_{M,N}){\bf 1}_{x_1<0}) \right) \mu _0(d\phi |\  \phi |_{x_1=0}) \right) \mu _0(d\phi ) \\
&= \int \left| \int F(\phi ) \exp \left( - \lambda V_{M,N} (\phi ; (1-g_{M,N}){\bf 1}_{x_1>0}) \right) \mu _0(d\phi |\  \phi |_{x_1=0} ) \right| ^2 \mu _0(d\phi ) .
\end{align*}
Thus, we obtain the nonnegativity of the first term on the right-hand side of \eqref{eq:thmRP01}.
In view of Lemmas~\ref{lem:RP01} and \ref{lem:RP02}, we are able to apply the dominate convergence theorem and obtain
\[
\liminf _{N\rightarrow \infty} \int \overline{F^\dagger (\phi )} F(\phi ) \mu _{M_N,N}(d\phi ) \geq 0.
\]
Hence, the weak convergence of $\mu _{M_N,N}$ to $\mu$ yields
\[
\int \overline{F^\dagger (\phi )} F(\phi ) \mu (d\phi ) \geq 0.
\]
Therefore, $\mu$ has the reflection positivity.
\end{proof}

\section{Sub-Gaussianity and nontriviality}\label{sec:subGaussian}

First we prove Theorem~\ref{thm:Main2AK25}\ref{thm:subGaussian}.
For the proof we apply the idea originally introduced in \cite{HaSt22} by following the argument in \cite{DDJ24}.

Let $\delta \in (0,1]$ and $f\in C_0^\infty ({\mathbb R}^2)$ such that $\| f\|_{B_\infty^1} \leq 1$ be fixed.
Define a probability measure $\mu _{M_N ,N}^{\delta, f}$ on ${\cal S}'({\mathbb R}^2)$ by
\[
\mu _{M_N ,N}^{\delta, f} (d\phi ) := \frac{e^{\delta \langle f, P_{M,N} \phi \rangle ^{2m}} }{\int _{{\cal S}'({\mathbb R}^2)} e^{\delta \langle f, P_{M,N} \phi \rangle ^{2m}} \mu _{M,N} (d\phi ) } \mu _{M,N} (d\phi )
\]

\begin{lem}\label{lem:subGaussian}
Let $\{ M_N; N\in {\mathbb N}\}$ be an ${\mathbb N}$-valued sequence such that
\[
\lim _{N\rightarrow \infty} M_N 2^{-\tilde{\delta} N} =0
\]
for all $\tilde{\delta} \in (0,1]$.
Then, for sufficiently small $\delta \in (0,1]$, it holds that
\[
\sup _{N\in {\mathbb N}} \int _{{\cal S}'({\mathbb R}^2)} \langle f, P_{M_N,N} \phi \rangle ^{2m} \mu _{M_N ,N}^{\delta, f} (d\phi ) < \infty.
\]
\end{lem}

\begin{proof}
Similarly to Section~\ref{sec:mainthm} we consider the stochastic quantization for $\mu _{M_N ,N}^{\delta, f} $ instead of $\mu _{M_N ,N}$, and obtain the estimate by repeating the argument in Section~\ref{sec:estsolution}.
Precisely, instead of \eqref{eq:SDEN3} we introduce
\begin{equation}\label{eq:SDENf3}\left\{ \begin{array}{rl}
\displaystyle \partial _t X_t^{\delta, f,M,N}(x)
&\displaystyle \!\!\! = \dot{W}_t(x) - (-\triangle +m_0^2) X_t^{\delta, f,M,N}(x)\\[3mm]
&\displaystyle \quad \!\!\! - \lambda P_{M,N}^* \left( \sum _{k=0}^{2m-1} a_{k+1} (P_{M,N} X_t^{\delta, f,M,N})^{\diamond k} (x) \right) \\[3mm]
&\displaystyle \quad \!\!\!  + 2m \delta \left\langle f, P_{M,N} X_t^{\delta, f,M,N} \right\rangle ^{2m-1} P_{M,N}^* f
\end{array}\right. \end{equation}
where by taking $\delta \in (0,1]$ sufficiently small we choose the initial condition $X_t^{\delta, f,M,N}$ so that the pair $(X_t^{\delta, f,M,N}, Z_t)$ is a stationary Markov process.
The existence of the stationary process is not trivial, but obtained by \eqref{eq:energyestYf} below and a similarly argument to that after the proof of \cite[Theorem 4.1]{AK20}.
From the choice of the initial condition, it follows that the law of $X_t^{\delta, f,M,N}$ is equal to $\mu _{M_N ,N}^{\delta, f}$.

As in Section~\ref{sec:estsolution}, we let $Y_t^{\delta, f,M,N} := X_t^{\delta, f,M,N} -Z_t$ and consider the stochastic partial differential equation which $Y_t^{\delta, f,M,N}$ satisfies:
\begin{equation}\label{eq:PDEXf1}\begin{array}{l}
\displaystyle \partial _t Y^{\delta, f,M,N}_t + (- \triangle +m_0^2) Y^{\delta, f,M,N}_t\\
\displaystyle = -\lambda P_{M,N}^* \sum _{k=0}^{2m-1} a_{k+1} \sum _{l =0}^k \left( \begin{array}{c} k\\ l\end{array}\right) (P_{M,N} Z_t)^{\diamond (k-l)} \left( P_{M,N} Y_t^{\delta, f,M,N}\right) ^l \\
\displaystyle \quad + 2m \delta \left\langle f, P_{M,N} (Y_t^{\delta, f,M,N} +Z_t) \right\rangle ^{2m-1} P_{M,N}^* f .
\end{array}\end{equation}
Since
\begin{align*}
&\left| \int _{{\mathbb R}^2} Y_t^{\delta, f,M,N} \left( \left\langle f, P_{M,N} (Y_t^{\delta, f,M,N} +Z_t) \right\rangle ^{2m-1} P_{M,N}^* f\right) \nu dx \right| \\
&\leq \left| \left\langle f, P_{M,N} (Y_t^{\delta, f,M,N} +Z_t) \right\rangle \right| ^{2m-1} \left| \left\langle f, P_{M,N} \left( \nu Y_t^{\delta, f,M,N} \right) \right\rangle \right| \\
&\leq 2^{2m-2} \left( \left| \left\langle f, P_{M,N} Y_t^{\delta, f,M,N} \right\rangle \right| ^{2m-1} + \left| \left\langle f, P_{M,N} Z_t \right\rangle \right| ^{2m-1}  \right) \\
&\quad \times \left| \left\langle f, P_{M,N} \left( \nu Y_t^{\delta, f,M,N} \right) \right\rangle \right| ,
\end{align*}
Schwarz's inequality and Proposition~\ref{prop:Besov}\ref{prop:Besov2} imply
\begin{align*}
&\left| \int _{{\mathbb R}^2} Y_t^{\delta, f,M,N} \left( \left\langle f, P_{M,N} (Y_t^{\delta, f,M,N} +Z_t) \right\rangle ^{2m-1} P_{M,N}^* f\right) \nu dx \right| \\
&\leq 2^{2m-2} \left( \| \nu ^{-1} f\| _{L^2(\nu )}^{2m-1} \left\| P_{M,N} Y_t^{\delta, f,M,N} \right\| _{L^2(\nu )} ^{2m-1} + \| \nu ^{-1} f\| _{B_2^{\varepsilon} (\nu )}^{2m-1}  \left\| P_{M,N} Z_t \right\| _{B_2^{-\frac{\varepsilon}{2}} (\nu )} ^{2m-1}  \right) \\
&\quad \times \| \nu ^{-1} f\| _{L^2(\nu )} \left\| P_{M,N} \left( \nu Y_t^{\delta, f,M,N} \right) \right\| _{L^2(\nu )} \\
&\leq C \| \nu ^{-1} f\| _{B_2^{\varepsilon} (\nu )}^{2m} \left( \left\| P_{M,N} Y_t^{\delta, f,M,N} \right\| _{L^2(\nu )} ^{2m-1} + Q \right) \left\| \frac{1}{\nu} P_{M,N} \left( \nu Y_t^{\delta, f,M,N} \right)  \right\| _{L^2(\nu )}.
\end{align*}
Hence,  Proposition~\ref{lem:comP2} yields
\begin{align*}
&\left| \int _{{\mathbb R}^2} Y_t^{\delta, f,M,N} \left( \left\langle f, P_{M,N} (Y_t^{\delta, f,M,N} +Z_t) \right\rangle ^{2m-1} P_{M,N}^* f\right) \nu dx \right| \\
&\leq C \| \nu ^{-1} f\| _{B_2^{\varepsilon} (\nu )}^{2m} \left( \left\| P_{M,N} Y_t^{\delta, f,M,N} \right\| _{L^2(\nu )} ^{2m-1} + Q \right) \\
&\quad \hspace{1cm} \times \left( \left\| P_{M,N} Y_t^{\delta, f,M,N}  \right\| _{L^2(\nu )} + M^\sigma 2^{-N} \left\|  Y_t^{\delta, f,M,N}  \right\| _{L^2(\nu )} \right)  \\
&\leq C \| \nu ^{-1} f\| _{B_2^{\varepsilon} (\nu )}^{2m} \left( \left\| P_{M,N} Y_t^{\delta, f,M,N} \right\| _{L^2(\nu )} ^{2m} + M^{2m \sigma} 2^{-2mN} \left\|  Y_t^{\delta, f,M,N}  \right\| _{L^2(\nu )}^{2m} + Q \right) .
\end{align*}
This implies that the last term in \eqref{eq:PDEXf1} is well-estimated for sufficiently small $\delta \in (0,1]$, and hence by a similar way to the proof of Proposition~\ref{prop:energy} we obtain that for $\varepsilon \in (0,1]$ and $t\in [0,T]$ it holds that
\begin{equation}\label{eq:energyestYf}\begin{array}{l}
\displaystyle \partial _t \left\| Y_t^{\delta, f,M,N}\right\| _{L^2(\nu)}^2 + m_0^2 \left\| Y_t^{\delta, f,M,N}\right\| _{L^2(\nu )}^2 + \left\| \nabla Y_t^{\delta, f,M,N}\right\| _{L^2(\nu )}^2 \\
\displaystyle \hspace{7cm} + \lambda \left\| P_{M,N} Y_t^{\delta, f,M,N} \right\| _{L^{2m}(\nu)}^{2m} \\
\displaystyle \leq C M^{2m \sigma} 2^{-2m N} \left\| Y_t^{\delta, f,M,N} \right\| _{L^{2m}(\nu)}^{2m} + K_{M,N} Q .
\end{array}\end{equation}

This inequality and the stationarity of $Y_t^{f,M,N} = X_t^{f,M,N} - Z_t$ imply
\begin{equation}\label{eq:lemsubGaussian01}
\lambda E\left[ \left\| P_{M,N} Y_t^{f,M,N} \right\| _{L^{2m}(\nu)}^{2m} \right] \leq  C M^{2m \sigma} 2^{-2m N} E\left[ \left\| Y_t^{f,M,N} \right\| _{L^{2m}(\nu)}^{2m} \right] + K_{M,N}.
\end{equation}
Next we give the estimate of the first term in the right-hand side of \eqref{eq:lemsubGaussian01} similarly as in the proof of Lemma~\ref{lem:expX2}.
By using the argument to obtain \eqref{eq:energyestYf}, similarly to the proof of Lemma~\ref{lem:expX}, we have
\begin{equation}\label{eq:lemsubGaussian02}\begin{array}{l}
\displaystyle \int _{{\mathbb R}^2} Y_t^{\delta, f,M,N} \partial _t Y_t^{\delta, f,M,N} h_n dx \\
\displaystyle \leq - \left\| \nabla Y_t^{\delta, f,M,N} \right\| _{L^2(h_n)} ^2 - m_0^2 \left\| Y_t^{\delta, f,M,N} \right\| _{L^2(h_n)} ^2  - \frac{\lambda a_{2m}}{2} \left\| P_{M,N} Y_t^{\delta, f,M,N} \right\| _{L^{2m}(1)}^{2m} \\
\displaystyle \quad + R_t^{\delta, f,M,N} (n) + M^\sigma 2^{\varepsilon N} Q
\end{array}\end{equation}
where $h_n$ is defined as in the proof of Lemma~\ref{lem:expX} and
\begin{align*}
R_t^{\delta, f,M,N} (n) &:= - \lambda \int _{{\mathbb R}^2} (1-h_n) Y_t^{\delta, f,M,N} \\
&\quad \hspace{1cm} \times P_{M,N}^* \left[\sum _{k=0}^{2m-1} a_{k+1} \sum _{l =0}^k \left( \begin{array}{c} k\\ l\end{array}\right)  ( P_{M,N} Z_t)^{\diamond (k-l)} \left( P_{M,N} Y_t^{\delta, f,M,N}\right) ^l \right] dx \\
&\quad + 2m \delta \left\langle f, P_{M,N} (Y_t^{\delta, f,M,N} + Z_t) \right\rangle ^{2m-1} \int _{{\mathbb R}^2} Y_t^{\delta, f,M,N} (P_{M,N}^* f) (1-h_n) dx\\
&\quad - \int _{{\mathbb R}^2} Y_t^{f,M,N} (\nabla Y_t^{\delta, f,M,N}) \cdot (\nabla h_n) dx .
\end{align*}
By using \eqref{eq:lemsubGaussian02}, we continue the same argument as in the proof of Lemma~\ref{lem:expX} and obtain the existence of $\theta \in (0,1)$ sufficiently small satisfying that for any $\alpha , \beta , \gamma \in (0,\infty )$ and $t\in [0,T]$
\[
\limsup _{N\rightarrow \infty} E\left[ \exp \left( \beta \left( M_N^{\alpha} 2^{-\gamma N} \left\| Y_t^{\delta, f,M_N,N} \right\| _{L^2(1)}^2 \right) ^\theta \right) \right] < \infty .
\]
Hence, in a similar way as in the proof of Lemma~\ref{lem:expX2}, we obtain that for sufficiently small $\varepsilon \in (0,1]$
\[
\limsup _{N\rightarrow \infty} E\left[ \exp \left( \beta \left( M_N^{2m \sigma} 2^{-2m(1-\varepsilon )N} \left\| Y_t^{\delta, f,M_N,N} \right\| _{L^{2m}(\nu)}^{2m} \right) ^\theta \right) \right] < \infty .
\]
This estimate and \eqref{eq:lemsubGaussian01} yield
\[
\sup _{N\in {\mathbb N}} E\left[ \left\| P_{M_N,N} Y_t^{\delta, f,M_N,N} \right\| _{L^{2m}(\nu)}^{2m} \right] < \infty .
\]
From this estimate and the fact that the law of $X_t^{\delta, f,M,N} = Y_t^{\delta, f,M,N} + Z_t$ is equal to $\mu _{M_N ,N}^{\delta, f}$, we have
\begin{align*}
&\sup _{N\in {\mathbb N}} \int _{{\cal S}'({\mathbb R}^2)} \langle f, P_{M_N,N} \phi \rangle ^{2m} \mu _{M_N ,N}^{\delta, f} (d\phi ) \\
&\leq 2^{2m-1} \sup _{N\in {\mathbb N}} \left( E\left[ \left\| P_{M_N,N} Y_t^{\delta, f,M_N,N} \right\| _{L^{2m}(\nu)}^{2m} \right] + E\left[ \left\| P_{M_N,N} Z_t \right\| _{L^{2m}(\nu)}^{2m} \right] \right) \\
&< \infty .
\end{align*}
This is the desired estimate.
\end{proof}

Now we give the proof of Theorem~\ref{thm:Main2AK25}\ref{thm:subGaussian}.

\begin{proof}[Proof of Theorem~\ref{thm:Main2AK25}\ref{thm:subGaussian}]
Since $x\log x$ is a convex function on $[0,\infty )$, Jensen's inequality implies
\begin{align*}
&\left( \int _{{\cal S}'({\mathbb R}^2)} e^{\delta \langle f, P_{M,N} \phi \rangle ^{2m}} \mu _{M,N} (d\phi ) \right) \log \left( \int _{{\cal S}'({\mathbb R}^2)} e^{\delta \langle f, P_{M,N} \phi \rangle ^{2m}} \mu _{M,N} (d\phi ) \right) \\
&\leq \delta \int _{{\cal S}'({\mathbb R}^2)} \langle f, P_{M,N} \phi \rangle ^{2m} e^{\delta \langle f, P_{M,N} \phi \rangle ^{2m}} \mu _{M,N} (d\phi ) .
\end{align*}
Hence, we have
\[
\log \left( \int _{{\cal S}'({\mathbb R}^2)} e^{\delta \langle f, P_{M,N} \phi \rangle ^{2m}} \mu _{M,N} (d\phi ) \right) \leq \delta \int _{{\cal S}'({\mathbb R}^2)} \langle f, P_{M,N} \phi \rangle ^{2m} \mu _{M,N}^{\delta, f} (d\phi ) .
\]
This inequality and Lemma~\ref{lem:subGaussian} yield the assertion.
\end{proof}

Next we show Theorem~\ref{thm:Main2AK25}\ref{thm:nontrivial}.

\begin{lem}\label{lem:nontrivial}
Let $\{ M_N; N\in {\mathbb N}\}$ be an ${\mathbb N}$-valued sequence such that
\[
\lim _{N\rightarrow \infty} M_N 2^{-\delta N} =0
\]
for all $\delta \in (0,1]$.
Then, it holds that
\begin{align*}
E\left[ \left\langle \Delta _j \delta _0 , Z_t \right\rangle ^2 \right] \asymp 1, \quad \lim _{j\rightarrow \infty} \sup _{N\in {\mathbb N}} E\left[ \left\langle \Delta _j \delta _0 , Y_t^{M_N,N} \right\rangle ^2 \right] = 0.
\end{align*}
for $t\in [0,T]$, where $a_j \asymp b_j$ means that there exists positive constants $c_1$ and $c_2$ satisfying $c_1 a_j \leq b_j \leq c_2 a_j$ for sufficiently large $j\in {\mathbb N}$.
\end{lem}

\begin{proof}
By an explicit calculation with the Plancherel theorem we have
\begin{align*}
E\left[ \left\langle \Delta _j \delta _0 , Z_t \right\rangle ^2 \right]
&= \int _{{\cal S}'({\mathbb R}^2)} \left\langle \Delta _j \delta _0 , \phi \right\rangle ^2 \mu _0(d\phi ) \\
&= \int _{{\mathbb R}^2} \Delta _j \delta _0 (x) \left( [2(m_0^2 - \triangle )]^{-1} \Delta _j \delta _0 \right) (x) dx\\
&= \int _{{\mathbb R}^2} \frac{\varphi _j (\xi )}{2\pi} \cdot \frac{\varphi _j (\xi )}{4\pi (m_0 ^2 + |\xi|^2)} d\xi \\
&= \frac{1}{8\pi ^2} \int _{{\mathbb R}^2} \frac{2^{2j}\varphi (\eta )^2}{m_0 ^2 + 2^{2j} |\eta |^2} d\eta \\
&= \frac{1}{8\pi ^2} \int _{{\mathbb R}^2} \frac{\varphi (\eta )^2}{m_0 ^2 2^{-2j} + |\eta |^2} d\eta .
\end{align*}
Thus, by the fact that the support of $\varphi$ is included in $\{ \xi \in {\mathbb R}^2: |\xi| \in [3/4, 8/3]\}$, we obtain the first asymptotics.

Theorem~\ref{thm:expint} implies that
\[
E\left[ \left\langle \Delta _j \delta _x , Y_t^{M_N,N} \right\rangle ^2 \right] \leq C 2^{-j} E\left[ \left\| Y_t^{M_N,N} \right\| _{B_{2}^{\frac{1}{2}}} ^2 \right] \leq C 2^{-j} .
\]
Thus, the second asymptotics is proved.
\end{proof}

\begin{proof}[Proof of Theorem~\ref{thm:Main2AK25}\ref{thm:nontrivial}]
Let $X_t$ be the limit obtained in Theorem~\ref{thm:Main1AK25}.
In view of Theorem~\ref{thm:Main2AK25}\ref{thm:subGaussian}, it is sufficient to prove that $E[\langle f, X_t \rangle ^2] >0$ for some $f\in {\cal S}({\mathbb R}^2)$.
Indeed, for such $f\in {\cal S}({\mathbb R}^2)$, $\langle f, X_t \rangle$ does not have a Gaussian distribution.
Since
\begin{align*}
&\left| E[\langle \Delta _j \delta _0 , X_t \rangle ^2] - E[\langle \Delta _j \delta _0 , Z_t \rangle ^2] \right| \\
&\leq 2 E[\langle \Delta _j \delta _0 , Z_t \rangle ^2] ^{\frac{1}{2}} \left( \sup _{N\in {\mathbb N}} E\left[ \left\langle \Delta _j \delta _0 , Y_t^{M_N,N} \right\rangle ^2 \right] \right) ^{\frac{1}{2}} + \sup _{N\in {\mathbb N}} E\left[ \left\langle \Delta _j \delta _0 , Y_t^{M_N,N} \right\rangle ^2 \right] ,
\end{align*}
Lemma~\ref{lem:nontrivial} implies that for sufficiently large $j\in {\mathbb N}$
\[
E[\langle \Delta _j \delta _0 , X_t \rangle ^2] > 0.
\]
This and the fact that $\Delta _j \delta _0 = (2\pi )^{-1} {\cal F}^{-1} \varphi _j \in {\cal S}({\mathbb R}^2)$ finishes the proof.
\end{proof}

\appendix

\section{Definition of weighted Besov spaces and estimates}\label{sec:weightedBesov}

In this section, by following \cite[Chapter 2]{AK25} we summarize the definition of weighted Besov spaces and estimates which we need in the present paper.

Let $dx$ be the $d$-dimensional Lebesgue measure on ${\mathbb R}^d$.
Let $L^p(\nu )$ be the $p$th-order integrable function space with respect to the measure $\nu (x) dx$, where $\nu$ is a positive Borel function on ${\mathbb R}^d$ and $p\in [1,\infty ]$.
We remark that in the present paper the $L^\infty (\nu)$-norm is defined by
\[
\| f\| _{L^\infty (\nu )} := \mathop{\rm ess.sup} _{x\in {\mathbb R}^d} |f(x)| \quad \mbox{with respect to}\ dx .
\]
Let $\chi$ and $\varphi$ be functions in $C^\infty ([0,\infty );[0,1])$ such that the supports of $\chi$ and $\varphi$ are included by $[0,4/3)$ and $[3/4, 8/3]$ respectively, and that
\[
\chi (r ) + \sum _{j=0}^\infty \varphi (2^{-j}r ) =1, \quad r\in [0,\infty ).
\]
We remark that $\chi$ and $\varphi$ satisfy that
\begin{align*}
&\varphi (2^{-j}r )  \varphi (2^{-k}r ) =0, \quad r \in [0,\infty ),\ j,k \in {\mathbb N}\cup \{ 0\} \ \mbox{such that}\ |j-k| \geq 2,\\
&\chi (r ) \varphi (2^{-j}r ) =0, \quad r \in [0,\infty),\ j \in {\mathbb N}.
\end{align*}
For the existence of $\chi$ and $\varphi$, see Proposition 2.10 in \cite{BCD}.
Throughout this paper, we fix $\chi$ and $\varphi$, and we do not mention explicitly this dependence.
Let
\begin{align*}
\varphi _{-1} (x) &:= \chi (|x|) \quad x\in {\mathbb R}^d \\
\varphi _{j} (x) &:= \varphi (2^{-j} |x|) \quad x\in {\mathbb R}^d , \ j \in {\mathbb N}\cup \{ 0\} .
\end{align*}

Let ${\mathcal S}({\mathbb R}^d)$ and ${\mathcal S}'({\mathbb R}^d)$ be the Schwartz (test function) space and the space of tempered distributions on ${\mathbb R}^d$, respectively.
We define the (Littlewood-Paley) nonhomogeneous dyadic blocks $\{ \Delta _j; j\in {\mathbb N} \cup \{ -1, 0\}\}$ by
\[
\Delta _j f = {\mathcal F}^{-1} \left( \varphi _j {\mathcal F} f \right) ,\quad j \in {\mathbb N}\cup \{ -1, 0\}
\]
where ${\mathcal F}$ and ${\mathcal F}^{-1}$ are the Fourier and inverse Fourier transform operators respectively, i,e. $\mathcal F$ is the automorphism of ${\mathcal S}'({\mathbb R}^d)$ given by the extension of the map
\[
g \mapsto \widehat g (\xi )= \frac{1}{(2\pi)^{d/2}}\int _{{\mathbb R}^d} g(x) e^{-\sqrt{-1} x\cdot \xi} dx , \quad g\in {\mathcal S}({\mathbb R}^d),
\]
where $x\cdot \xi := \sum _{j=1}^d x_j \xi _j$ for $x=(x_1,x_2, \dots , x_d), \xi = (\xi _1, \xi _2, \dots , \xi _d) \in {\mathbb R}^d$ (see Section 1.2 in \cite{BCD}).
As a family of pseudo-differential operators, $\{ \Delta _j; j\in {\mathbb N} \cup \{ -1, 0\}\}$ is given by
\[
\Delta _{-1} f = \chi \left( \sqrt{-\triangle} \right) f, \quad \Delta _j f = \varphi \left( 2^{-j} \sqrt{-\triangle} \right) f \quad j \in {\mathbb N}\cup \{ 0\}
\]
where $\triangle$ is the Laplace operator on ${\mathbb R}^d$.

We define the weighted Besov norm $\| \cdot \| _{B_{p,r}^s(\nu )}$ and the weighted Besov space $B_{p,r}^s (\nu)$ on ${\mathbb R}^d$ with $s \in {\mathbb R}$ and $p,r \in [1,\infty]$ by
\begin{align*}
\| f \| _{B_{p,r}^s (\nu)} &:= \left\{ \begin{array}{ll}
\displaystyle \left( \sum _{j=-1}^\infty 2^{jsr} \| \Delta _j f \| _{L^p(\nu)}^r \right) ^{1/r} , & r\in [1,\infty) ,\\
\displaystyle \sup _{j \in {\mathbb N}\cup \{ -1,0\}} 2^{js} \| \Delta _j f \| _{L^p(\nu )} , & r= \infty ,
\end{array} \right. \\
B_{p,r}^s(\nu )& := \{ f\in {\mathcal S}'({\mathbb R}^d); \| f \| _{B_{p,r}^s(\nu )} <\infty \} .
\end{align*}
It is easy to see that if the total mass of the measure $\nu (x) dx$ is finite, we have $B_{p_1,r_1}^{s_1}(\nu ) \subset B_{p_2,r_2}^{s_2} (\nu )$ for $s_1,s_2 \in {\mathbb R}$ and $p_1,p_2, r_1,r_2\in [1,\infty ]$ such that $s_1\geq s_2$, $p_1\geq p_2$ and $r_1\leq r_2$.
Similarly to the Besov spaces without weights, one has that $B_{p,\infty}^s (\nu ) \subset B_{p,1}^{s'} (\nu )$ for $p\in [1,\infty ]$ and $s,s' \in {\mathbb R}$ such that $s'<s$
(see Corollary 2.96 in \cite{BCD}).

Below we assume that $\nu (x)= (1+|x|^2)^{-\sigma /2}$ for some $\sigma \in [0,\infty )$. 
It is known that the weights of this type are good for function spaces (see e.g. Section 3 in \cite{HaLa}).
We give a relation between Besov spaces and Sobolev spaces as a proposition.

\begin{prop}\label{prop:BS}
For $s\in {\mathbb R}$ and $p\in [1,\infty ]$, we have 
\[
C^{-1} \| f\|_{B_{p,\infty}^s (\nu )} \leq \| f\|_{W^{s,p} (\nu )} \leq C \| f\|_{B_{p,1}^s (\nu )} 
\]
where $C$ is a (positive) constant depending on $\sigma$, $s$ and $p$, $\| f\|_{W^{s,p} (\nu )}$ is the weighted Sobolev norm defined by
\[
\| f\|_{W^{s,p} (\nu )} :=  \left\| (1-\triangle )^{\frac{s}{2}} f \right\| _{L^p (\nu )} , \quad s\in {\mathbb R}.
\]
\end{prop}

\begin{prop}\label{prop:Besov}
\begin{enumerate}
\item \label{prop:Besov1} For $s_1, s_2 \in {\mathbb R}$, $\theta \in (0,1)$ and $p, r\in [1,\infty ]$
\[
\| f\| _{B_{p,r}^{\theta s_1 + (1-\theta )s_2}(\nu )} \leq \| f\| _{B_{p,r}^{s_1} (\nu )}^{\theta } \| f\| _{B_{p,r}^{s_2} (\nu )}^{1-\theta} , \quad f\in B_{p,r}^{s_1} (\nu ) \cap B_{p,r}^{s_2} (\nu ) .
\]

\item \label{prop:Besov2}
 For $s\in {\mathbb R}$ and $p_1, p_2 ,r_1,r_2 \in [1,\infty ]$ such that $1= 1/p_1+1/p_2$ and $1= 1/r_1 + 1/r_2$, there exists a constant $C$ depending on $s$, $p_1$, $p_2$, $r_1$ and $r_2$ satisfying
\[
\left| \int _{{\mathbb R}^3} f g \nu dx \right| \leq C \| f\| _{B_{p_1,r_2}^{-s}(\nu )} \| g\| _{B_{p_2,r_2}^{s}(\nu )} , \quad f\in B_{p_1,r_2}^{-s} (\nu ),\ g \in B_{p_2,r_2}^{s} (\nu ).
\]

\item \label{prop:Besov3}
For $\alpha \in {\mathbb R}$, $\beta \in [0,\infty )$, and $p,r\in [1,\infty ]$, there exists a constant $C$ depending on $\alpha$, $\beta$, $p$ and $r$ such that
\[
\| e^{t\triangle} \Delta _j f\| _{B_{p,r}^{\alpha}(\nu )} \leq C (2^{2j} t) ^{-\beta} \| \Delta _j f\| _{B_{p,r}^{\alpha}(\nu )}
\]
for $j\in {\mathbb N}\cup \{ 0\}$, $f\in B_{p,r}^{\alpha}(\nu )$, where $\{ e^{t\triangle }; t\geq 0\}$ is the heat semigroup generated by $\triangle $ on ${\mathbb R}^3$.
In particular,
\[
\| e^{t\triangle} f\| _{B_{p,r}^{\alpha}(\nu )} \leq C (1+t^{-\beta}) \| f\| _{B_{p,r}^{\alpha -2 \beta}(\nu )} ,\quad f\in B_{p,r}^{\alpha - 2\beta}(\nu ) .
\]

\item \label{prop:Besov4}
For $\alpha , \beta \in {\mathbb R}$, $p,q \in [1,\infty )$ and $r \in [1,\infty ]$ such that
\[
\alpha < \beta , \quad p>q, \quad \beta -\alpha = d \left( \frac{1}{q} - \frac{1}{p} \right) ,
\]
there exists a positive constant $C$ depending on $\sigma$, $\alpha$, $\beta$, $p$ and $q$ such that
\[
\| f\| _{B_{p,r}^{\alpha}(\nu )} \leq C \| f\| _{B_{q,r}^{\beta}(\nu ^{q/p})} ,\quad f\in B_{p,r}^{\beta}(\nu ^{q/p}) .
\]
\end{enumerate}
\end{prop}

Next we prepare the notations and estimates of paraproducts by following Chapter 2 in \cite{BCD}.
Let
\[
S_j f := \sum _{k =-1}^{j-1} \Delta _{k} f, \quad j\in {\mathbb N}\cup \{ 0\} .
\]
For simplicity of notation, let $\Delta _{-2}f :=0$ and $S_{-1}f :=0$.
We define
\begin{align*}
f \mbox{\textcircled{\scriptsize$<$}} g &:= \sum _{j=0}^\infty (S_j f) \Delta _{j+1} g \\
f \mbox{\textcircled{\scriptsize$=$}} g &:= \sum _{j=-1}^\infty \Delta _{j} f  \left( \Delta _{j-1} g + \Delta _{j} g + \Delta _{j+1} g\right) \\
f \mbox{\textcircled{\scriptsize$>$}} g &:= g \mbox{\textcircled{\scriptsize$<$}} f
\end{align*}
By the definitions of $\{ \Delta _j\}$, $\{ S_j\}$, $\mbox{\textcircled{\scriptsize$<$}}$, $\mbox{\textcircled{\scriptsize$=$}}$, and $\mbox{\textcircled{\scriptsize$>$}}$, we have a decomposition
\[
fg = f \mbox{\textcircled{\scriptsize$<$}} g + f \mbox{\textcircled{\scriptsize$=$}} g + f \mbox{\textcircled{\scriptsize$>$}} g,
\]
which is called the Bony decomposition.
Let $f \mbox{\textcircled{\scriptsize$\leqslant$}} g := f \mbox{\textcircled{\scriptsize$<$}} g + f \mbox{\textcircled{\scriptsize$=$}} g$ and $f \mbox{\textcircled{\scriptsize$\geqslant$}} g := f \mbox{\textcircled{\scriptsize$>$}} g + f \mbox{\textcircled{\scriptsize$=$}} g$.

\begin{prop}\label{prop:paraproduct}
\begin{enumerate}

\item \label{prop:paraproduct2} For $s\in {\mathbb R}$ and $p, p_1, p_2 ,r \in [1,\infty ]$ such that $1/p = 1/p_1 + 1/p_2$,
\[
\| f \mbox{\rm \textcircled{\scriptsize$<$}} g \| _{B_{p,r}^s (\nu )} \leq C\| f\| _{L^{p_1}(\nu )} \| g\| _{B_{p_2,r}^s(\nu )}, \quad f \in L^{p_1}(\nu ) ,\ g \in B_{p_2,r}^s (\nu ) ,
\]
where $C$ is a positive constant depending on $s$, $p_1$, $p_2$ and $r$.

\item \label{prop:paraproduct3} For $s\in {\mathbb R}$, $t\in (-\infty ,0)$, and $p, p_1, p_2 ,r_1,r_2 \in [1,\infty ]$ such that
\[
\frac 1p = \frac{1}{p_1} + \frac{1}{p_2} \quad \mbox{and}\quad \frac 1r = \min \left\{ 1, \frac{1}{r_1} + \frac{1}{r_2} \right\},
\]
\[
\| f \mbox{\rm \textcircled{\scriptsize$<$}} g \| _{B_{p,r}^{s+t}(\nu )} \leq C\| f\| _{B_{p_1,r_1}^t (\nu )} \| g\| _{B_{p_2,r_2}^s (\nu )}, \quad f \in B_{p_1 ,r_1}^t (\nu ) ,\ g \in B_{p_2,r_2}^s (\nu ) ,
\]
where $C$ is a positive constant depending on $s$, $p_1$, $p_2$, $r_1$ and $r_2$.

\item \label{prop:paraproduct4} For $s_1 ,s_2\in {\mathbb R}$ such that $s_1+s_2>0$, and $p, p_1, p_2, r, r_1,r_2 \in [1,\infty ]$ such that
\[
\frac 1p = \frac{1}{p_1} + \frac{1}{p_2} \quad \mbox{and}\quad \frac 1r = \frac{1}{r_1} + \frac{1}{r_2},
\]
it holds that
\[
\| f \mbox{\rm \textcircled{\scriptsize$=$}} g \| _{B_{p,r}^{s_1+s_2}(\nu )} \leq C\| f\| _{B_{p_1,r_1}^{s_1}(\nu )} \| g\| _{B_{p_2,r_2}^{s_2} (\nu )}, \quad f \in B_{p_1,r_1}^{s_1}(\nu ) ,\ g \in B_{p_2,r_2}^{s_2} (\nu ) ,
\]
where $C$ is a positive constant depending on $s_1$, $s_2$, $p_1$, $p_2$, $r_1$ and $r_2$.

\item \label{prop:paraproduct4+}
For $s\in (-\infty ,0)$ and $t\in (0,\infty )$ such that $s +t >0$, and $p, p_1, p_2, r, r_1,r_2 \in [1,\infty ]$ such that
\[
\frac 1p = \frac{1}{p_1} + \frac{1}{p_2} \quad \mbox{and}\quad \frac 1r = \frac{1}{r_1} + \frac{1}{r_2},
\]
it holds that
\begin{align*}
\| f g \| _{B_{p,r}^{s}(\nu )} &\leq C\| f\| _{B_{p_1,r_1}^{s}(\nu )} \| g\| _{B_{p_2,r_2}^{t} (\nu )}, \quad f \in B_{p_1,r_1}^{s}(\nu ) ,\ g \in B_{p_2,r_2}^{t} (\nu ) , \\
\| f g \| _{B_{p,r}^{t}(\nu )} &\leq C\| f\| _{B_{p_1,r_1}^{t}(\nu )} \| g\| _{B_{p_2,r_2}^{t} (\nu )}, \quad f \in B_{p_1,r_1}^{t}(\nu ) ,\ g \in B_{p_2,r_2}^{t} (\nu ) ,
\end{align*}
where $C$ is a positive constant depending on $s$, $t$, $p_1$, $p_2$, $r_1$ and $r_2$.


\end{enumerate}
\end{prop}

\begin{prop}\label{prop:cptembedding}
For $\alpha , \beta \in {\mathbb R}$ such that $\alpha <\beta$, and $p,q,r\in [1,\infty ]$ such that $p<q$, the embedding $B_{q,r}^{\beta}(\nu ) \hookrightarrow B_{p,r}^{\alpha}(\nu )$ is compact.
\end{prop}

%
%

Define $P_N$, $\rho _M$ and $P_{M,N}$ as in Section~\ref{sec:mainthm}.

\begin{prop}\label{prop:PN}
Let $\alpha \in {\mathbb R}$, $\beta \in (0,\infty )$ and $p\in [1,\infty ]$.
Assume that $\alpha \neq \beta$.
Then, there exists an absolute constant $C$ such that
\[
\left\| P_N f \right\| _{B^\alpha _p(\nu )} \leq C 2^{\beta N} \| P_N f\| _{B_p^{\alpha -\beta }(\nu )}
\]
for $f\in {\mathcal S}({\mathbb R}^3)$ and $N\in {\mathbb N}$.
In particular,
\begin{align*}
\left\| P_N f \right\| _{B^\alpha _p} &\leq C 2^{\beta N} \| P_N f\| _{B_p^{\alpha -\beta }} ,\\
\left\| P_{M,N}^* f \right\| _{B^\alpha _p(\nu )} &\leq C 2^{\beta N} \| P_{M,N}^* f\| _{B_p^{\alpha -\beta }(\nu )}
\end{align*}
for $f\in {\mathcal S}({\mathbb R}^3)$ and $M,N\in {\mathbb N}$.
\end{prop}

\begin{prop}\label{prop:comP0}
Let $\alpha \in {\mathbb R}$, $\beta \in [0,\infty )$ and $p\in (1,\infty )$.
Then, there exists a constant $C$ depending on $\beta$ and $p$ such that
\[
\left\| P_N f - f \right\| _{B^\alpha _p} \leq C 2^{-\beta N} \| f\| _{B_p^{\alpha +\beta}}
\]
for $f\in {\mathcal S}({\mathbb R}^d)$ and $N\in {\mathbb N}$.
In particular,
\[
\left\| P_N f \right\| _{B^\alpha _p} \leq C \| f\| _{B_p^{\alpha}}
\]
for $f\in {\mathcal S}({\mathbb R}^d)$ and $N\in {\mathbb N}$.
\end{prop}

\begin{lem}\label{lem:comP1}
Let $\alpha \in {\mathbb R}$, $\beta \in (0,\infty )$, $p\in (1,\infty )$.
Then, for $M\in {\mathbb N}$ there exists a constant $C$ depending on $d$, $\sigma$, $\alpha$, $\beta$, $p$, $\psi$ and $\rho$ such that
\[
\left\| P_{M,N}^* f - \rho _M f \right\| _{B^\alpha _p(\nu )} \leq C M^\sigma 2^{-\beta N} \| f\| _{B_p^{\alpha +\beta}(\nu )}
\]
for $f\in {\mathcal S}({\mathbb R}^d)$ and $N\in {\mathbb N}$.
In particular,
\[
\left\| P_{M,N}^* f \right\| _{B^\alpha_p(\nu )} \leq C \left( 1+ M^\sigma 2^{-\beta N}\right) \| f\| _{B_p^{\alpha + \beta}(\nu )}
\]
for $f\in {\mathcal S}({\mathbb R}^d)$ and $N\in {\mathbb N}$.
\end{lem}

\begin{lem}\label{lem:comP2}
For $M\in {\mathbb N}$ and $p\in [1,\infty ]$ there exists a constant $C$ depending on $d$, $\sigma$, $\psi$ and $\rho$ such that
\[
\left\| P_{M,N} f - \frac{1}{\nu} P_{M,N} (\nu f) \right\| _{L^p (\nu )} \leq C M^\sigma 2^{-N} \| f\| _{L^p(\nu )}
\]
for $f\in L^p(\nu )$ and $N\in {\mathbb N}$.
\end{lem}

\section{Nelson estimate}\label{sec:Nelson}

To see the dependence of parameters in the Nelson estimate, we prepare the following proposition.
The proof is based on \cite{DPTu2}.

\begin{prop}[Nelson estimate]\label{prop:Nelson}
Let $\{ X_n\}$ be a sequence of random variables, and assume that there exists constants $a ,b \in [0,\infty )$,  $m, m' \in {\mathbb N}$ and $\delta \in (0,1]$ such that for all $p\in [1,\infty )$ and $n,\tilde{n} \in {\mathbb N}$ such that $n<\tilde{n}$,
\[
E\left[ |X_{\tilde{n}} - X_n |^p \right] ^{\frac{1}{p}} \leq a p^m n^{-\delta}, \quad X_n \geq - b (\log n)^{m'} .
\]
Then, for $q\in {\mathbb N}$ there exists a constant $C_{m,m',\delta}$ depending on $m$, $m'$, $\delta$ and $q$ such that for any $\beta \in (0,\infty )$
\[
\sup _{n\in {\mathbb N}} E\left[ e^{-\beta X_n}\right] \leq 2\exp \left( 1+ 2\beta + b \beta \left( \log (1+ (ae)^{\frac{2}{\delta}} \right) ^{m'} + C_{m,m',\delta ,q} (b \beta)^{1+\frac{1}{q}} \right) .
\]
In particular, the almost-sure limit $X$ of $\{ X_n\}$ exists and $X$ satisfies
\[
E\left[ e^{-\beta X}\right] \leq 2\exp \left( 1+ 2\beta + b \beta \left( \log (1+ (ae)^{\frac{2}{\delta}} \right) ^{m'} + C_{m,m',\delta ,q} (b \beta)^{1+\frac{1}{q}} \right) .
\]
\end{prop}

\begin{proof}
Let $N\in {\mathbb N}$.
For $t \in [e^\beta ,\infty )$, let $n(t)$ be an ${\mathbb N}$-valued sequence such that
\[
n(t) := \max \left\{ k\in {\mathbb N}: k\leq \exp \left( \left[ \frac{1}{b}\left( \frac{1}{\beta} \log t -1 \right) \right] ^{\frac{1}{m'}}\right) \right\} ,
\]
and let $p(t):= n(t)^{\frac{\delta }{2m}}$.
For the brevity of notation, let 
\begin{align*}
t_0 &:= \exp \left( \beta + b \beta \left( \log (1+ (ae)^{\frac{2}{\delta}} ) \right) ^{m'}\right) \\
&\qquad \vee \exp \left( \beta + \left( \frac{2(2m)^{(q+1)m'} [((q+1)m')!] (b \beta )^{q+1} }{\delta ^{(q+1)m'}} \right) ^{\frac{1}{q}} \right).
\end{align*}
By the choice of $n(t)$ we have
\[
- b (\log (n(t) \wedge N))^{m'} \geq - b (\log n(t) )^{m'} \geq  - \frac{1}{\beta} \log t + 1. 
\]
Then, it follows from the assumption that
\[
X_N \leq - \frac{1}{\beta} \log t \Longrightarrow X_{n(t)\wedge N} -X_N \geq 1.
\]
Hence, the Markov inequality and the assumption imply
\begin{align*}
E\left[ e^{-\beta X_N}\right] &= \int _0^\infty P\left( X_N \leq -\frac{1}{\beta} \log t \right) dt \\
&\leq t_0 + \int _{t_0}^\infty P\left( X_{n(t)\wedge N} -X_N \geq 1 \right) dt\\
&\leq t_0 + \int _{t_0}^\infty E\left[ |X_{n(t)} -X_N |^{p(t)} \right] {\bf 1}_{[1,N]}(n(t))dt\\
&\leq t_0 + \int _{t_0}^\infty \left( a p(t)^m n(t)^{-\delta} \right) ^{p(t)} {\bf 1}_{[1,N]}(n(t)) dt\\
&\leq t_0 + \int _{t_0}^\infty \left( a n(t)^{-\frac{\delta}{2}} \right) ^{p(t)} dt .
\end{align*}
Since $n(t)\geq (ae)^{\frac{2}{\delta}}$ for $t\geq t_0$, this inequality yields
\[
E\left[ e^{-\beta X_N}\right] \leq t_0 + \int _{t_0}^\infty e^{-p(t)} dt .
\]
Noting that for $t \in [t_0 ,\infty )$
\begin{align*}
p(t) &\geq \exp \left( \frac{\delta}{2m} \left[ \frac{1}{b}\left( \frac{1}{\beta} \log t -1 \right) \right] ^{\frac{1}{m'}}\right) -1 \\
&\geq \frac{1}{((q+1)m')!} \left( \frac{\delta }{2m} \left[ \frac{1}{b}\left( \frac{1}{\beta} \log t -1 \right) \right] ^{\frac{1}{m'}} \right) ^{(q+1)m'} -1 \\
&= \frac{\delta ^{(q+1)m'}}{(2m)^{(q+1)m'} [((q+1)m')!] (b\beta)^{q+1}} \left( \log t - \beta \right) ^{q+1} -1 \\
&\geq 2 \left( \log t - \beta \right) -1,
\end{align*}
we obtain
\begin{equation}\label{eq:propNelson02}
E\left[ e^{-\beta X_N}\right] \leq t_0 + e^{1+ 2\beta}.
\end{equation}
This yields the uniform bound.

For all $p\in [1,\infty )$, the assumption implies that $\{ X_n\}$ is a Cauchy sequence in the $L^p$-space with respect to the probability measure, and the $L^p$-limit $X$ of $\{ X_n\} $ satisfies that
\[
E\left[ |X - X_n |^p \right] \leq a p^{pm} n^{-\delta p} .
\]
Hence, by choosing $p \in [1,\infty )$ so that $\delta p >1$, we have
\[
E\left[ \sum _{n=1}^\infty |X - X_n|^p \right] < \infty .
\]
This yields the almost-sure convergence of $\{ X_n\}$ to $X$.
Hence, in view of Fatou's lemma, the limit $X$ also satisfies the bound.
\end{proof}

\bibliographystyle{plain}
\bibliography{Phi42RP.bib}

\end{document}